\documentclass[11pt]{article}
\usepackage[T1]{fontenc}
\usepackage[utf8]{inputenc}
\usepackage{lmodern}
\usepackage{microtype}
\usepackage[letterpaper,margin=1in,headheight=14pt]{geometry}
\usepackage{amsmath,amssymb,mathtools,amsthm,mathrsfs}
\usepackage{array,booktabs,enumitem}
\usepackage{tikz}
\pagecolor{white} 
\usetikzlibrary{arrows.meta,calc,positioning}
\definecolor{stripblue}{HTML}{126185}
\definecolor{striprust}{HTML}{BE5628}
\usepackage[hidelinks,bookmarksnumbered=true,bookmarksdepth=2]{hyperref}
\hypersetup{pdftitle={Strips and iterated commutators. The odd sibling shift and the dyadic norm estimate},
  pdfauthor={Komla Domelevo, Stefanie Petermichl, Alexander Volberg},
  pdfsubject={The odd sibling shift, the projected embedding and the dyadic norm estimate}}
\allowdisplaybreaks[2]
\numberwithin{equation}{section}
\newtheorem{theorem}{Theorem}[section]
\newtheorem{lemma}[theorem]{Lemma}
\newtheorem{proposition}[theorem]{Proposition}

\theoremstyle{definition}

\theoremstyle{remark}

\newtheorem*{remark*}{Remark}
\newcommand{\one}{\mathbf{1}}
\newcommand{\Pp}{\mathbb{P}}
\newcommand{\BMO}{\mathrm{BMO}}
\title{
       \LARGE Strips and iterated commutators, a counterexample to the characterization of symbols of repeated commutators of dyadic shift by Chang-Fefferman class \\[0.32em]
       \large The odd sibling shift and the dyadic norm estimate}
\author{Komla Domelevo\textsuperscript{1}\qquad
        Stefanie Petermichl\textsuperscript{1}\qquad
        Alexander Volberg\textsuperscript{2}\\[0.4em]
        \small\textsuperscript{1}University of W\"urzburg\qquad
        \textsuperscript{2}Michigan State University}
\date{}
\begin{document}
\maketitle
\vspace{-3em}
\begin{abstract}
How can a function have a great deal of Haar coefficient energy on a small
set while its iterated commutator with the odd sibling shift stays bounded?

The key step is a calculation on one dyadic strip. The multiscale strips
create a great deal of cancellation. This cancellation is recorded by
what we call the \emph{projected embedding}. It involves certain
projections $P=P^S_{++}$ or $P=P^S_{--}$ associated with the odd sibling
shift $S$. A very simplified explanation of the cancellation is that
when $f$ is such that $S_1S_2f=f$, then $Pf=0$. As shown by Abakumov,
Domelevo, Petermichl and Poltoratski, the characteristic function of
a thin dyadic strip can be almost an eigenfunction of $S_1S_2$ for the
eigenvalue $1$, and then $Pf$ will be almost zero. This is what lies at
the heart of our strip construction. One should introduce small local
strips at many scales and positions and place them in a very strategic way.

The proof is long and combinatorial. It uses two languages, the language
of binary strings and trees and the geometric language of dyadic tiles,
and constantly translates between the two. We use the cancellation
mentioned above to estimate the commutator for a certain class of
symbols. If the tree built below is sufficiently wide and deep, then
the corresponding symbol has a large product (Chang--Fefferman) BMO norm,
but a bounded commutator.

This is only a dyadic construction. The continuous case of the iterated
commutator with the Hilbert transforms in the $x$ and $y$ variables
requires more work but follows the same underlying idea.
\end{abstract}

\section{Introduction}

It is important to record the chronology clearly.  The present file was
conceived and developed \emph{without knowledge} of the preprint of
A.~Limani, K.-M.~Perfekt and E.~Rydhe \cite{LPR}, submitted to arXiv on
December 15, 2026.  Our route arose independently by elaborating the strip
constructions in our earlier counterexamples---in particular the
frequency-strip example of \cite[\S10]{HTV}, \cite{ADPP}.
Preprint \cite{LPR} was the first public announcement of
the decisive bidisc counterexample.

Only after the main architecture of the present exposition had been worked
out did we learn of their paper and tried to read it.  That reading did not diminish
our sense that a detailed account was needed; on the contrary, it increased
it.  Their preliminary announcement is remarkably compressed and
technically demanding, and we found it very difficult to reconstruct the proof from that text alone.  This observation is not intended as a
criticism of their important work: an announcement may properly emphasize
the new result and its main architecture rather than expand every
intermediate argument.  It explains instead why our file proceeds so
slowly.  We spell out the reverse-ordered tree, the projected strip
inequality, the whole-tree {\i projected embedding} (the key to our proof).  We found it very convenient to work with dyadic model and dyadic shift, where the argument is not clouded by tail estimates and too many technicalities. We hope that this
independently developed strip-based account complements \cite{LPR} and
helps make the result they first announced more accessible.

\section*{AI acknowledgement.}  The preprint \cite{ADPP} contains as a blue print the dyadic and continuous raw blue prints, that the expert can transform into a corresponding Carleson type set. This looks particularly familiar in the dyadic case, which is why we chose this route. The calculations in several parameters can be quite demanding, but with just three articles available, \cite{FL}, \cite{HTV} and \cite{ADPP} and these instructions, chatGPT's Astra 6.3 model executed the calculations within a few minutes, in a blind experiment, with no additional exterior access. However the present version is very different from very terse \cite{SC} generated by AI, whose help and computational prowess we gladly acknowledge.

\section*{Reading alongside the manuscript}
\pdfbookmark[1]{Reading alongside the manuscript}{reading}
These notes cover the construction and the operator norm estimate
in the first four sections of \cite{SC}. Section~\ref{intro:first}
gives the motivation from the double Hilbert transform, including
Volberg's frequency example in \cite[\S10]{HTV} and the indicator
strips of \cite{ADPP}. The dyadic argument begins in
Section~\ref{intro:basis}. Equation numbers start again in each section.

We strived for easy reading section after section, but we call the attention of the reader to two keys places in the proof: 1) {\it projected embedding} Proposition 11.1 and Lemma 12.1 that applies this embedding to the estimate of the norm of the repeated commutator.

\begin{center}
\small
\setlength{\tabcolsep}{5pt}
\renewcommand{\arraystretch}{1.25}
\begin{tabular}{@{}c l c l@{}}
\toprule
\multicolumn{2}{@{}l}{\textbf{Manuscript}} & \textbf{Here} & \textbf{Key equations here}\\
\midrule
1 & Strip, tree and symbol
  & \ref{intro:first}--\ref{tree:general} & \eqref{intro:strip}, \eqref{eq:ba-definition}\\
2 & Packing and survival
  & \ref{pack:tests}--\ref{pack:survival} & \eqref{eq:packing-conclusion}, \eqref{eq:rho-rn}\\
3 & Projected embedding
  & \ref{emb:start} & \eqref{emb:strip}, \eqref{emb:K}\\
4 & Sibling commutator
  & \ref{sib:section} & \eqref{sib:bilin-norm}, \eqref{sib:bounds}\\
\bottomrule
\end{tabular}
\end{center}

\clearpage
\textbf{Following one leaf.}
Start with $k_0$ in Figure~\ref{fig:first-tree-orders} and the rectangle
$R_0$ in Figure~\ref{fig:first-crossing-pair}. Figure~\ref{fig:emb-prefix}
shows how the initial digits of a point select a rectangle. In
Figure~\ref{fig:emb-copies} the unused digits select a quarter of that
rectangle and the comparison words select $R_0$ inside the quarter.

\textbf{Following one comparison.}
For $q=4$, each word has two bits. Begin with the two changes
in Figure~\ref{fig:emb-changes}. On page~\pageref{fig:emb-two-scales},
put a finger on the digit immediately before the comparison.
It tells you which two Haar functions the shift exchanges.
This explains why a part of the first change survives and the entire
second change disappears.

\textbf{Following the norm estimate.}
Proposition~\ref{emb:prop} converts the calculation on a single strip
into a bound for the whole tree. Step~4 of Lemma~\ref{sib:lemma}
identifies precisely where the two projections enter. Proposition~\ref{sib:prop} concludes the argument with a two-sided
estimate for the operator norm.

\medskip
\begingroup
\setlength{\parskip}{0pt}
\tableofcontents
\endgroup
\clearpage

\section{The question and the diagonal strip}\label{intro:first}

\subsection{What does an iterated commutator measure?}

Our functions may be complex valued. For a measurable set $E$ we write
$|E|$ for its Lebesgue measure and $\one_E$ for the function equal to one on
$E$ and zero outside it. For a finite set the same bars denote its number
of elements. The space $L^2$ consists of square-integrable functions, with
functions equal almost everywhere identified. We use the convention
\begin{equation}
 \langle f,g\rangle=\int f\,\overline g,\qquad
 \|f\|_2^2=\langle f,f\rangle=\int |f|^2 .
 \label{intro:inner}
\end{equation}
Thus the first argument is linear. The integral $\int fg$ is a different
pairing. It is linear in each argument and equals $\langle f,\overline g\rangle$.

Let $T$ be a bounded linear operator on $L^2(\mathbb R)$. In two variables
$T_1$ acts on $x$ with $y$ held fixed, and $T_2$ acts on $y$ with $x$
held fixed. For example, a tensor product is a function of the form
$(u\otimes v)(x,y)=u(x)v(y)$. On such functions
\begin{equation}
 T_1T_2(u\otimes v)=(Tu)\otimes(Tv)=T_2T_1(u\otimes v).
\end{equation}
Finite sums of these functions are dense in $L^2(\mathbb R^2)$, so the
two operators commute on the entire space.

A bounded function $b$ defines the multiplication operator $M_b f=bf$.
We call $b$ the \emph{symbol}. The commutator of two operators $A,B$ is
$[A,B]=AB-BA$. In the first commutator the two orders of operation give
\begin{equation}
 [M_b,T_1]f=bT_1 f-T_1(bf).
\end{equation}
Taking one more commutator in the other coordinate gives
\begin{align}
 C_b^T f
  &=[[M_b,T_1],T_2]f=[M_b,T_1](T_2f)-T_2([M_b,T_1]f)\\
  &= bT_1T_2 f-T_1(bT_2f)-T_2(bT_1 f)+T_1T_2(bf).
 \label{intro:comm}
\end{align}
For example, if $b$ depends on $x$ alone, then $T_2$ commutes with both
$M_b$ and $T_1$. The second commutator vanishes. This explains why we will
measure oscillation involving both coordinates.

The operator norm and the squared ratio obtained from a particular nonzero
input $f$ satisfy
\begin{equation}
 \|C_b^T\|=\sup_{\|g\|_2=1}\|C_b^Tg\|_2,\qquad
 \frac{\|C_b^T f\|_2^2}{\|f\|_2^2}\le \|C_b^T\|^2.
 \label{intro:opnorm}
\end{equation}
We examine a single input for $H$ here and the full supremum for $S$
in Section~\ref{sib:section}.
An upper bound for one input gives no upper bound for the supremum.

\subsection{Fourier signs and the Hilbert transform}

We measure frequency in cycles. For a real number $t$ put
$e(t)=\exp(2\pi i t)$, where $i^2=-1$. The Fourier transform in one
and two dimensions is given by
\begin{align}
 \widehat u(\xi)&=\int_{\mathbb R}u(x)e(-x\xi)\,dx,\\
 \widehat f(\xi_1,\xi_2)
   &=\int_{\mathbb R^2}f(x,y)e(-x\xi_1-y\xi_2)\,dx\,dy .
\end{align}
The formulas make sense directly for integrable functions. Plancherel's
theorem extends the transform to $L^2$ and says that it preserves inner
products and hence norms. A \emph{Fourier multiplier} acts by multiplying
the Fourier transform by a specified function. The Hilbert transform $H$
has the multiplier
\begin{equation}
 \widehat{Hu}(\xi)=-i\operatorname{sgn}(\xi)\widehat u(\xi),
 \qquad
 \operatorname{sgn}(\xi)=
 \begin{cases}1&\xi>0,\\-1&\xi<0.\end{cases}
 \label{intro:H}
\end{equation}
A point has measure zero on the line, so the value at zero is immaterial
here.

An eigenfunction of an operator $A$ with eigenvalue $\lambda$ is a nonzero
$f$ with $Af=\lambda f$. All such functions together with zero form the
corresponding eigenspace. For the double Hilbert transform $\mathbb H=H_1H_2$,
multiplying the two factors in \eqref{intro:H} gives
\begin{equation}
 \widehat{\mathbb H f}(\xi_1,\xi_2)
 =-\operatorname{sgn}(\xi_1)\operatorname{sgn}(\xi_2)\widehat f(\xi_1,\xi_2).
\end{equation}
The two coordinate axes have planar measure zero. Elsewhere this
multiplier is $-1$ when the two frequencies have the same sign and $+1$
when they have opposite signs. Let $P_{\mathrm{same}}$ keep the Fourier
transform on $\{\xi_1\xi_2>0\}$ and set it to zero elsewhere. This is an
orthogonal projection since the retained and discarded parts have
disjoint supports. With $\mathrm{Id}$ denoting the identity operator,
\begin{equation}
 \mathbb H-\mathrm{Id}=-2P_{\mathrm{same}}.
 \label{intro:same}
\end{equation}

\subsection{Volberg's example and the projection estimate}
\label{strip:section}
Volberg's counterexample, recorded in Holmes, Treil and Volberg
\cite[\S10, pp.~29--30]{HTV}, concerns the question
whether the positive-positive Fourier quadrant must contain a fixed
fraction of the energy of a particular kind of nonnegative function.
The issue arises in a lower estimate in the argument of Ferguson and
Lacey \cite[p.~149]{FL}. We will see that the functions in the
counterexample to that estimate are almost eigenfunctions of the
double Hilbert transform for the eigenvalue $+1$.

Recall that $e(t)=\exp(2\pi i t)$ and
$\widehat f(\xi)=\int_{\mathbb R^2} f(x)e(-x\cdot\xi)\,dx$.
For signs $\sigma,\tau\in\{+,-\}$, let $P_{\sigma\tau}$ keep the
Fourier transform where the sign of $\xi_1$ is $\sigma$ and the sign
of $\xi_2$ is $\tau$, setting it to zero elsewhere. Throughout this comparison the subscripts
on $P_{\sigma\tau}$ describe \emph{frequency signs}.
Thus $P_{++}$ here is $P_{\mathrm{same}}$ restricted to the positive
quadrant.
In the joint operator notation of \eqref{intro:signs} it is $P^H_{--}$,
since the Hilbert eigenvalue at positive frequency is $-i$.

In this notation, the estimate that \cite[formula~(59)]{HTV} refutes is
\begin{equation}
 \|\varphi\|_2\lesssim\|P_{++}\varphi\|_2 .
 \label{strip:claim}
\end{equation}
Here $\lesssim$ means that the left side is at most an absolute constant
times the right side. We write $\asymp$ when bounds hold in both directions.
The functions of interest have the form
\begin{equation}
 \varphi=|\alpha|^2,\qquad
 \alpha\in L^2(\mathbb R^2)\cap L^4(\mathbb R^2),\qquad
 \widehat\alpha=0\ \text{almost everywhere outside }[0,\infty)^2 .
 \label{strip:class}
\end{equation}
The frequency condition expresses analyticity in both upper half-planes.
For example, in the construction below $\widehat\alpha$ is integrable
and compactly supported. In the Fourier inversion integral one may
replace $x_j$ by $x_j+i y_j$ with $y_j>0$. The factor
$e(x_j\xi_j)$ then acquires the decaying factor $\exp(-2\pi y_j\xi_j)$.
This gives an analytic extension in each variable. The $L^4$ assumption
ensures $\|\varphi\|_2=\|\alpha\|_4^2<\infty$.

Why might one expect \eqref{strip:claim}? For a real function of one
variable, the positive and negative half-lines have equal Fourier
energy. Each therefore contains exactly half of the total. In two
variables the same reality condition gives
\begin{equation}
 \widehat\varphi(-\xi_1,-\xi_2)
       =\overline{\widehat\varphi(\xi_1,\xi_2)} .
 \label{strip:symmetry}
\end{equation}
The two signs change \emph{together}. By Plancherel's theorem,
\begin{equation}
 \|P_{++}\varphi\|_2=\|P_{--}\varphi\|_2,\qquad
 \|P_{+-}\varphi\|_2=\|P_{-+}\varphi\|_2 .
 \label{strip:pairs}
\end{equation}
These equalities allow the mixed-sign quadrants to contain almost all
the energy. What needs to be checked is whether this can still happen
under the extra restriction $\varphi=|\alpha|^2$ in \eqref{strip:class}.

\subsection{The exact equivalence with the almost eigenfunction property}

Let $H_j$ be the Hilbert transform acting in the $j$th variable, with
multiplier $-i\operatorname{sgn}(\xi_j)$. For their product
$\mathbb H=H_1H_2$, the two factors of $-i$ give
\begin{equation}
 \widehat{\mathbb H f}(\xi_1,\xi_2)
 =-\operatorname{sgn}(\xi_1)\operatorname{sgn}(\xi_2)
       \widehat f(\xi_1,\xi_2).
 \label{strip:multiplier}
\end{equation}
The multiplier is $+1$ on the mixed-sign quadrants and $-1$ on the
equal-sign quadrants. In terms of the four orthogonal projections,
\begin{equation}
 \mathbb H=P_{+-}+P_{-+}-P_{++}-P_{--}.
 \label{strip:decomp}
\end{equation}
Their sum with all coefficients positive is the identity. Subtracting
that sum from \eqref{strip:decomp} gives
\begin{equation}
 \mathbb H-\mathrm{Id}=-2(P_{++}+P_{--}).
 \label{strip:subtract}
\end{equation}
Now suppose that $\varphi$ is real. The two terms on the right
have disjoint Fourier supports, so their squared norms add. Using
symmetry \eqref{strip:pairs} gives
\begin{equation}
 \begin{aligned}
 \|(\mathbb H-\mathrm{Id})\varphi\|_2^2
 &=4\bigl(\|P_{++}\varphi\|_2^2+\|P_{--}\varphi\|_2^2\bigr)\\
 &=8\|P_{++}\varphi\|_2^2.
 \end{aligned}
 \label{strip:energy}
\end{equation}
For every nonzero real $\varphi$ we therefore have the exact identity
\begin{equation}
 \frac{\|(\mathbb H-\mathrm{Id})\varphi\|_2}{\|\varphi\|_2}
 =2\sqrt{2}\,\frac{\|P_{++}\varphi\|_2}{\|\varphi\|_2}.
 \label{strip:equivalence}
\end{equation}
A sequence of nonzero functions is a sequence of \emph{almost
eigenfunctions for $+1$} when the quotient on the left tends to zero.
Thus \eqref{strip:claim} fails in the class
\eqref{strip:class} precisely when the class contains such a sequence.

\subsection{The strip in the frequency plane}

Take $0<\varepsilon<1/8$. Write $D_\varepsilon$ for the part in the
first quadrant of the $\varepsilon$-neighborhood of the segment in
\eqref{strip:segment} below. Following \cite[\S10]{HTV}, set
\begin{equation}
 \widehat{\alpha_\varepsilon}=\psi_\varepsilon
 =\one_{D_\varepsilon},\qquad
 \varphi_\varepsilon=|\alpha_\varepsilon|^2 .
 \label{strip:old}
\end{equation}
The segment has endpoints $(1,0)$ and $(0,1)$. Its equation is
\begin{equation}
 \xi_1+\xi_2=1,\qquad \xi_1,\xi_2\ge0.
 \label{strip:segment}
\end{equation}
The area of $D_\varepsilon$ is comparable to $\varepsilon$.
Its indicator belongs to $L^1\cap L^2$, so $\alpha_\varepsilon$ is
bounded and square-integrable, hence also in $L^4$.

We need the spectrum of the square. In the Fourier integral for
$\alpha_\varepsilon\overline{\alpha_\varepsilon}$, a frequency $\xi$
from the first factor combines with $-\eta$ from the conjugate factor.
Writing $t=\xi-\eta$ yields
\begin{equation}
 \begin{aligned}
 \widehat{\varphi_\varepsilon}(t)
   &=\int_{\mathbb R^2}\psi_\varepsilon(\xi)
          \overline{\psi_\varepsilon(\xi-t)}\,d\xi\\
   &=|D_\varepsilon\cap(D_\varepsilon+t)|.
 \end{aligned}
 \label{strip:overlap}
\end{equation}
This function of the translation $t$ is called the autocorrelation of
$\psi_\varepsilon$. For our indicator, its value is exactly the area
common to the original strip and its translate. Hence
\begin{equation}
 \operatorname{supp}\widehat{\varphi_\varepsilon}
 \subset D_\varepsilon-D_\varepsilon
 =\{\xi-\eta:\xi,\eta\in D_\varepsilon\}.
 \label{strip:difference}
\end{equation}
We can take the strip closed, since its boundary has area zero.
Each of $\xi_1+\xi_2$ and $\eta_1+\eta_2$ differs from one by at most
$\sqrt2\,\varepsilon$. Subtraction cancels the two ones, leaving
\begin{equation}
 |t_1+t_2|
 =|(\xi_1+\xi_2)-(\eta_1+\eta_2)|\le2\sqrt2\,\varepsilon.
 \label{strip:thin}
\end{equation}
Thus taking the modulus square has moved the strip from a line in
the positive quadrant to a neighborhood of the line through the origin
\begin{equation}
 t_1+t_2=0.
 \label{strip:antidiagonal}
\end{equation}

\paragraph{How much of the overlap can lie in the positive quadrant?}
When $t_1,t_2>0$, the sum $t_1+t_2$ controls each coordinate.
Inequality \eqref{strip:thin} confines $t$ to a triangle of area
comparable to $\varepsilon^2$. On the whole plane the possible
translations instead fill a region of length comparable to one and
width comparable to $\varepsilon$. The overlap in \eqref{strip:overlap}
is at most $|D_\varepsilon|\lesssim\varepsilon$ everywhere.

A single overlap calculation gives both lower bounds. Write $\xi=(u,1-u+v)$ and take
$5/8<u<3/4$, $0<v<\varepsilon/4$. These points form a parallelogram
of area $\varepsilon/32$ inside $D_\varepsilon$. For any translation
with $0<t_1<1/2$ and $|t_1+t_2|<\varepsilon/4$, the translated point
$\xi-t$ has parameters $u-t_1$ and $v-(t_1+t_2)$. Its first parameter
lies between $1/8$ and $3/4$, and the second has absolute value less
than $\varepsilon/2$. Hence $\xi-t$ is still in the first quadrant
and within distance $\varepsilon$ of the segment.

The overlap is therefore at least $\varepsilon/32$ throughout a set
of translations of area comparable to $\varepsilon$. This set contains
the positive square $0<t_1,t_2<\varepsilon/8$, of area comparable to
$\varepsilon^2$. Squaring the overlap, integrating and taking square
roots now gives
\begin{equation}
 \begin{aligned}
 \|P_{++}\varphi_\varepsilon\|_2
   &\asymp(\varepsilon^2\cdot\varepsilon^2)^{1/2}
     =\varepsilon^2,\\
 \|\varphi_\varepsilon\|_2
   &\asymp(\varepsilon^2\cdot\varepsilon)^{1/2}
     =\varepsilon^{3/2}.
 \end{aligned}
 \label{strip:rates}
\end{equation}
The first factor under each square root is the squared overlap size.
The second is the area of the relevant frequency region. Substituting
into \eqref{strip:equivalence} gives
\begin{equation}
 \frac{\|(\mathbb H-\mathrm{Id})|\alpha_\varepsilon|^2\|_2}
      {\||\alpha_\varepsilon|^2\|_2}
 \asymp\sqrt{\varepsilon}\longrightarrow0 .
 \label{strip:quasi}
\end{equation}
In this sense the counterexample in Section~10 of \cite{HTV} already
provides nonnegative almost eigenfunctions of the form $|\alpha|^2$
required in \eqref{strip:class}.

\subsection{An indicator for the double Hilbert transform}
\label{strip:indicator-section}

The product BMO norm leads to a more specific question.  To measure
the energy of coefficients indexed by rectangles in an open set $V$,
one naturally tries the input $\one_V$.  Can almost all the Fourier
energy of this very input lie in the two mixed quadrants, even when
$V$ is bounded?

Abakumov, Domelevo, Petermichl and Poltoratski
\cite[Sections~1--2]{ADPP} answered this question affirmatively.
Their example starts in the physical plane.  The indicator of the
infinite strip $|x-y|<\varepsilon$ depends only on $x-y$, so its
partial Hilbert transforms in the two variables are negatives of
one another.  The question is how much of this cancellation survives
when the strip is cut off to give it finite area.  They take
\begin{equation}
\label{ph-strip}
 V_\varepsilon=\{(x,y):|x-y|<\varepsilon,\ |y|<1\},
 \qquad f_\varepsilon=\one_{V_\varepsilon},\qquad
 \|f_\varepsilon\|_2^2=4\varepsilon.
\end{equation}
The assertion that $f_\varepsilon$ is a \emph{quasi-eigenfunction} for
$+1$ means precisely that the following relative error tends to zero.
\begin{equation}
 \frac{\|(\mathbb H-\mathrm{Id})f_\varepsilon\|_2}{\|f_\varepsilon\|_2}
 =2\frac{\|P_{\mathrm{same}}f_\varepsilon\|_2}{\|f_\varepsilon\|_2}
 \longrightarrow 0\qquad(\varepsilon\downarrow0).
 \label{intro:strip}
\end{equation}
The normalization matters because even $\|f_\varepsilon\|_2$ tends to zero.

Here is a direct calculation. Write $a=\one_{(-1,1)}$ and set
$u=(x-y)/\varepsilon$, $v=y$. Substituting $x=v+\varepsilon u$ in the
Fourier integral gives
\begin{equation}
 \widehat f_\varepsilon(\xi_1,\xi_2)
 =\varepsilon\widehat a(\varepsilon\xi_1)\widehat a(\xi_1+\xi_2).
\end{equation}
Make the frequency change $s=\varepsilon\xi_1$, $t=\xi_1+\xi_2$.
Then $d\xi_1\,d\xi_2=\varepsilon^{-1}ds\,dt$, and
$\xi_1\xi_2>0$ means $s(\varepsilon t-s)>0$. Plancherel gives
\begin{equation}
 \frac{\|P_{\mathrm{same}}f_\varepsilon\|_2^2}{\|f_\varepsilon\|_2^2}
 =\frac14\int_{\mathbb R^2}
 \one_{\{s(\varepsilon t-s)>0\}}\,
 |\widehat a(s)|^2|\widehat a(t)|^2\,ds\,dt.
\end{equation}
For every fixed $s\ne0$ and $t$ the expression in the inequality tends
to $-s^2<0$. The product of the two squared Fourier transforms is
integrable, with integral $\|a\|_2^4=4$. Dominated convergence proves
\eqref{intro:strip}.

The same paper gives a dyadic example for the odd sibling shift
\cite[Section~3]{ADPP}.  Divide each side of the unit square into
$2^d$ equal dyadic intervals and keep the squares $K\times K$ on
the diagonal.  A point is retained exactly when the first $d$ binary
digits of its coordinates agree.  This is the comparison that we
will repeat on the tree.

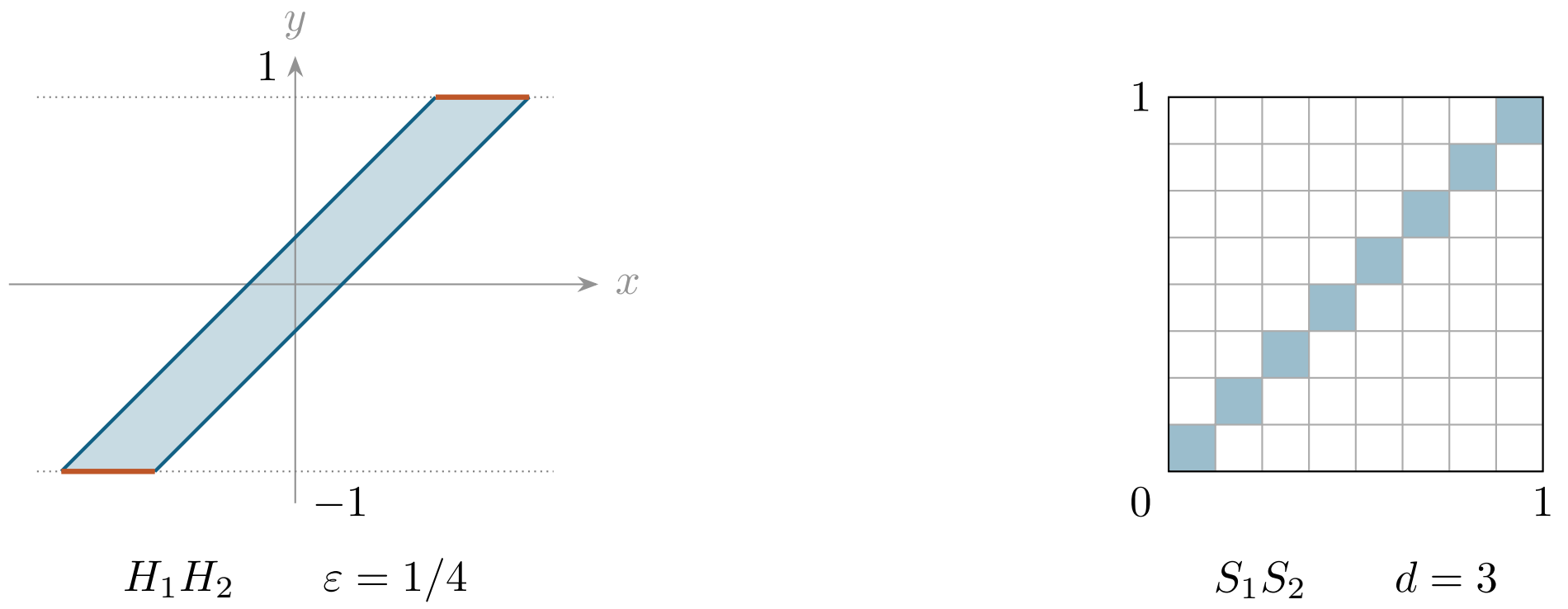
\begin{center}
\begin{tikzpicture}[font=\small,>=Stealth]
\begin{scope}[x=1.5cm,y=1.5cm]
  \fill[stripblue!23] (-1.25,-1)--(-.75,-1)--(1.25,1)--(.75,1)--cycle;
  \draw[gray!85,->] (-1.53,0)--(1.62,0) node[right] {$x$};
  \draw[gray!85,->] (0,-1.17)--(0,1.22) node[above] {$y$};
  \draw[gray,densely dotted] (-1.38,1)--(1.38,1) (-1.38,-1)--(1.38,-1);
  \draw[stripblue,thick] (-1.25,-1)--(.75,1) (-.75,-1)--(1.25,1);
  \draw[striprust,very thick] (.75,1)--(1.25,1) (-1.25,-1)--(-.75,-1);
  \node[anchor=south east] at (0,1) {$1$};
  \node[anchor=north west] at (0,-1) {$-1$};
  \node at (0,-1.58) {$H_1H_2\qquad \varepsilon=1/4$};
\end{scope}
\begin{scope}[shift={(7.0cm,-1.5cm)}, x=3cm,y=3cm]
  \foreach \j in {0,...,7}{
    \fill[stripblue!42] ({\j/8},{\j/8}) rectangle ({(\j+1)/8},{(\j+1)/8});}
  \foreach \j in {0,...,8}{
     \draw[gray!65,thin] ({\j/8},0)--({\j/8},1) (0,{\j/8})--(1,{\j/8});}
  \draw[thin] (0,0) rectangle (1,1);
  \node[below left] at (0,0) {$0$};
  \node[below] at (1,0) {$1$};
  \node[left] at (0,1) {$1$};
  \node at (.5,-.29) {$S_1S_2\qquad d=3$};
\end{scope}
\end{tikzpicture}

{\small The two indicator sets of \cite{ADPP}. The ends of the planar strip
are marked in red.}
\end{center}

\subsection{Comparing the two planar profiles}

A subsequent observation of Volberg relates the two planar examples.
To see what is already visible in the frequency strip, we first write
the physical strip of \cite{ADPP} in coordinates adapted to the
diagonal.  By \eqref{ph-strip},
\begin{equation}
 (x,y)\in V_\varepsilon
 \quad\Longleftrightarrow\quad
 \left(\frac{x-y}{\varepsilon},y\right)\in(-1,1)^2 .
 \label{strip:physical}
\end{equation}
If $a=\one_{(-1,1)}$, its indicator is
\begin{equation}
 f_\varepsilon(x,y)
 =a\!\left(\frac{x-y}{\varepsilon}\right)a(y).
 \label{strip:indicator}
\end{equation}
The first factor confines $x-y$ to an interval of length
$2\varepsilon$. The second confines $y$ to an interval of length two.
The thin direction in physical space is across the diagonal $x=y$.

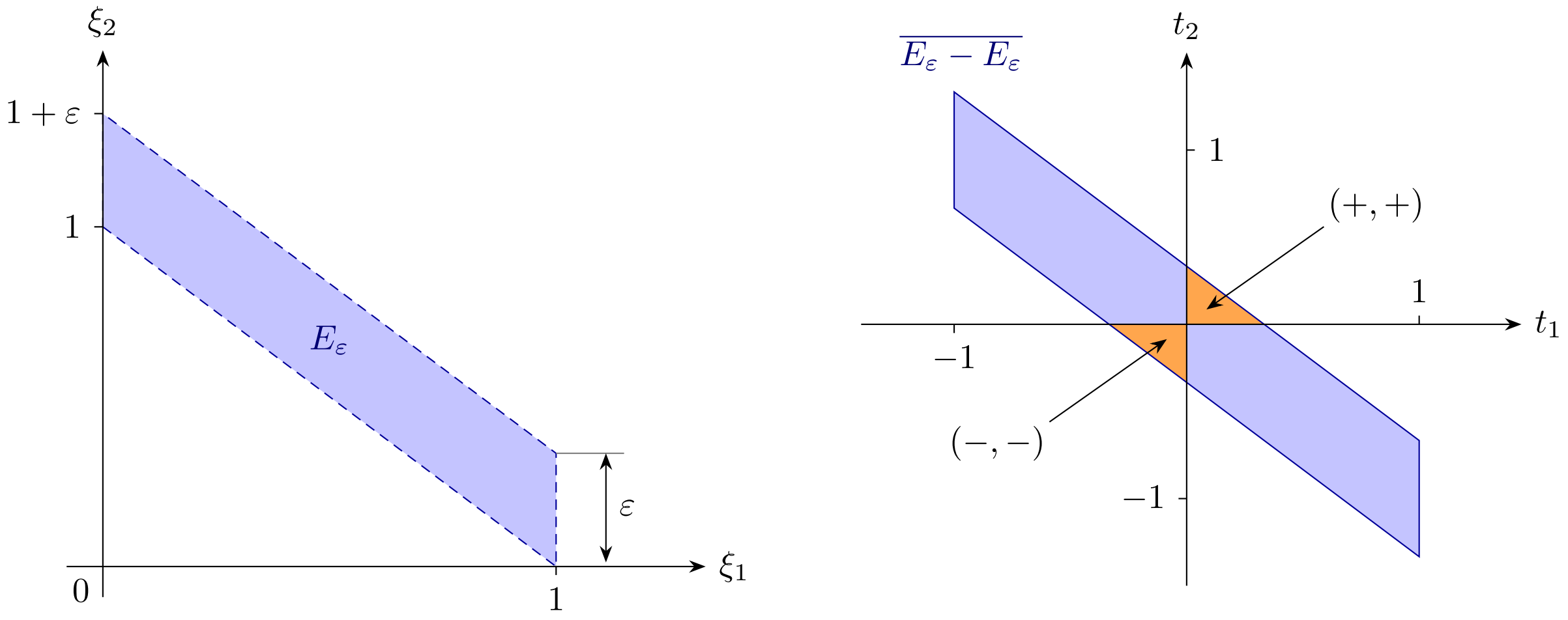
\begin{figure}[htbp]
\centering
\begin{tikzpicture}[font=\small,>=Stealth]
 \begin{scope}[x=4.6cm,y=3.45cm]
   \fill[blue!23] (0,1) -- (1,0) -- (1,{1/3}) -- (0,{4/3}) -- cycle;
   \draw[blue!60!black,densely dashed]
     (0,1) -- (1,0) -- (1,{1/3}) -- (0,{4/3}) -- cycle;
   \draw[->] (-.08,0) -- (1.33,0) node[right] {$\xi_1$};
   \draw[->] (0,-.09) -- (0,1.52) node[above] {$\xi_2$};
   \node[below left] at (0,0) {$0$};
   \draw (1,0) -- (1,-.025) node[below] {$1$};
   \draw (0,1) -- (-.019,1) node[left] {$1$};
   \draw (0,{4/3}) -- (-.019,{4/3}) node[left] {$1+\varepsilon$};
   \node[blue!45!black] at (.5,{2/3}) {$E_\varepsilon$};
   \draw[thin,gray] (1,{1/3}) -- (1.15,{1/3});
   \draw[<->,thin] (1.11,.012) -- (1.11,{1/3})
       node[midway,right] {$\varepsilon$};
 \end{scope}
 \begin{scope}[shift={(11.00cm,2.46cm)},x=2.36cm,y=1.77cm]
   \fill[blue!23] (-1,{4/3}) -- (-1,{2/3})
       -- (1,{-4/3}) -- (1,{-2/3}) -- cycle;
   \fill[orange!70] (0,0) -- ({1/3},0) -- (0,{1/3}) -- cycle;
   \fill[orange!70] (0,0) -- ({-1/3},0) -- (0,{-1/3}) -- cycle;
   \draw[blue!60!black] (-1,{4/3}) -- (-1,{2/3})
       -- (1,{-4/3}) -- (1,{-2/3}) -- cycle;
   \draw[->] (-1.4,0) -- (1.44,0) node[right] {$t_1$};
   \draw[->] (0,-1.5) -- (0,1.56) node[above] {$t_2$};
   \draw (-1,0) -- (-1,-.05) node[below] {$-1$};
   \draw (1,0) -- (1,.05) node[above] {$1$};
   \draw (0,1) -- (.035,1) node[right] {$1$};
   \draw (0,-1) -- (-.035,-1) node[left] {$-1$};
   \node[blue!45!black] at (-.97,1.56) {$\overline{E_\varepsilon-E_\varepsilon}$};
   \draw[->,thin] (.59,.56) node[above right,inner sep=1pt] {$(+,+)$}
     -- (.085,.085);
   \draw[->,thin] (-.59,-.56) node[below left,inner sep=1pt] {$(-,-)$}
     -- (-.085,-.085);
 \end{scope}
\end{tikzpicture}
\caption{The frequency strip and the closure of its difference set, drawn
with $\varepsilon=1/3$. The blue parts on the right have opposite
coordinate signs. Only the two orange triangles have equal signs.}
\label{strip:fig}
\end{figure}

We can recover this geometry directly from the earlier frequency
construction. To make the integrals factor exactly, replace the
neighborhood $D_\varepsilon$ by the parallelogram
\begin{equation}
 E_\varepsilon=\{(u,1-u+v):0<u<1,\ 0<v<\varepsilon\}.
 \label{strip:model}
\end{equation}
This is a variant of the set in \cite{HTV}. It still lies in the
positive quadrant, and its difference set is given by
$|t_1|<1$ and $|t_1+t_2|<\varepsilon$. Indeed, $t_1$ is the
difference of two $u$ values and $t_1+t_2$ is the difference of two
$v$ values. These differences can be chosen independently.
Figure~\ref{strip:fig} shows how the small positive-positive region arises.

Let $\widehat{\beta_\varepsilon}=\one_{E_\varepsilon}$.
The change of variables $(u,v)\mapsto(u,1-u+v)$ has Jacobian one.
In the inverse Fourier integral the phase is
$xu+y(1-u+v)=y+(x-y)u+yv$. We obtain
\begin{equation}
 \begin{aligned}
 \beta_\varepsilon(x,y)
   &=\int_0^1\int_0^\varepsilon
       e\bigl(xu+y(1-u+v)\bigr)\,dv\,du\\
   &=e(y)\left(\int_0^1 e((x-y)u)\,du\right)
            \left(\int_0^\varepsilon e(yv)\,dv\right).
 \end{aligned}
 \label{strip:inverse}
\end{equation}
Write $\operatorname{sinc}(t)=\sin(\pi t)/(\pi t)$ when $t\ne0$ and
$\operatorname{sinc}(0)=1$. Integrating the exponential on an interval
of length $a>0$ gives
$\int_0^a e(tu)\,du=a\,e(at/2)\operatorname{sinc}(at)$.
All the factors of modulus one drop out upon taking absolute squares.
Hence
\begin{equation}
 |\beta_\varepsilon(x,y)|^2
   =\varepsilon^2\operatorname{sinc}^2(x-y)
                       \operatorname{sinc}^2(\varepsilon y).
 \label{strip:sinc}
\end{equation}

The transverse scale here is one and the longitudinal scale is
$1/\varepsilon$. We want them to be $\varepsilon$ and one. Dilate
both coordinates by the same factor. This leaves the relative error
in \eqref{strip:equivalence} unchanged, because the multiplier in
\eqref{strip:multiplier} is constant along each ray, and both $L^2$
norms acquire the same factor. A scalar multiplier also cancels in the
quotient. Thus we may use
\begin{equation}
 \Phi_\varepsilon(x,y)
   =\varepsilon^{-2}
       \left|\beta_\varepsilon\left(\frac{x}{\varepsilon},
                                    \frac{y}{\varepsilon}\right)\right|^2 .
 \label{strip:dilation}
\end{equation}
The comparison can now be read directly from the two formulas
\begin{align}
 \Phi_\varepsilon(x,y)
  &=\operatorname{sinc}^2\!\left(\frac{x-y}{\varepsilon}\right)
                       \operatorname{sinc}^2(y), \label{strip:soft}\\
 f_\varepsilon(x,y)
  &=\one_{(-1,1)}\!\left(\frac{x-y}{\varepsilon}\right)
                       \one_{(-1,1)}(y). \label{strip:hard}
\end{align}
The direction and the two scales coincide.  The squared sinc profile
is positive almost everywhere, so taking its support gives the entire
plane.  In \eqref{strip:hard} the function is exactly one on
$V_\varepsilon$ and zero outside it.  This difference will matter when
we multiply the tests along a path.

\subsection{A single statement for both profiles}

\begin{proposition}\label{strip:proposition}
Let $F,G\in L^2(\mathbb R)$ be nonzero. For $\varepsilon>0$ put
\begin{equation}
 f_\varepsilon(x,y)
    =F\!\left(\frac{x-y}{\varepsilon}\right)G(y).
 \label{strip:general}
\end{equation}
Then
\begin{equation}
 \lim_{\varepsilon\downarrow0}
 \frac{\|(\mathbb H-\mathrm{Id})f_\varepsilon\|_2}
      {\|f_\varepsilon\|_2}=0.
 \label{strip:generallimit}
\end{equation}
\end{proposition}

\begin{proof}
Put $u=(x-y)/\varepsilon$ and $v=y$. Then $x=\varepsilon u+v$
and $dx\,dy=\varepsilon\,du\,dv$. Applying the substitution to the
squared norm gives $\|f_\varepsilon\|_2^2
=\varepsilon\|F\|_2^2\|G\|_2^2$. Applying it to the Fourier transform
gives
\begin{equation}
 \widehat f_\varepsilon(\xi_1,\xi_2)
  =\varepsilon\widehat F(\varepsilon\xi_1)
                    \widehat G(\xi_1+\xi_2).
 \label{strip:transform}
\end{equation}
For profiles in $L^1\cap L^2$ this follows by separating
the integrals in $u$ and $v$. For general $L^2$ profiles, first truncate
each to a bounded interval. The norm formula just proved and the
triangle inequality give convergence of the corresponding products
in $L^2$. Plancherel's theorem gives the same convergence on the
Fourier side.

In frequency space write $s=\varepsilon\xi_1$ and $t=\xi_1+\xi_2$.
Then $\xi_1=s/\varepsilon$, $\xi_2=t-s/\varepsilon$, and
$d\xi_1\,d\xi_2=\varepsilon^{-1}ds\,dt$. Thus $\xi_1\xi_2>0$ is
equivalent to $s(\varepsilon t-s)>0$. On these quadrants the multiplier
of $\mathbb H-\mathrm{Id}$ is $-2$, and it is zero on the other two.
Using \eqref{strip:transform} and dividing by the squared norm yields
\begin{equation}
 \begin{aligned}
 &\frac{\|(\mathbb H-\mathrm{Id})f_\varepsilon\|_2^2}
        {\|f_\varepsilon\|_2^2}\\
 &\qquad=\frac{4}{\|F\|_2^2\|G\|_2^2}
  \int_{\mathbb R^2}\one_{\{s(\varepsilon t-s)>0\}}
     |\widehat F(s)|^2|\widehat G(t)|^2\,ds\,dt.
 \end{aligned}
 \label{strip:dct}
\end{equation}
For every fixed $s\ne0$ and $t$, the expression $s(\varepsilon t-s)$
tends to $-s^2<0$. The indicator therefore tends to zero almost
everywhere. The product $|\widehat F(s)|^2|\widehat G(t)|^2$ is
integrable with integral $\|F\|_2^2\|G\|_2^2$. Dominated convergence
proves \eqref{strip:generallimit}.
\end{proof}

Taking $F=G=\operatorname{sinc}^2$ gives \eqref{strip:soft}, while
$F=G=\one_{(-1,1)}$ gives \eqref{strip:hard}.  Volberg's example meets
the analytic constraint \eqref{strip:class} used below.  The indicators
of \cite{ADPP} let us count paths and measure energy on the same set.
For unbounded strips, \cite[Theorem~3]{ADPP} also gives exact invariance
in the sense of slices, even for strips bent along $x=y-1/y$.

\subsection{What the commutator sees when its input is the symbol}

Let $G$ now denote a function on the plane, with
$G\in L^2(\mathbb R^2)\cap L^\infty(\mathbb R^2)$ and
$\widehat G$ supported in the closed positive quadrant. Put
$B=G+\overline G$, so $B$ is real. Define $M_B f=Bf$,
$[A,T]=AT-TA$ and $C_B^H=[[M_B,H_1],H_2]$. We will evaluate this
operator on the particular input $B$.

To see which products contribute, consider an input of frequency
signs $(a_1,a_2)$ and project its output onto signs $(b_1,b_2)$,
where all signs are numbers in $\{-1,1\}$. In the first commutator
the Hilbert multiplier is $-ia_1$ before multiplication and $-ib_1$
after multiplication. Subtracting the two orders introduces the factor
$-i(a_1-b_1)$. The second commutator introduces $-i(a_2-b_2)$.
Their product vanishes if either sign stays the same.

For output in the positive-positive quadrant, the only possible input
therefore has signs $(-,-)$, and the factor is $(2i)^2=-4$.
The corresponding part of the input $B$ is $\overline G$.
The Fourier support of $\overline G^{\,2}$ lies in the closed
negative quadrant because the two frequencies add. Consequently
\begin{equation}
 \begin{aligned}
 P_{++}C_B^H B
   &=-4P_{++}(B\overline G)\\
   &=-4P_{++}(|G|^2+\overline G^{\,2})
    =-4P_{++}|G|^2 .
 \end{aligned}
 \label{strip:block}
\end{equation}
The input has no mixed-sign components, so the output has none either.
The Hilbert transforms preserve real functions. The negative-negative
output is therefore the conjugate of the positive-positive one.
These outputs are orthogonal and have equal norms, which gives
\begin{equation}
 \|C_B^H B\|_2^2
   =2\cdot4^2\|P_{++}|G|^2\|_2^2
   =32\|P_{++}|G|^2\|_2^2 .
 \label{strip:both}
\end{equation}
Apply \eqref{strip:energy} to the real function $\varphi=|G|^2$.
The coefficient there is $8$. We got the identity
\begin{equation}
 \|C_B^H B\|_2
    =2\|(\mathbb H-\mathrm{Id})|G|^2\|_2 .
 \label{strip:identity}
\end{equation}

In particular, take $G=\alpha_\varepsilon$ from \eqref{strip:old}.
By \eqref{strip:quasi}, the quotient
$\|C_B^H B\|_2/\|G\|_4^2$ tends to zero. Thus a lower estimate
deduced by requiring $P_{++}|G|^2$ to capture a fixed fraction of
the $L^2$ norm of $|G|^2$ fails on these examples.

There is an important distinction between this conclusion and a
statement about the full commutator. Testing on $B$ gives only
$\|C_B^H B\|_2/\|B\|_2\le\|C_B^H\|$. Smallness on that input still
allows a different unit vector to have a large image. Section~10
of \cite{HTV} isolates a problem with the lower estimate in \cite{FL}.
A counterexample to the full BMO characterization would also require
control of the supremum over \emph{all inputs} and a separate estimate
of the product BMO norm.

To estimate the dyadic operator on arbitrary inputs, we will ask what
remains of a strip after multiplying it by a function of the preceding
digits. The key estimate is \eqref{emb:strip}.

\clearpage
\section{Dyadic intervals, the sibling shift and product BMO}\label{intro:basis}

At each vertex we will put a copy of the dyadic diagonal of
\cite[Section~3]{ADPP} in a fresh pair of blocks of binary digits.
When we arrive at a vertex we may already have imposed conditions at
its ancestors. We therefore need a strip estimate that remains valid
after multiplication by an arbitrary function of the digits that came
before it. This stronger requirement is the subject of
Proposition~\ref{emb:prop}.

\subsection{Averages, norms and projections used in the proofs}

Some notation will recur for functions, vectors and random variables.
Let $\mu$ be the measure under consideration. In Euclidean space it
is usually length or area. On a probability space it has total mass
one, and we write $\mathbb E f$ for $\int f\,d\mu$. For $1\le u<\infty$
the $L^u$ norm is defined by
\begin{equation}
 \|f\|_{L^u(\mu)}=\left(\int |f|^u\,d\mu\right)^{1/u}.
\end{equation}
The norm $\|f\|_\infty$ is the least upper bound on $|f|$ after sets
of measure zero are disregarded. Saying that $f$ is supported in $E$
means that it vanishes almost everywhere outside $E$. The frequency
support of $f$ refers to the support of $\widehat f$.

For a finite or countable set $J$, counting measure gives the sequence
norm $\|a\|_{\ell^2(J)}=(\sum_{j\in J}|a_j|^2)^{1/2}$. The same
Cauchy--Schwarz inequality applies to integrals and to sums. In particular,
\begin{equation}
 \left|\int f\overline g\,d\mu\right|\le\|f\|_2\|g\|_2,\qquad
 \left(\sum_{j=1}^m |a_j|\right)^2\le m\sum_{j=1}^m |a_j|^2.
\end{equation}
For the second estimate take the other vector to be $(1,\ldots,1)$.
This accounts for several factors counting leaves later in the proof.

Two vectors are orthogonal when their inner product is zero.
An orthogonal projection $P$ onto a closed subspace $E$ keeps the
component of $f$ that lies in $E$. The remainder $f-Pf$ is orthogonal
to every vector in $E$. Expanding the square gives
\begin{equation}
 \|f\|_2^2=\|Pf\|_2^2+\|f-Pf\|_2^2,\qquad \|Pf\|_2\le\|f\|_2 .
\end{equation}
An operator satisfying the last inequality is called a contraction.
Projecting twice has the same effect as projecting once, and a projection
can be moved across the inner product. In symbols,
\begin{equation}
 P^2=P,\qquad \langle Pf,g\rangle=\langle f,Pg\rangle .
\end{equation}
The latter equality follows by replacing $f$ and $g$ by their components
in $E$ on the respective sides. For an orthonormal basis $(v_j)$ of
$E$, meaning mutually orthogonal unit vectors whose finite linear
combinations are dense in $E$, this gives
\begin{equation}
 Pf=\sum_j\langle f,v_j\rangle v_j,\qquad
 \|Pf\|_2^2=\sum_j|\langle f,v_j\rangle|^2.
\end{equation}
Here density means approximation to arbitrary accuracy in the norm.
The first sum converges in $L^2$. When $E$ is the entire space the
second identity is called Parseval's identity.

A particular projection will be used many times. Suppose a partition
splits the space into countably many disjoint sets $Q$ of finite positive
measure. On each $Q$ replace $f$ by its average there,
\begin{equation}
 (Pf)(z)=\frac1{\mu(Q)}\int_Q f\,d\mu,\qquad z\in Q.
\end{equation}
The integral of $f-Pf$ over each $Q$ is zero. Thus $f-Pf$ is orthogonal
to all square-integrable functions constant on those pieces. On a
probability space $Pf$ is the conditional expectation given the piece
containing the point. For an indicator this is the conditional probability,
\begin{equation}
 (P\one_A)(z)=\frac{\mu(A\cap Q)}{\mu(Q)}\quad(z\in Q).
\end{equation}
We will use different partitions for the points of the square, for the
outcomes of all the tests, and for the points on a surviving path.

\subsection{How a binary prefix specifies an interval}

For integers $j,m$ the interval $[m2^{-j},(m+1)2^{-j})$ is called
\emph{dyadic}. Its length is $2^{-j}$ and its depth is $j$. We write
$\mathcal D_j$ for the collection at depth $j$ and
$\mathcal D=\bigcup_{j\in\mathbb Z}\mathcal D_j$ for the grid on the
whole line. Each interval $I$ has two children $I_-$ and $I_+$, its
left and right halves. The unique dyadic interval of twice its length
containing it is its parent. The other child of that parent is its sibling.

\begin{figure}[!ht]
\centering
\begin{tikzpicture}[x=.84cm,y=.84cm,font=\small,>=Stealth]
 \newcommand{\prefixframe}{%
  \draw[semithick] (0,0) rectangle (4,4);
  \node[below left,inner sep=2pt] at (0,0) {$0$};
  \node[below] at (4,0) {$1$};
  \node[left] at (0,4) {$1$};
  \node[right,inner sep=2pt] at (4,.25) {$x$};
  \node[above,inner sep=2pt] at (.25,4) {$y$};}
 \fill[stripblue!22] (0,0) rectangle (2,4);
 \draw[stripblue,thick] (2,0)--(2,4);
 \prefixframe
 \node[below] at (2,0) {$\frac12$};
 \node at (2,4.84) {$x=.0\ldots$};
 \node[below] at (2,-.64) {Left half};
 \draw[->,thick,black!60] (4.38,2)--(5.32,2);
 \begin{scope}[shift={(5.8,0)}]
  \fill[stripblue!22] (1,0) rectangle (2,4);
  \draw[stripblue,thick] (1,0)--(1,4) (2,0)--(2,4);
  \prefixframe
  \node[below] at (1,0) {$\frac14$};
  \node[below] at (2,0) {$\frac12$};
  \node at (2,4.84) {$x=.01\ldots$};
  \node[below] at (2,-.64) {Right half of that half};
 \end{scope}
 \draw[->,thick,black!60] (10.18,2)--(10.95,2);
 \begin{scope}[shift={(11.6,0)}]
  \fill[stripblue!22] (1,0) rectangle (2,4);
  \fill[striprust!19] (0,2) rectangle (4,4);
  \draw[stripblue,thick] (1,0)--(1,4) (2,0)--(2,4);
  \draw[striprust,thick] (0,2)--(4,2);
  \fill[stripblue] (1,2) rectangle (2,4);
  \node[text=white] at (1.5,3) {$Q$};
  \prefixframe
  \node[below] at (1,0) {$\frac14$};
  \node[below] at (2,0) {$\frac12$};
  \node[left] at (0,2) {$\frac12$};
  \node at (2,4.84) {$x=.01\ldots,\ y=.1\ldots$};
  \node[below] at (2,-.64) {Keep the upper half};
 \end{scope}
\end{tikzpicture}
\caption{The $x$-prefix $01$ selects a vertical band and the $y$-prefix $1$
selects a horizontal band. Their dark intersection $Q$ has width $1/4$
and height $1/2$. No equality test has been imposed.}
\label{fig:emb-prefix}
\end{figure}
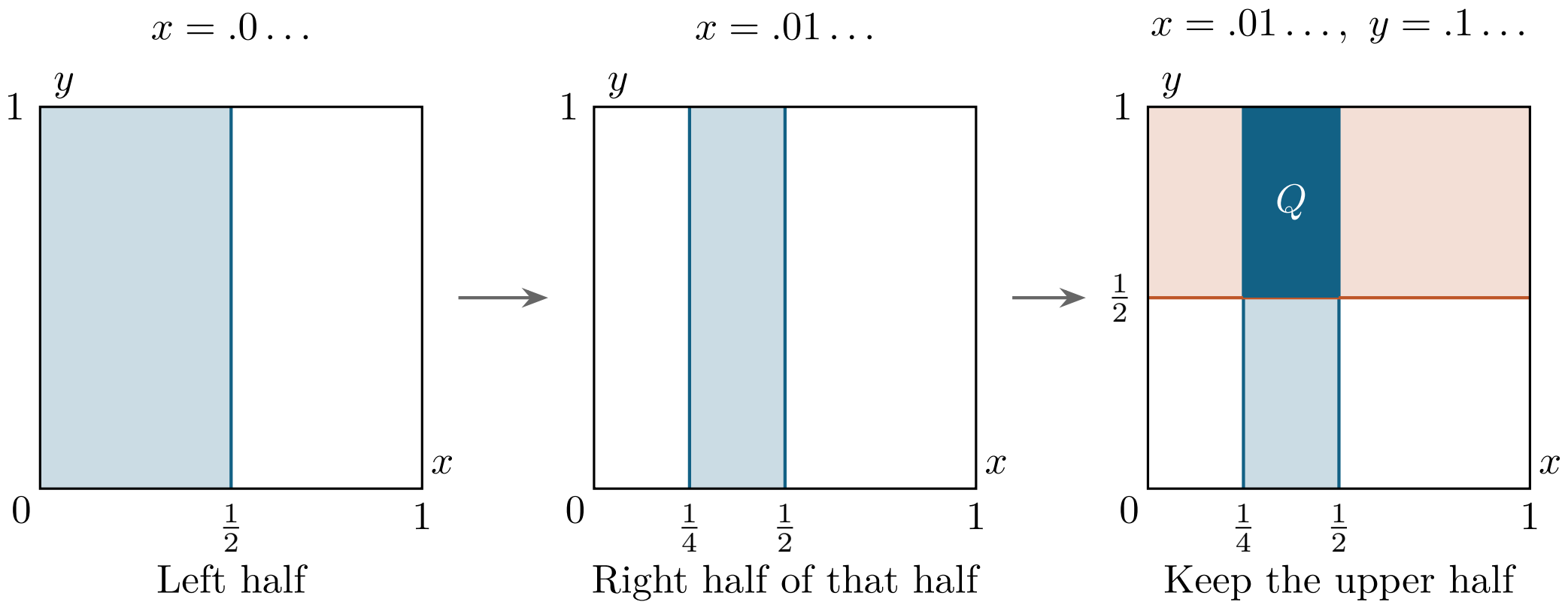

In $[0,1)$ use the binary expansion ending in zeros whenever there are
two choices. Specifying the first $j$ binary digits, called the prefix,
amounts to specifying a single interval,
\begin{equation}
 x=\sum_{r\ge1}x_r2^{-r},\qquad
 m=\sum_{r=1}^j x_r2^{j-r},\qquad
 x\in[m2^{-j},(m+1)2^{-j}).
\end{equation}
Uniform Lebesgue measure assigns probability $2^{-j}$ to each such
prefix. If we specify just $b$ of the first $j$ digits there are $2^{j-b}$
compatible prefixes. Their total probability is $2^{-b}$. This is why
the digits are independent fair bits. On $Q_0=[0,1)^2$ we use area as
probability, so the two coordinate lists of bits are also independent.
A product of two dyadic intervals is a dyadic rectangle, also called a
box. Fixing the first few digits of each coordinate gives a
\emph{prefix rectangle}, an atom of the corresponding partition.
Figure~\ref{fig:emb-prefix} illustrates this one digit at a time.

\subsection{Haar functions and the shift}

The $L^2$-normalized Haar function on $I$ and its version of height one are
\begin{equation}
 h_I=|I|^{-1/2}(\one_{I_+}-\one_{I_-}),\qquad
 h_I^\infty=\sqrt{|I|}\,h_I .
 \label{intro:haar}
\end{equation}
Its integral is zero and $\int |h_I|^2=1$. Two distinct dyadic intervals
are disjoint or one lies in a half of the other. In the second case the
larger interval's Haar function is constant on the smaller interval,
so the zero integral proves orthogonality.

To see completeness, suppose $f\in L^2(\mathbb R)$ is orthogonal to
every $h_I$. Then its averages on the two children of every $I$ agree
and equal the parent average. The average on a fixed interval therefore
equals the average on any of its ancestors $K$. By Cauchy--Schwarz,
\begin{equation}
 \left|\frac1{|K|}\int_K f\right|\le |K|^{-1/2}\|f\|_2
 \longrightarrow0\qquad(|K|\longrightarrow\infty).
\end{equation}
All dyadic averages vanish. Finite linear combinations of indicators of
bounded dyadic intervals are dense in $L^2$, as one sees by approximating
continuous functions of compact support on finer grids. Thus $f=0$.
This proves that the Haar family is an orthonormal basis. In the plane
we use $h_{I\times J}=h_I\otimes h_J$. Taking expansions first in one
coordinate and then in the other gives the tensor basis.

Define the odd sibling shift $S$ by
\begin{equation}
 S h_{I_-}=-h_{I_+},\qquad S h_{I_+}=h_{I_-}.
 \label{intro:shift}
\end{equation}
The word \emph{odd} refers to the change of sign when we reverse the
exchange. On the ordered basis $(h_{I_-},h_{I_+})$ the matrix is
\begin{equation}
 \begin{pmatrix}0&1\\-1&0\end{pmatrix}.
\end{equation}
This matrix preserves lengths, its square is minus the identity and
its conjugate transpose is its negative. The same holds on the
orthogonal sum over sibling pairs. In particular
\begin{equation}
 \|Sf\|_2=\|f\|_2,\qquad S^2=-\mathrm{Id},\qquad S^*=-S .
 \label{intro:shift-properties}
\end{equation}
Here $S^*$ is the adjoint defined by
$\langle Sf,g\rangle=\langle f,S^*g\rangle$. An operator with $S^*=-S$
is called skew-adjoint. The transform $H$ has the same three properties
by \eqref{intro:H}. Both operators send real functions to real functions.
For $H$ this follows from the conjugate symmetry
$\widehat f(-\xi)=\overline{\widehat f(\xi)}$ of a real function.

\subsection{Which sign is being projected onto?}

For $T=S$ or $T=H$ and $\sigma\in\{-1,1\}$ put
$P^T_\sigma=(\mathrm{Id}-i\sigma T)/2$ in one variable. The identities
above give
\begin{equation}
 (P^T_\sigma)^*=P^T_\sigma,\qquad (P^T_\sigma)^2=P^T_\sigma,
 \qquad TP^T_\sigma=i\sigma P^T_\sigma .
\end{equation}
For example, $T(\mathrm{Id}-i\sigma T)=T+i\sigma\mathrm{Id}$, which
is $i\sigma(\mathrm{Id}-i\sigma T)$. Each $P^T_\sigma$ fixes the vectors
of eigenvalue $i\sigma$ and annihilates those of eigenvalue $-i\sigma$.
The projections add to the identity. The two coordinate operators
commute, so imposing both signs gives the joint orthogonal projection
\begin{equation}
 P^T_{\sigma\tau}
 =\tfrac14(\mathrm{Id}-i\sigma T_1)(\mathrm{Id}-i\tau T_2),
 \qquad \sigma,\tau\in\{-1,1\}.
 \label{intro:signs}
\end{equation}
We abbreviate the signs by $++,+-,-+,--$. A plus sign means eigenvalue
$+i$. For $H$, a \emph{positive frequency} instead has eigenvalue $-i$.
In particular, the projection onto positive frequencies in both planar
variables is $P^H_{--}$.

\subsubsection*{The indicator for the double sibling shift}

We can now see the cancellation on the dyadic strip of
\cite[Section~3]{ADPP}.  Write $I_0=[0,1)$, let $\mathcal D_j$ be the
dyadic subintervals of $I_0$ of length $2^{-j}$ and put $p=2^{-d}$,
$d\ge1$.  For the strip in Section~\ref{strip:indicator-section} we have
\[
 W_d=\sum_{K\in\mathcal D_d}\one_K\otimes\one_K
     =p\left(\one_{I_0^2}+
        \sum_{j=0}^{d-1}\sum_{K\in\mathcal D_j} h_K\otimes h_K\right).
\]
Indeed, if the first $j$ digits agree then the conditional probability
of a complete match is $2^jp$.  The next comparison doubles this
probability on the two diagonal children of $K\times K$ and makes it
zero on the other two.  The resulting change on $K\times K$ is
$p\,h_K\otimes h_K$.

Put $D=S_1S_2$.  For $j\ge1$ each interval in the inner sum occurs
together with its sibling.  The two minus signs in
\eqref{intro:shift} cancel, so $D$ exchanges the two tensors.
Thus only $R=\one_{I_0^2}+h_{I_0}\otimes h_{I_0}$ contributes to the
error.  The two terms of $R$ are orthogonal unit vectors and $DR$
vanishes on $I_0^2$.  Indeed, $S$ sends $h_{I_0}$ to the sibling
interval and the Haar expansion of $\one_{I_0}$ uses only strict
ancestors of $I_0$, whose siblings are disjoint from $I_0$.  Hence
\[
 \frac{\|(D-\mathrm{Id})W_d\|_2^2}{\|W_d\|_2^2}
 =\frac{p^2\|DR-R\|_2^2}{p}=4p .
\]
This is the dyadic counterpart of \eqref{intro:strip}.  The equal-sign
projections $P^S_{++}$ and $P^S_{--}$ both annihilate the part fixed
by $D$.  In Section~\ref{emb:start} we repeat this calculation inside
rectangles on which the earlier digits are fixed.  The cancellation
survives multiplication by any function constant on those rectangles.

\subsection{Coefficient energy and the sets used to measure it}

BMO stands for bounded mean oscillation. In these notes its product
version is defined using coefficients. Take an orthonormal tensor basis
$(v_R)$ indexed by dyadic rectangles $R$. We will use the Haar basis
$v_R=h_R$. For a set $\Omega$ of
finite positive measure define the \emph{cut} by
\begin{equation}
 b_\Omega=\sum_{R\subset\Omega}\langle b,v_R\rangle v_R,\qquad
 \|b_\Omega\|_2^2=\sum_{R\subset\Omega}|\langle b,v_R\rangle|^2 .
 \label{intro:cut}
\end{equation}
The second equality is orthogonality. Here and throughout, $\subset$
allows equality. We retain a coefficient when its whole indexing rectangle
is contained in $\Omega$. In particular $b_\Omega$ need not equal
$\one_\Omega b$. A Haar function supported on a larger rectangle
can be nonzero on $\Omega$ even when its coefficient is omitted.

The squared product and rectangular BMO seminorms are
\begin{align}
 \|b\|_{\BMO_{\mathrm{prod}}}^2
   &=\sup_{\Omega\ \mathrm{open},\ 0<|\Omega|<\infty}
     \frac{\|b_\Omega\|_2^2}{|\Omega|},\label{intro:product}\\
 \|b\|_{\BMO_{\mathrm{rect}}}^2
   &=\sup_{Q\ \mathrm{rectangle},\ 0<|Q|<\infty}
     \frac{\|b_Q\|_2^2}{|Q|}.\label{intro:rect}
\end{align}
Rectangles have sides parallel to the axes. A superscript $d$ will
indicate the Haar basis. The unrestricted collection of open sets
allows many overlapping rectangles of very different shapes.

Here are two useful ways to compute the suprema.
\begin{enumerate}[leftmargin=2em]
\item For the product supremum, take finitely many terms from the energy
of an open set and let $U$ be the union of their rectangles. Their energy
is included in $\|b_U\|_2^2$ and $|U|\le |\Omega|$. Increasing the finite
selection recovers the whole sum of nonnegative terms. Conversely,
for any such $U$ and any $\delta>0$ there is an open $V\supset U$ with
$|V|\le(1+\delta)|U|$ by outer regularity of Lebesgue measure. Thus
\begin{equation}
 \frac{\|b_V\|_2^2}{|V|}\ge
 \frac{1}{1+\delta}\frac{\|b_U\|_2^2}{|U|}.
\end{equation}
Letting $\delta$ decrease to zero shows that the same supremum is obtained
using finite unions of dyadic rectangles. We use this interpretation
when saying that a half-open union attains the supremum.
\item For a single rectangle, partition each side into its maximal dyadic
subintervals, up to endpoints. Every dyadic interval contained in that
side lies in one of them, since we can ascend the chain of parents until
the next parent would leave the side. Their products are disjoint dyadic
boxes $Q_j$. Every coefficient counted for the rectangle belongs to
one box. If $\|b_{Q_j}\|_2^2\le C|Q_j|$ for each $j$, adding gives
$\|b_Q\|_2^2\le C|Q|$. This reduces the rectangular supremum to dyadic boxes.
\end{enumerate}

\subsection{The dyadic statement we will prove}

For the remainder of the construction $n\ge2$ is an integer and
$q=2^d\ge n^2$ is a power of two. Write $p=1/q$ and define
\begin{equation}
 r_1=1,\qquad r_{j+1}=1-(1-pr_j)^q .
 \label{intro:r}
\end{equation}
The probabilistic meaning of $r_j$ will follow from the tree.
We write $X_n\sim Y_n$ if $X_n/Y_n\to1$, $X=O(Y)$ if $|X|\le C|Y|$
with a constant uniform in the indicated limit, and $X=o(Y)$ if
$X/Y\to0$. The notation $X\asymp Y$ for positive quantities means
that both ratios are bounded above. An absolute constant is independent
of the varying parameters.

\begin{theorem}[BMO and operator norm bounds from Theorem 1.1 of \cite{SC}]\label{intro:dyad}
There is a real finite linear combination $b_n$ of Haar tensors and a
finite union $U$ of dyadic rectangles with
\begin{equation}
 |U|=pr_n,\qquad (b_n)_U=b_n,\qquad \|b_n\|_2^2=p .
\end{equation}
They satisfy
\begin{align}
 \|b_n\|_{\BMO_{\mathrm{prod}}^d}^2
     &=\frac{\|b_n\|_2^2}{|U|}=\frac1{r_n}\sim\frac n2,
 &\|b_n\|_{\BMO_{\mathrm{rect}}^d}&=1,\\
 4\le\|C_{b_n}^S\|&<24 .
\end{align}
The asymptotic is along $n\to\infty$ with $q=q(n)\ge n^2$.
\end{theorem}

First we build the rectangles and their coefficients. Then we compute
the two BMO quantities. Finally we estimate the operator norm for
arbitrary real weights and specialize to unit weights.

\section{The ordered tree and an example with four leaves}
\label{tree:start}

Every leaf in the construction already has a path leading to it. We will
use digits of a point $(x,y)$ to decide which of these paths survive at
that point. The same point can have several surviving paths. We begin
with the tree itself, before any digits have been read.

\subsection{Vertices, addresses and paths}

Recall our parameters
\begin{equation}
 q=2^d,\qquad p=\frac1q,\qquad q\ge n^2,\qquad n\ge2.
 \label{eq:first-q-p}
\end{equation}
A \emph{rooted tree} starts with a single vertex $r$, called the root.
Each new vertex is joined to one vertex in the preceding level, called
its parent. The new vertex is a child of that parent. We put $r$ at
level $1$ and end at level $n$. The tree is full and $q$-ary here in
the sense that every vertex before level $n$ has exactly $q$ children.
The tree is \emph{ordered} because the children of each vertex are
listed in a prescribed order. We give them the labels
\begin{equation}
 0,1,\ldots,q-1.
 \label{eq:first-child-labels}
\end{equation}
An \emph{address} records the successive child labels on the way from
the root to a vertex. The root has the empty address, denoted by
$\varnothing$. A vertex at level $j$ has an address of length $j-1$.
For example, the address $(2,0)$ means the child labeled $0$ of the
child labeled $2$ of the root, when $n\ge3$. Identifying a vertex with
its address, the set of vertices is
\begin{equation}
 \mathcal V=\bigcup_{a=0}^{n-1}\{0,1,\ldots,q-1\}^a,
 \qquad \{0,1,\ldots,q-1\}^0=\{\varnothing\}.
\end{equation}
A \emph{leaf}, or terminal vertex, has no children. Here every leaf is
at level $n$. All leaves will be used. Their set is
\begin{equation}
 \mathcal L=\{\text{all terminal vertices of the tree}\}
           =\{0,1,\ldots,q-1\}^{n-1}.
 \label{eq:first-all-leaves}
\end{equation}
There are $q$ choices at each of the $n-1$ steps, so
\begin{equation}
 |\mathcal L|=q^{n-1}.
 \label{eq:first-number-leaves}
\end{equation}
The path $[k]$ from the root to a leaf $k=(i_1,\ldots,i_{n-1})$ includes
both endpoints. It consists of all initial segments of its address,
\begin{equation}
 [k]=\{\varnothing\}\cup\{(i_1,\ldots,i_j):1\le j\le n-1\},
 \qquad |[k]|=n .
\end{equation}
A proper ancestor of a vertex $v$ has an address that is a strictly
shorter initial segment of the address of $v$. In that case $v$ is its
descendant. The subtree of a vertex contains that vertex and all its
descendants.

\subsection{The two vertex lists}

Place the vertices in two lists, H for horizontal and V for vertical.
These are the $x$-list and the $y$-list of the manuscript. In each list
record a vertex before its descendants. Complete the entire subtree of
one child before starting the subtree of the next child. This procedure
is called a \emph{depth-first preorder traversal}.
In the H-list the child subtrees are traversed in the order
\begin{equation}
 0,1,\ldots,q-1,
 \label{eq:first-H-child-order}
\end{equation}
whereas in the V-list they are traversed in the reverse order
\begin{equation}
 q-1,q-2,\ldots,0.
 \label{eq:first-V-child-order}
\end{equation}
Write $u\prec_H v$ when $u$ appears before $v$ in the H-list, and write
$u\prec_V v$ when $u$ appears before $v$ in the V-list.

If $u$ is a proper ancestor of $v$, then the preorder rule gives
\begin{equation}
 u\prec_H v\qquad\text{and}\qquad u\prec_V v.
 \label{eq:first-ancestor-orders}
\end{equation}
Two vertices are \emph{incomparable} if neither address is an
initial segment of the other. For incomparable $u,v$, let $w$ be their
last common ancestor, the vertex whose address is their longest common
initial segment. Write juxtaposition for concatenating addresses. For
some child labels $i,j$ and possibly empty suffixes $u',v'$ we have
\begin{equation}
 u=w\,i\,u',\qquad v=w\,j\,v',\qquad i\ne j.
 \label{eq:first-incomparable-addresses}
\end{equation}
If $i<j$, the entire $i$-subtree is traversed before the entire $j$-subtree in the H-list, but
the reverse happens in the V-list.  Hence
\begin{equation}
 i<j
 \quad\Longrightarrow\quad
 u\prec_H v\quad\text{and}\quad v\prec_V u.
 \label{eq:first-opposite-orders}
\end{equation}
Thus ancestors come first in both lists, whereas incomparable
vertices have opposite orders. For leaves we will write $k<l$ if
$k\prec_H l$.

\subsection{The tree and an example of a leaf}

Take the smallest example allowed by the parameters,
\begin{equation}
 q=4,\qquad d=2,\qquad n=2.
 \label{eq:first-small-parameters}
\end{equation}
The tree consists of a root $r$ and four terminal children
\begin{equation}
 k_0,k_1,k_2,k_3.
 \label{eq:first-four-leaves}
\end{equation}
Every one of these terminal vertices is a leaf and every one will later contribute its own set
$A_k$, rectangle family $\mathcal R_k$, and Haar portion of the symbol.

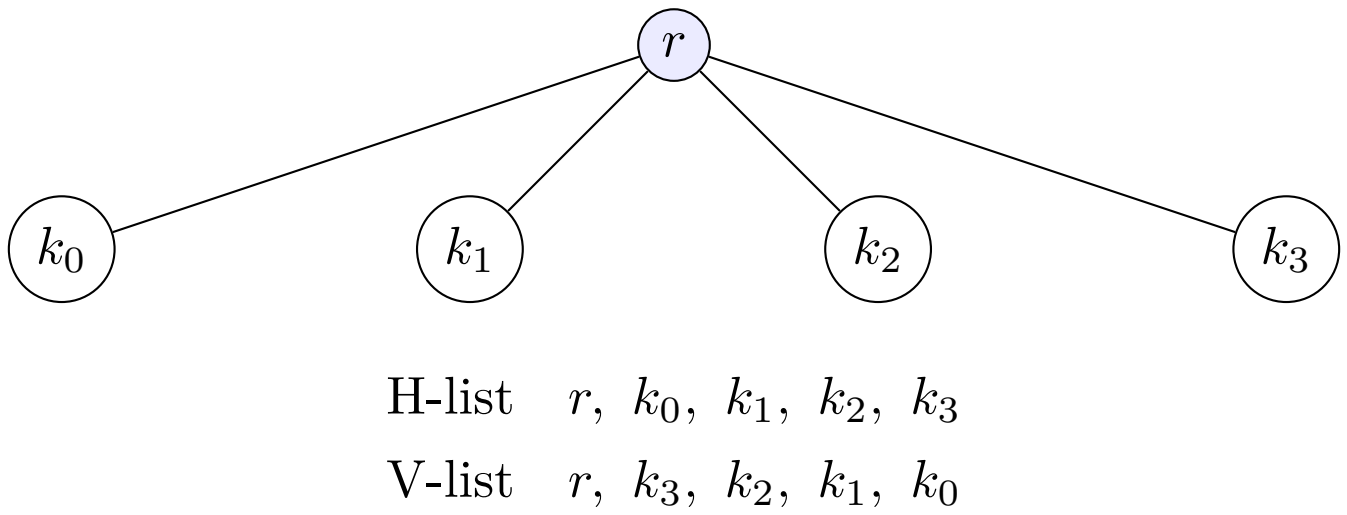
\begin{figure}[htbp]
\centering
\begin{tikzpicture}[font=\small]
 \node[draw,circle,fill=blue!8,inner sep=2.5pt] (r) at (0,0) {$r$};
 \foreach \a/\x in {0/-4.05,1/-1.35,2/1.35,3/4.05}{
   \node[draw,circle,inner sep=2.5pt] (k\a) at (\x,-1.35) {$k_{\a}$};
   \draw (r) -- (k\a);
 }
 \node at (0,-2.35) {H-list\quad $r,\ k_0,\ k_1,\ k_2,\ k_3$};
 \node at (0,-2.9) {V-list\quad $r,\ k_3,\ k_2,\ k_1,\ k_0$};
\end{tikzpicture}
\caption{The tree for $q=4$ and $n=2$. Both lists begin with the root.
The H-list visits the children from left to right and the V-list
visits them from right to left.}
\label{fig:first-tree-orders}
\end{figure}

In Figure~\ref{fig:first-tree-orders} the address of $k_j$ is the
one-letter word $(j)$. For example, the path to $k_0$ is
\begin{equation}
 [k_0]=\{r,k_0\}.
 \label{eq:first-k0-path}
\end{equation}
No binary digit chooses this path.  The path is already present in the abstract tree.

\subsection{The two counts of a vertex}

For every vertex $v$, define
\begin{equation}
 s_H(v)=1+|\{u\in\mathcal V:u\prec_H v\}|,\qquad
 s_V(v)=1+|\{u\in\mathcal V:u\prec_V v\}|.
 \label{eq:first-two-counts}
\end{equation}
These numbers give the positions in the H-list and V-list.
Positions start at $1$. In our example we get
\begin{center}
\begin{tabular}{c@{\qquad}cc}
\toprule
vertex $v$ & $s_H(v)$ & $s_V(v)$\\
\midrule
$r$   & $1$ & $1$\\
$k_0$ & $2$ & $5$\\
$k_1$ & $3$ & $4$\\
$k_2$ & $4$ & $3$\\
$k_3$ & $5$ & $2$\\
\bottomrule
\end{tabular}
\end{center}

Assign a block of $d+1$ consecutive binary digits to each vertex in
each coordinate. In $x$ take the blocks in H-list order. In $y$ take
them in V-list order. The \emph{end depth} counts how many digits in
that coordinate have been read through the last digit of a block. This
is also the dyadic depth of the interval specified by those digits.
The two end depths for a leaf $k$ are therefore
\begin{equation}
 \ell_x(k)=(d+1)s_H(k),
 \qquad
 \ell_y(k)=(d+1)s_V(k).
 \label{eq:first-depths-from-counts}
\end{equation}
For $d=2$, every block has length $3$, and the four leaves have depth pairs
\begin{center}
\begin{tabular}{c@{\qquad}cc@{\qquad}cc}
\toprule
leaf $k$ & $s_H(k)$ & $s_V(k)$ & $\ell_x(k)$ & $\ell_y(k)$\\
\midrule
$k_0$ & $2$ & $5$ & $6$  & $15$\\
$k_1$ & $3$ & $4$ & $9$  & $12$\\
$k_2$ & $4$ & $3$ & $12$ & $9$\\
$k_3$ & $5$ & $2$ & $15$ & $6$\\
\bottomrule
\end{tabular}
\end{center}
Thus
\begin{equation}
 \ell_x(k)+\ell_y(k)=21
 \qquad(k=k_0,k_1,k_2,k_3).
 \label{eq:first-depth-sum-21}
\end{equation}
The corresponding dyadic rectangles consequently all have area
$2^{-21}$. Their aspect ratios $|I|/|J|$ vary from $2^9$ down to $2^{-9}$.

The sum is constant for every full tree in this construction. Let
\begin{equation}
 N_{\mathrm{vert}}=|\mathcal V|=1+q+\cdots+q^{n-1}=\frac{q^n-1}{q-1}
 \label{eq:first-number-vertices}
\end{equation}
be the total number of vertices.  A leaf has $n-1$ proper ancestors, which precede it in both
lists.  Every other vertex is incomparable with the leaf and precedes it in exactly one of the
two lists.  Hence
\begin{equation}
 \bigl(s_H(k)-1\bigr)+\bigl(s_V(k)-1\bigr)
 =2(n-1)+(N_{\mathrm{vert}}-n),
 \label{eq:first-position-sum-proof}
\end{equation}
and therefore
\begin{equation}
 s_H(k)+s_V(k)=N_{\mathrm{vert}}+n.
 \label{eq:first-position-sum}
\end{equation}
Multiplication by the common block length $d+1$ shows that
$\ell_x(k)+\ell_y(k)$ is independent of $k$.

\subsection{Where the digit blocks occur}

Write
\begin{equation}
 x=.x_1x_2x_3\cdots,
 \qquad
 y=.y_1y_2y_3\cdots.
 \label{eq:first-binary-expansions}
\end{equation}
The H-list assigns successive blocks in the horizontal, or $x$, expansion.  The V-list assigns
successive blocks in the vertical, or $y$, expansion. The first digit
of each block is left out of the test. The remaining digits, in order,
form a \emph{comparison word}, denoted by $X_v$ in $x$ and $Y_v$ in $y$.
Here are the horizontal blocks for the four-leaf example.
\begin{center}
\begin{tabular}{c@{\qquad}c@{\qquad}c}
\toprule
vertex & full horizontal block & comparison word\\
\midrule
$r$   & $x_1,x_2,x_3$       & $X_r=(x_2,x_3)$\\
$k_0$ & $x_4,x_5,x_6$       & $X_{k_0}=(x_5,x_6)$\\
$k_1$ & $x_7,x_8,x_9$       & $X_{k_1}=(x_8,x_9)$\\
$k_2$ & $x_{10},x_{11},x_{12}$ & $X_{k_2}=(x_{11},x_{12})$\\
$k_3$ & $x_{13},x_{14},x_{15}$ & $X_{k_3}=(x_{14},x_{15})$\\
\bottomrule
\end{tabular}
\end{center}
The V-list reverses the leaf order, giving the following vertical blocks.
\begin{center}
\begin{tabular}{c@{\qquad}c@{\qquad}c}
\toprule
vertex & full vertical block & comparison word\\
\midrule
$r$   & $y_1,y_2,y_3$       & $Y_r=(y_2,y_3)$\\
$k_3$ & $y_4,y_5,y_6$       & $Y_{k_3}=(y_5,y_6)$\\
$k_2$ & $y_7,y_8,y_9$       & $Y_{k_2}=(y_8,y_9)$\\
$k_1$ & $y_{10},y_{11},y_{12}$ & $Y_{k_1}=(y_{11},y_{12})$\\
$k_0$ & $y_{13},y_{14},y_{15}$ & $Y_{k_0}=(y_{14},y_{15})$\\
\bottomrule
\end{tabular}
\end{center}
The first digit of each three-digit block is an unused buffer digit.  The remaining two digits
form the comparison word.  In particular, the leaf block of $k_0$ occurs at positions $4$--$6$
in the horizontal expansion but at positions $13$--$15$ in the vertical expansion.  This is
why
\begin{equation}
 \ell_x(k_0)=6,
 \qquad
 \ell_y(k_0)=15.
 \label{eq:first-k0-depths}
\end{equation}

\subsection{The vertex test and its local geometric form}

Let $\Pp$ denote normalized Lebesgue measure on the unit square
$Q_0$, so $\Pp(E)=|E|$ for $E\subset Q_0$. A vertex test succeeds
when the two comparison words match. Its indicator is
\begin{equation}
 W_v(x,y)=\one_{\{X_v(x)=Y_v(y)\}}.
 \label{eq:first-Wv-test}
\end{equation}
For $d=2$, the successful word pairs are
\begin{equation}
 (X_v,Y_v)\in\{(00,00),(01,01),(10,10),(11,11)\}.
 \label{eq:first-successful-word-pairs}
\end{equation}
Thus four of the sixteen pairs of two-bit words are retained, and
\begin{equation}
 \Pp(X_v=Y_v)=\frac4{16}=\frac14=p.
 \label{eq:first-test-probability}
\end{equation}

\begin{figure}[htbp]
\centering
\begin{tikzpicture}[x=9mm,y=9mm,font=\small]
 \foreach \a in {0,...,3}{\fill[blue!28] (\a,\a) rectangle ++(1,1);}
 \foreach \a in {0,...,4}{\draw (\a,0)--(\a,4) (0,\a)--(4,\a);}
 \foreach \a/\word in {0/00,1/01,2/10,3/11}{
   \node[below] at (\a+.5,0) {$\word$};
   \node[left] at (0,\a+.5) {$\word$};
 }
 \node at (2,-.94) {$X_v$};
 \node at (-1.12,2) {$Y_v$};
\end{tikzpicture}
\caption{The four shaded cells are the event $W_v=1$ after both
unused digits have been fixed. Words increase to the right in $x$
and upwards in $y$. The diagonal here describes word values.}
\label{fig:first-diagonal-strip}
\end{figure}
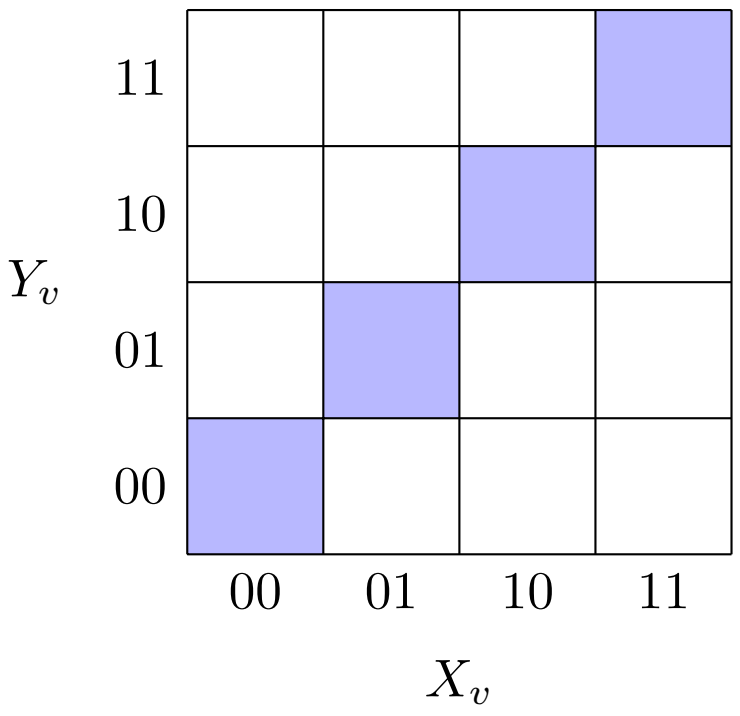

Fix the digits before the two blocks at $v$. Then fix the unused
first digit in each block as well. In the resulting rectangle the next
two $x$-digits label four equal columns and the next two $y$-digits
label four equal rows. Figure~\ref{fig:first-diagonal-strip} shows how
the comparison keeps one cell in each column and one in each row.
This is the local dyadic diagonal construction of \cite[\S3]{ADPP}.

\subsection{The set attached to the first leaf}

Let $A_k$ be the set of points where every test on $[k]$ succeeds.
The path to $k_0$ is $[k_0]=\{r,k_0\}$. Hence
\begin{equation}
 A_{k_0}=\{W_r=1\}\cap\{W_{k_0}=1\}.
 \label{eq:first-Ak0}
\end{equation}
In terms of the binary digits,
\begin{equation}
 A_{k_0}
 =\left\{(x,y):
 (x_2,x_3)=(y_2,y_3),\quad
 (x_5,x_6)=(y_{14},y_{15})
 \right\}.
 \label{eq:first-Ak0-digits}
\end{equation}
The two tests use disjoint digit positions and are independent.  Therefore
\begin{equation}
 |A_{k_0}|=p^2=\frac1{16}.
 \label{eq:first-Ak0-measure}
\end{equation}
All digits absent from the two equalities remain free. This explains
why the set $A_{k_0}$ contains many different rectangles.

\subsection{Tiling the first surviving set}

Let $\mathcal D_m$ denote the dyadic intervals of length $2^{-m}$.  Since
$\ell_x(k_0)=6$ and $\ell_y(k_0)=15$, define
\begin{equation}
 \mathcal R_{k_0}
 =\left\{
 I\times J:
 I\in\mathcal D_6,\quad J\in\mathcal D_{15},\quad I\times J\subset A_{k_0}
 \right\}.
 \label{eq:first-Rk0}
\end{equation}
The two tests are constant on every rectangle of those depths. Thus
each rectangle either lies inside $A_{k_0}$ or misses it. A dot over a
union means the members are disjoint. We have
\begin{equation}
 A_{k_0}=\mathop{\dot\bigcup}_{R\in\mathcal R_{k_0}}R.
 \label{eq:first-Ak0-tiling}
\end{equation}
Every rectangle in $\mathcal R_{k_0}$ has dimensions
\begin{equation}
 2^{-6}\times2^{-15}
 \label{eq:first-Rk0-dimensions}
\end{equation}
and area $2^{-21}$.  Since $|A_{k_0}|=2^{-4}$,
\begin{equation}
 |\mathcal R_{k_0}|=\frac{2^{-4}}{2^{-21}}=2^{17}.
 \label{eq:first-Rk0-cardinality}
\end{equation}

\subsection{Two explicit rectangles from different leaves}

Choose the first six horizontal digits
\begin{equation}
 x_1\cdots x_6=010110
 \label{eq:first-explicit-x0}
\end{equation}
and the first fifteen vertical digits
\begin{equation}
 y_1\cdots y_{15}=010000000000010.
 \label{eq:first-explicit-y0}
\end{equation}
Then both root and $k_0$ comparison words equal $10$. The ones in the
horizontal prefix are in positions $2,4,5$, so the integer represented
by these six bits is $2^4+2^2+2=22$. The ones in the vertical prefix
are in positions $2,14$, giving $2^{13}+2=8194$. The intervals are
\begin{equation}
 I_0=\left[\frac{22}{2^6},\frac{23}{2^6}\right),
 \qquad
 J_0=\left[\frac{8194}{2^{15}},\frac{8195}{2^{15}}\right),
 \label{eq:first-explicit-R0-sides}
\end{equation}
and therefore
\begin{equation}
 R_0=I_0\times J_0\in\mathcal R_{k_0}.
 \label{eq:first-explicit-R0}
\end{equation}

Now consider the leaf $k_1$.  Its depth pair is $(9,12)$.  Extend the horizontal prefix of
$I_0$ by the three digits $000$, and truncate the vertical prefix of $J_0$ after twelve digits.
This gives
\begin{equation}
 I_1=\left[\frac{176}{2^9},\frac{177}{2^9}\right),
 \qquad
 J_1=\left[\frac{1024}{2^{12}},\frac{1025}{2^{12}}\right).
 \label{eq:first-explicit-R1-sides}
\end{equation}
The root words still equal $10$, while
\begin{equation}
 X_{k_1}=(x_8,x_9)=00=(y_{11},y_{12})=Y_{k_1}.
 \label{eq:first-k1-word-check}
\end{equation}
Hence
\begin{equation}
 R_1=I_1\times J_1\in\mathcal R_{k_1}.
 \label{eq:first-explicit-R1}
\end{equation}
Appending three zeros multiplies the horizontal index by eight,
giving $176=8\cdot22$. Vertically, $8194=8\cdot1024+2$. Thus $I_1$
is the first eighth of $I_0$ from the left, and $J_0$ is the third
eighth of $J_1$ from below. In particular
\begin{equation}
 I_1\subset I_0,
 \qquad
 J_0\subset J_1.
 \label{eq:first-crossing-inclusions}
\end{equation}
Therefore the two rectangles intersect without either containing the other, and
\begin{equation}
 R_0\cap R_1=I_1\times J_0\ne\varnothing.
 \label{eq:first-crossing-intersection}
\end{equation}

\begin{figure}[htbp]
\centering
\begin{tikzpicture}[x=10mm,y=6mm,font=\small]
 \fill[blue!10] (0,0) rectangle (1,8);
 \fill[blue!10] (0,2) rectangle (8,3);
 \fill[blue!42] (0,2) rectangle (1,3);
 \draw[gray,dashed] (1,8)--(8,8)--(8,3) (1,0)--(8,0)--(8,2);
 \foreach \a in {1,...,7}{
    \draw[gray] (\a,0)--(\a,-.14) (0,\a)--(-.1,\a);
 }
 \draw[thick] (0,2) rectangle (8,3);
 \draw[thick] (0,0) rectangle (1,8);
 \node at (4.8,2.5) {$R_0=I_0\times J_0$};
 \node[anchor=west] (vert) at (2,6.6) {$R_1=I_1\times J_1$};
 \draw[->] (vert.west)--(.5,6.6);
 \node[anchor=west] (cross) at (2,4.5) {$I_1\times J_0$};
 \draw[->] (cross.west)--(.5,2.5);
 \node[below] at (4,-.14) {$I_0$};
 \node[left] at (-.1,4) {$J_1$};
\end{tikzpicture}
\caption{The two rectangles in $I_0\times J_1$, with the axes
rescaled separately. Each axis has eight equal pieces. The darker
rectangle is their intersection.}
\label{fig:first-crossing-pair}
\end{figure}
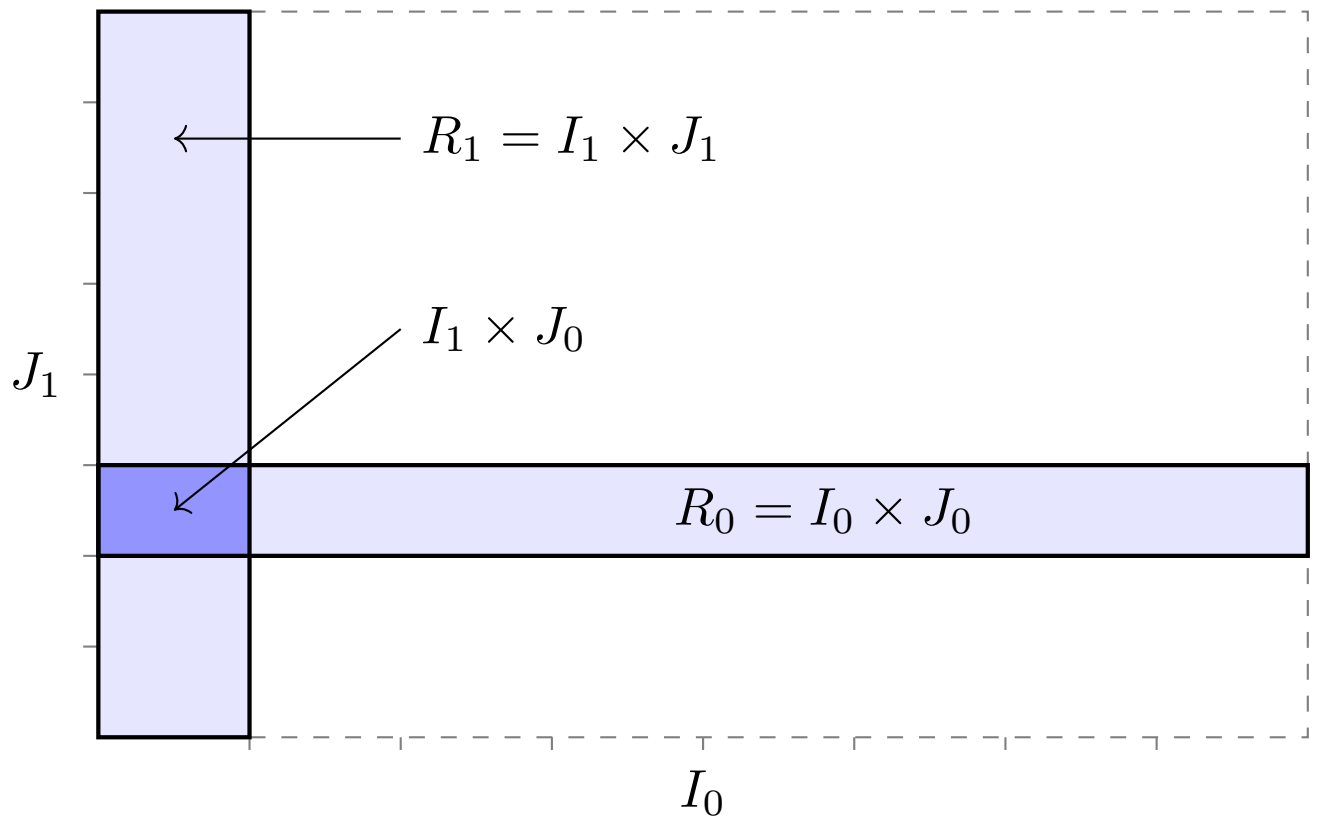

\subsection{How to recover the size and the location}

The crossing in Figure~\ref{fig:first-crossing-pair} shows how two
leaves can survive at the same point.

The list positions $s_H(k)$ and $s_V(k)$ determine the block endpoint depths by
\eqref{eq:first-depths-from-counts}.  These depths determine the side lengths and eccentricity
of every rectangle associated with $k$. In fact,
\begin{equation}
 |I|=2^{-\ell_x(k)},
 \qquad
 |J|=2^{-\ell_y(k)}.
 \label{eq:first-counts-determine-sizes}
\end{equation}
To recover the spatial location of a rectangle, we also need the actual binary prefixes.  If
\begin{equation}
 m_x=\sum_{j=1}^{\ell_x(k)}x_j2^{\ell_x(k)-j},
 \qquad
 m_y=\sum_{j=1}^{\ell_y(k)}y_j2^{\ell_y(k)-j},
 \label{eq:first-prefix-integers}
\end{equation}
then the corresponding dyadic atom is
\begin{equation}
 I=\left[\frac{m_x}{2^{\ell_x(k)}},
          \frac{m_x+1}{2^{\ell_x(k)}}\right),
 \qquad
 J=\left[\frac{m_y}{2^{\ell_y(k)}},
          \frac{m_y+1}{2^{\ell_y(k)}}\right).
 \label{eq:first-prefix-location}
\end{equation}
The path conditions $X_v=Y_v$ for $v\in[k]$ decide which such prefix pairs are admissible,
but they leave many other digits free. Consequently a leaf determines
a whole family $\mathcal R_k$ of equal-sized rectangles. We have obtained
the correspondence
\begin{equation}
 k
 \longmapsto [k]
 \longmapsto A_k
 \longmapsto \mathcal R_k.
 \label{eq:first-leaf-geometry-map}
\end{equation}
In summary,
\begin{equation}
 \begin{aligned}
 \text{H- and V-list positions}
 &\longrightarrow \text{dyadic depths and side lengths},\\
 \text{binary digit values}
 &\longrightarrow \text{the actual spatial location},\\
 \text{path equality tests}
 &\longrightarrow \text{which locations belong to }A_k.
 \end{aligned}
 \label{eq:first-three-roles}
\end{equation}

\section{From a path to its sets and Haar coefficients}
\label{tree:general}
\subsection{The digit construction for general parameters}

Let
\begin{equation}
 Q_0=[0,1)^2.
 \label{eq:Q0}
\end{equation}
Write binary expansions
\begin{equation}
 x=.x_1x_2x_3\cdots,
 \qquad
 y=.y_1y_2y_3\cdots.
 \label{eq:binary-expansions}
\end{equation}
After the tree and its two orders have been fixed, each vertex $v$ receives a fresh block of
$d+1$ successive binary digit positions in each coordinate.  The first digit in each block is
unused.  The remaining $d$ digits form words
\begin{equation}
 X_v(x)\in\{0,1\}^d,
 \qquad
 Y_v(y)\in\{0,1\}^d.
 \label{eq:Xv-Yv}
\end{equation}
The vertex test is
\begin{equation}
 W_v(x,y)=\one_{\{X_v(x)=Y_v(y)\}}.
 \label{eq:vertex-test}
\end{equation}
Since $X_v$ and $Y_v$ are independent and uniform on a set of $q=2^d$ words,
\begin{equation}
 \int_{Q_0}W_v(x,y)\,dx\,dy
 =\Pp(X_v=Y_v)
 =\frac1q
 =p.
 \label{eq:single-test-probability}
\end{equation}

Extend the indicators by zero off $Q_0$. For a fixed leaf $k$, the
points on which the whole path succeeds form the set
\begin{equation}
 A_k
 =\bigcap_{v\in[k]}\{W_v=1\}.
 \label{eq:Ak-definition}
\end{equation}
Equivalently, define
\begin{equation}
 m_k
 =\prod_{v\in[k]}W_v
 =\one_{A_k}.
 \label{eq:mk-definition}
\end{equation}
Thus the combinatorial path $[k]$ is converted into the geometric set $A_k\subset Q_0$.
Because a path contains $n$ vertices and its tests use fresh blocks,
\begin{equation}
 |A_k|=p^n.
 \label{eq:Ak-measure}
\end{equation}

\noindent\textbf{Where the value one enters.}
For each path we have
\[
 \int_{Q_0} m_k=\int_{Q_0}m_k^2=|A_k|=p^n .
\]
This equality lets us use the probability of survival to compute the
energy of the Haar coefficients.  To see the cost of changing the
profile, take a function $0\le W\le1$ of mean $p$ and second moment
$cp$.  The product of $n$ independent copies has integral $p^n$ and
squared $L^2$ norm $c^np^n$.  A fixed $c<1$ would cause an exponential
loss.  Equality $c=1$ forces $W^2=W$ almost everywhere, since then
$\int W(1-W)=0$.

The continuous companion uses the periodic strip
$\one_{[0,p)}(s-t\bmod 1)$ at each vertex.  The opposite frequency
signs come from the difference $s-t$.  The indicator makes the energy
per comparison equal to the success probability.  This is why the
companion fixes the depth before smoothing the strip.

\subsection{The tiling attached to a leaf}

Let $s_H(v)$ and $s_V(v)$ be the positions of a vertex $v$ in the two lists.  In the basic
construction, the endpoint depths of the blocks assigned to a leaf $k$ are
\begin{equation}
 \ell_x(k)=(d+1)s_H(k),
 \qquad
 \ell_y(k)=(d+1)s_V(k).
 \label{eq:leaf-depths}
\end{equation}
By the time the binary expansions have been read through these two depths, all tests on
$[k]$ have been decided.  Therefore $A_k$ is a union of product dyadic atoms at those depths.
Define
\begin{equation}
 \mathcal R_k
 =\left\{
 I\times J:
 I\in\mathcal D_{\ell_x(k)},\ J\in\mathcal D_{\ell_y(k)},\ I\times J\subset A_k
 \right\}.
 \label{eq:Rk-definition}
\end{equation}
Then
\begin{equation}
 A_k
 =\mathop{\dot\bigcup}_{R\in\mathcal R_k}R.
 \label{eq:Ak-tiling}
\end{equation}
The rectangle containing a given point of $A_k$ is unique for this
leaf. We have the same correspondence as in the four-leaf example,
\begin{equation}
 k
 \longmapsto [k]
 \longmapsto A_k
 \longmapsto \mathcal R_k.
 \label{eq:leaf-package}
\end{equation}

The opposite vertex orders imply that the leaf depth pairs lie on an antidiagonal.  More
precisely, the sum
\begin{equation}
 \ell_x(k)+\ell_y(k)=(d+1)(N_{\mathrm{vert}}+n)
 \label{eq:constant-depth-sum}
\end{equation}
is independent of $k$ by \eqref{eq:first-position-sum}. Increasing
one depth decreases the other by the same amount. Consequently, every
rectangle in every family $\mathcal R_k$ has the
same area, although the eccentricities vary strongly with $k$.

\subsection{Counting all surviving paths}

The complete geometric rectangle family is
\begin{equation}
 \mathcal R_n
 =\bigcup_{k\in\mathcal L}\mathcal R_k.
 \label{eq:Rn-definition}
\end{equation}
Likewise, define the surviving-path multiplicity
\begin{equation}
 Z(x,y)
 =\sum_{k\in\mathcal L}m_k(x,y)
 =\sum_{k\in\mathcal L}\one_{A_k}(x,y).
 \label{eq:Z-definition}
\end{equation}
The union of all surviving leaf sets is
\begin{equation}
 U
 =\{Z>0\}
 =\bigcup_{k\in\mathcal L}A_k.
 \label{eq:U-definition}
\end{equation}
At a particular point $(x,y)$, no leaf, one leaf, or many leaves may survive.  The overlap is
essential.  Since there are $q^{n-1}$ leaves and every $A_k$ has measure $p^n$,
\begin{equation}
 \int_{Q_0}Z
 =\sum_{k\in\mathcal L}|A_k|
 =q^{n-1}p^n
 =p.
 \label{eq:Z-mass}
\end{equation}
The sum in \eqref{eq:Z-mass} counts overlap with multiplicity, whereas $|U|$ counts it only
once.  The construction makes $|U|$ much smaller than $p$.

\subsection{The function contributed by one leaf}

Let $I_-$ and $I_+$ be the dyadic children of $I$, let $h_I$ be the normalized Haar
function, and let $S$ be the sibling shift.  Write
\begin{equation}
 \sigma_I=
 \begin{cases}
 1,&I\text{ is a right child},\\
 -1,&I\text{ is a left child}.
 \end{cases}
 \label{eq:sigma-I}
\end{equation}
Define
\begin{equation}
 z_I
 =\sqrt{\frac{|I|}{2}}\,(h_{I_-}+i h_{I_+}),
 \qquad
 c_I=\frac{1+i\sigma_I}{2}.
 \label{eq:zI-cI}
\end{equation}
In $\sigma_I$ the parent is the interval containing $I$ as one of
its two halves. In $z_I$ we use the two children of $I$ itself.
The sibling rule \eqref{intro:shift} gives
\begin{equation}
 Sz_I=\sqrt{\frac{|I|}{2}}\,(-h_{I_+}+ih_{I_-})
     =i\sqrt{\frac{|I|}{2}}\,(h_{I_-}+ih_{I_+}).
\end{equation}
On $I_-$ only the first term of $z_I$ is present. Its absolute value is
$\sqrt{|I|/2}\,|I_-|^{-1/2}=1$. On $I_+$ only the second term is
present and multiplication by $i$ leaves its absolute value unchanged.
Both terms vanish outside $I$. We have proved
\begin{equation}
 Sz_I=iz_I,
 \qquad
 |z_I|=\one_I.
 \label{eq:zI-properties}
\end{equation}
For every leaf $k$, define
\begin{equation}
 G_k
 =\sum_{I\times J\in\mathcal R_k}c_I z_I\otimes z_J.
 \label{eq:Gk-definition}
\end{equation}
Because $S_1$ acts on $z_I$ and $S_2$ acts on $z_J$, we have
$S_1G_k=S_2G_k=iG_k$. Its conjugate has eigenvalue $-i$ in each
variable. For real leaf weights $a=(a_k)_{k\in\mathcal L}$, define the real symbol
\begin{equation}
 b_a
 =\sum_{k\in\mathcal L}a_k(G_k+\overline{G_k}).
 \label{eq:ba-definition}
\end{equation}
For unit weights, write
\begin{equation}
 b_n=b_{\mathbf 1}.
 \label{eq:bn-definition}
\end{equation}

\subsection{Computing the four Haar coefficients on a rectangle}

Fix $I\times J\in\mathcal R_k$. The contribution of this rectangle
to $G_k$ is obtained by multiplying out the two factors of
\eqref{eq:zI-cI}. It is
\begin{equation}
 \frac{c_I\sqrt{|I||J|}}2
 \left(h_{I_-\times J_-}+i h_{I_-\times J_+}
       +i h_{I_+\times J_-}-h_{I_+\times J_+}\right).
\end{equation}
Each of the four child rectangles $T=I_\alpha\times J_\beta$,
$\alpha,\beta\in\{-,+\}$, has $\sqrt{|T|}=\sqrt{|I||J|}/2$.
Divide each Haar coefficient by $\sqrt{|T|}$. With rows indexed by
$I_-,I_+$ and columns by $J_-,J_+$, the normalized coefficients of
$G_k$ are
\begin{equation}
 c_I\begin{pmatrix}1&i\\i&-1\end{pmatrix}.
\end{equation}
The Haar functions are real, so adding $\overline{G_k}$ adds the
conjugate of each coefficient. Using
\begin{equation}
 2\operatorname{Re}c_I=1,\qquad
 2\operatorname{Re}(ic_I)=2\operatorname{Re}\frac{i-\sigma_I}{2}
 =-\sigma_I,\qquad
 2\operatorname{Re}(-c_I)=-1,
\end{equation}
we get the matrix for the real summand,
\begin{equation}
 \left(
 \frac{\langle G_k+\overline{G_k},h_{I_\alpha\times J_\beta}\rangle}
      {\sqrt{|I_\alpha||J_\beta|}}
 \right)_{\alpha,\beta\in\{-,+\}}
 =
 \begin{pmatrix}
 1&-\sigma_I\\
 -\sigma_I&-1
 \end{pmatrix}.
 \label{eq:coefficient-matrix}
\end{equation}
For a point of $T$, only its own Haar function in this group of four
is nonzero, and it has absolute value $|T|^{-1/2}$. Multiplying by the
absolute value $\sqrt{|T|}$ of its coefficient gives one. As the parent
rectangles tile $A_k$, it follows that
\begin{equation}
 |G_k+\overline{G_k}|=m_k,\qquad
 |G_k|^2=\frac12 m_k .
 \label{tree:pointwise}
\end{equation}
For the second identity use $|c_I|^2=(1+\sigma_I^2)/4=1/2$ and
\eqref{eq:zI-properties} on each parent rectangle.

\subsection{Which digits enter the coefficients and the values?}

Suppose $I$ has depth $\ell_x(k)$. The first $\ell_x(k)$ digits
determine $I$. The next digit, at position $\ell_x(k)+1$, selects
$I_-$ or $I_+$. One more digit, at position $\ell_x(k)+2$, determines
the sign of the Haar function on that child. The same description
holds in $y$. Thus the depths of the indexing rectangles of the
coefficients and the depths needed to determine the values are
\begin{align}
 \text{coefficient rectangles}\quad&
   (\ell_x(k)+1,\ell_y(k)+1),\\
 \text{rectangles of constancy}\quad&
   (\ell_x(k)+2,\ell_y(k)+2).
\end{align}
For $k_0$ in our example, the horizontal block ends at $x_6$.
The coefficient interval uses $x_7$, the unused digit of the next
block. The value also uses $x_8$, which occurs in the comparison word
$X_{k_1}$. Knowing the coefficient interval leaves this latter digit
free. This distinction will be important for the packing argument.

\subsection{The total squared norm}

For distinct leaves $k,l$, the positions in each list are distinct
integers. Hence
\begin{equation}
 |\ell_x(k)-\ell_x(l)|\ge d+1,\qquad
 |\ell_y(k)-\ell_y(l)|\ge d+1,\qquad d+1\ge3 .
 \label{tree:depth-gap}
\end{equation}
Their Haar coefficients therefore occur at different depth pairs.
The corresponding summands of $b_a$ are orthogonal even when
$A_k\cap A_l$ has positive area. By \eqref{tree:pointwise} and
\eqref{eq:Ak-measure},
\begin{align}
 \|G_k\|_2^2&=\tfrac12 |A_k|=\tfrac12 p^n,\qquad
 \|G_k+\overline{G_k}\|_2^2=|A_k|=p^n,\\
 \|b_a\|_2^2&=\sum_{k\in\mathcal L}|a_k|^2
   \|G_k+\overline{G_k}\|_2^2
   =p^n\sum_{k\in\mathcal L}|a_k|^2,\\
 \|b_n\|_2^2&=q^{n-1}p^n=p .
 \label{tree:norm}
\end{align}
Every coefficient of $b_n$ is indexed by a child rectangle contained
in some $A_k\subset U$. The cut in \eqref{intro:cut} therefore retains
every term, giving $(b_n)_U=b_n$.

\subsection{How the two parts of the construction fit together}

The combinatorial part consists of
\begin{equation}
 \text{all leaves }k,\quad
 \text{their paths }[k],\quad
 \text{and the two opposite vertex orders}.
 \label{eq:combinatorial-layer}
\end{equation}
The corresponding functions and sets on $Q_0$ are
\begin{equation}
 W_v,\quad A_k,\quad\mathcal R_k,\quad G_k.
 \label{eq:geometric-layer}
\end{equation}
In short,
\begin{equation}
 \text{abstract leaf }k
 \longmapsto
 \text{a geometric collection of dyadic rectangles in }Q_0.
 \label{eq:conceptual-map}
\end{equation}
The opposite orders determine the scale pairs. The comparisons decide
how the sets $A_k$ overlap. Given a surviving vertex before level $n$,
each of its $q$ children survives with probability $p$. Their expected
number is $qp=1$. A branching process with mean one child per surviving
vertex is called \emph{critical}. We will compute its survival probability
after deriving the packing estimate.

\section{Tests, outcome fibers and \texorpdfstring{$k$}{k}-tiles}
\label{pack:tests}

\subsection{What is a test?}

A test is attached to a vertex.  Given a point
\begin{equation}
 \omega=(x,y)\in Q_0,
 \label{eq:omega-point}
\end{equation}
the test at $v$ asks whether $X_v(x)=Y_v(y)$.  Its answer is the number $W_v(\omega)$ from
\eqref{eq:vertex-test}.  The full outcome map is
\begin{equation}
 \mathbf W:Q_0\longrightarrow\{0,1\}^{\mathcal V},
 \qquad
 \mathbf W(x,y)=(W_v(x,y))_{v\in\mathcal V}.
 \label{eq:full-outcome-map}
\end{equation}
The map $\mathbf W$ is fixed, but its value varies with $(x,y)$.  For an abstract outcome
vector
\begin{equation}
 \mathbf w=(w_v)_{v\in\mathcal V}\in\{0,1\}^{\mathcal V},
 \label{eq:abstract-outcome-vector}
\end{equation}
define its fiber
\begin{equation}
 B_{\mathbf w}
 =\{(x,y)\in Q_0:\mathbf W(x,y)=\mathbf w\}.
 \label{eq:fiber-definition}
\end{equation}
Equivalently,
\begin{equation}
 B_{\mathbf w}
 =\bigcap_{v:w_v=1}\{W_v=1\}
 \cap
 \bigcap_{v:w_v=0}\{W_v=0\}.
 \label{eq:fiber-intersection}
\end{equation}

The fibers form a partition of $Q_0$. Each point has exactly one outcome vector.
A fiber specifies which tests pass and which fail. Many different choices of
the actual words give the same vector. For example, with a root and four
leaves, the vector $(1,1,0,1,0)$ in the order $r,k_0,k_1,k_2,k_3$
specifies success at the root, $k_0$ and $k_2$, and failure at the other
two leaves. It says nothing about which word matched at the root.

The function $m_k$ takes a point of the square as input. We will also need
the function of an outcome vector that records the same event. Define
\begin{equation}
 \widetilde m_k(\mathbf w)
 =\prod_{v\in[k]}w_v.
 \label{eq:mk-tilde}
\end{equation}
Then
\begin{equation}
 m_k(x,y)
 =\widetilde m_k(\mathbf W(x,y)).
 \label{eq:mk-factorization}
\end{equation}
Thus $\widetilde m_k(\mathbf w)=1$ means that every path outcome recorded in $\mathbf w$ is
successful.

\subsection{The \texorpdfstring{$k$}{k}-coefficient tiling}

We now partition the square a different way, for each leaf separately.
A \emph{tiling} here is a partition into disjoint rectangles, called tiles.
The rectangles of $\mathcal R_k$ tile $A_k$. Each of them has four child
rectangles that index Haar coefficients of $G_k+\overline{G_k}$. Take these
child depths and continue the same grid across the entire square. This
gives the coefficient tiling
\begin{equation}
 \mathscr T_k^{\mathrm{coef}}
 =\left\{
 T=I_T\times J_T\subset Q_0:
 I_T\in\mathcal D_{\ell_x(k)+1},\quad
 J_T\in\mathcal D_{\ell_y(k)+1}
 \right\}.
 \label{eq:coefficient-tiling}
\end{equation}
Knowing a tile $T\in\mathscr T_k^{\mathrm{coef}}$ is equivalent to knowing the binary prefixes
\begin{equation}
 x_1,\ldots,x_{\ell_x(k)+1},
 \qquad
 y_1,\ldots,y_{\ell_y(k)+1}.
 \label{eq:tile-prefixes}
\end{equation}
In both lists, all blocks on $[k]$ end at or before the end of the
block of $k$. Thus every test on $[k]$ is constant on $T$.  A $k$-coefficient tile is called successful when
\begin{equation}
 W_u|_T=1
 \qquad\text{for every }u\in[k].
 \label{eq:successful-tile-condition}
\end{equation}
Equivalently,
\begin{equation}
 T\text{ is a successful $k$-tile}
 \quad\Longleftrightarrow\quad
 T\subset A_k.
 \label{eq:successful-tile-equivalence}
\end{equation}
Thus
\begin{equation}
 A_k
 =\mathop{\dot{\bigcup}}_{\substack{T\in\mathscr T_k^{\mathrm{coef}}\\T\subset A_k}}T.
 \label{eq:Ak-successful-tiles}
\end{equation}

The dot indicates that the union is disjoint. Tiles from different leaves,
of course, can overlap. Given a measurable set $\Omega\subset Q_0$, define
the selected successful tiles
\begin{equation}
 \mathscr E_k(\Omega)
 =\{T\in\mathscr T_k^{\mathrm{coef}}:T\subset A_k\cap\Omega\}
 \label{eq:selected-tiles}
\end{equation}
and their union
\begin{equation}
 E_k(\Omega)
 =\mathop{\dot{\bigcup}}_{T\in\mathscr E_k(\Omega)}T.
 \label{eq:Ek-definition}
\end{equation}
We also call successful tiles \emph{active} coefficient tiles. A selected tile must also lie entirely
inside $\Omega$. If $\Omega$ cuts through a successful tile, even the portion
of that tile inside $\Omega$ contributes nothing to $E_k(\Omega)$. This
choice reflects the rule for retaining a coefficient in \eqref{intro:cut}.

\section{Conditional independence and off-path vertices}
\label{pack:independence}

\subsection{Blocks as sets of digit positions}

Let $s_H(v)$ and $s_V(v)$ be the two list positions.  The first indices of the two full blocks
are
\begin{equation}
 a_x(v)=(d+1)(s_H(v)-1)+1,
 \qquad
 a_y(v)=(d+1)(s_V(v)-1)+1.
 \label{eq:block-starts}
\end{equation}
The comparison words are
\begin{equation}
 X_v=(x_{a_x(v)+1},\ldots,x_{a_x(v)+d}),
 \label{eq:Xv-positions}
\end{equation}
\begin{equation}
 Y_v=(y_{a_y(v)+1},\ldots,y_{a_y(v)+d}).
 \label{eq:Yv-positions}
\end{equation}
Different vertices use disjoint sets of digit positions. Explicitly, for $v_1\ne v_2$,
\begin{equation}
 \{a_x(v_1)+1,\ldots,a_x(v_1)+d\}
 \cap
 \{a_x(v_2)+1,\ldots,a_x(v_2)+d\}
 =\varnothing,
 \label{eq:x-block-disjointness}
\end{equation}
and similarly in the $y$-coordinate.  Therefore the words are independent random variables,
even though they may take the same binary value.

\subsection{What an off-path vertex has to do with a \texorpdfstring{$k$}{k}-tile}

Fix a leaf $k$, a coefficient tile $T\in\mathscr T_k^{\mathrm{coef}}$, and a vertex
$v\notin[k]$.  Since $k$ is terminal, $v$ is neither an ancestor nor a descendant of $k$.
Thus $v$ and $k$ are incomparable.  By the opposite-order property, exactly one of the two
alternatives holds. Either
\begin{equation}
 s_H(v)>s_H(k),\qquad s_V(v)<s_V(k),
 \label{eq:off-path-alternative-x}
\end{equation}
or
\begin{equation}
 s_H(v)<s_H(k),\qquad s_V(v)>s_V(k).
 \label{eq:off-path-alternative-y}
\end{equation}
Suppose \eqref{eq:off-path-alternative-x} holds.  Then
\begin{equation}
 a_x(v)\ge \ell_x(k)+1.
 \label{eq:x-block-after-cutoff}
\end{equation}
The tile $T$ fixes $x$-digits only through $\ell_x(k)+1$.  If equality holds in
\eqref{eq:x-block-after-cutoff}, the only fixed digit in the block of $v$ is its unused buffer
digit.  The comparison word starts one digit later.  Hence
\begin{equation}
 \Pp_T(X_v=\xi)=2^{-d}=p
 \qquad
 \text{for every }\xi\in\{0,1\}^d,
 \label{eq:Xv-uniform-on-tile}
\end{equation}
where $\Pp_T(E)=|E\cap T|/|T|$ is normalized Lebesgue measure on $T$.  In the second alternative, the analogous
statement is
\begin{equation}
 \Pp_T(Y_v=\eta)=2^{-d}=p
 \qquad
 \text{for every }\eta\in\{0,1\}^d.
 \label{eq:Yv-uniform-on-tile}
\end{equation}

Define the free word
\begin{equation}
 U_v=
 \begin{cases}
 X_v,&s_H(v)>s_H(k),\\
 Y_v,&s_V(v)>s_V(k),
 \end{cases}
 \label{eq:free-word}
\end{equation}
and the opposite word
\begin{equation}
 V_v=
 \begin{cases}
 Y_v,&s_H(v)>s_H(k),\\
 X_v,&s_V(v)>s_V(k).
 \end{cases}
 \label{eq:opposite-word}
\end{equation}
The choice of the free coordinate is determined by the two list positions.
We can make this choice even before we see the digits. In particular it
has a unique meaning when the two word values happen to agree. We have
\begin{equation}
 W_v=\one_{\{U_v=V_v\}}.
 \label{eq:Wv-free-opposite}
\end{equation}
Conditional on $T$, $U_v$ is uniform and independent of $V_v$.  Consequently,
\begin{equation}
 \Pp_T(W_v=1\mid V_v)
 =\Pp_T(U_v=V_v\mid V_v)
 =p.
 \label{eq:single-off-path-law}
\end{equation}

Consider our four-leaf example with $k=k_0$ and $v=k_1$. The horizontal
prefix of $T$ ends at digit $7$. The horizontal block of $k_1$ is $7,8,9$.
Only its unused digit is fixed. The vertical prefix of $T$ ends at digit
$16$, so the vertical word of $k_1$ has already been read. If that word
is $01$, then one of the four equally likely words in horizontal positions
$8,9$ gives a match. This calculation gives the same answer for any of
the four possible vertical words.

For distinct off-path vertices, the free words use mutually disjoint digit
positions. They also avoid every position used by an opposite word.
We may fix all opposite words at once, in addition to the prefixes of
$T$. The free words are still independent and uniform. Thus the joint
probability factors, and its value is independent of the chosen opposite
words. Removing that extra conditioning leaves the same product. For any finite set
$S\subset\mathcal V\setminus[k]$ and any choices $\varepsilon_v\in\{0,1\}$,
\begin{equation}
 \Pp_T\bigl(W_v=\varepsilon_v\text{ for every }v\in S\bigr)
 =\prod_{v\in S}p^{\varepsilon_v}(1-p)^{1-\varepsilon_v}.
 \label{eq:joint-off-path-law}
\end{equation}
Equivalently,
\begin{equation}
 \frac{
 \left|T\cap\bigcap_{v\in S}\{W_v=\varepsilon_v\}\right|
 }{|T|}
 =\prod_{v\in S}p^{\varepsilon_v}(1-p)^{1-\varepsilon_v}.
 \label{eq:joint-off-path-measure}
\end{equation}
Formula \eqref{eq:joint-off-path-measure} is the exact conditional-independence hypothesis
needed in Lemma~\ref{intro:pack}.

\section{The packing lemma in fiber form}
\label{pack:packing}

The preceding argument verified an independence property for the exact
word tests. The packing estimate uses only the probabilities of the tests
and their behavior on tiles. We state it for a general success probability
$z\in(0,1)$ and apply it with $z=p$ for the equality tests.

\subsection{The probability law and the finite maximum}

On the finite set $\{0,1\}^{\mathcal V}$ let $\Pp_z$ be the law of
independent Bernoulli variables of parameter $z$. This means that each
coordinate equals one with probability $z$ and zero with probability
$1-z$, and that the probability of a particular vector is
\begin{equation}
 \Pp_z(\{\mathbf w\})=\prod_{v\in\mathcal V}z^{w_v}(1-z)^{1-w_v}.
 \label{pack:law}
\end{equation}
We suppose the tests on the square realize this law. Equivalently,
$|B_{\mathbf w}|=\Pp_z(\{\mathbf w\})$ for every vector. In particular,
every fiber has positive area and $|A_k|=z^n$ because a path involves
$n$ distinct tests.

For a set of leaves $F\subset\mathcal L$, define
\begin{equation}
 U_F=\bigcup_{k\in F}A_k .
 \label{eq:UF-definition}
\end{equation}
On the outcome space the corresponding event is that at least one
$k\in F$ has $\widetilde m_k(\mathbf w)=1$. With the same notation for
its probability, we have
\begin{equation}
 \Pp_z(U_F)
 =\sum_{\mathbf w:\ \exists\,k\in F,\ \widetilde m_k(\mathbf w)=1}
        \Pp_z(\{\mathbf w\})=|U_F|.
 \label{pack:union-law}
\end{equation}
For $F=\varnothing$ the union is empty. If $F$ is nonempty, its union
has area at least $z^n>0$. Define
\begin{equation}
 \rho_z(a)
 =\max_{\varnothing\ne F\subset\mathcal L}
 \frac{z^n\sum_{k\in F}|a_k|^2}{\Pp_z(U_F)}.
 \label{eq:rho-definition}
\end{equation}
The numerator counts the weighted areas of the paths separately, while
the denominator counts their union once. The maximum exists because
there are only finitely many families. A single leaf $F=\{k\}$ gives
the ratio $|a_k|^2$, so
\begin{equation}
 \rho_z(a)\ge\max_{k\in\mathcal L}|a_k|^2 .
 \label{pack:one-leaf}
\end{equation}

\subsection{From an arbitrary set to a family of leaves}

\begin{lemma}[Packing lemma, fiber formulation]
\label{intro:pack}
Let the joint law of the tests on $Q_0$ be $\Pp_z$ as in \eqref{pack:law}.
For every leaf $k$, suppose a tiling $\mathscr T_k$ of $Q_0$ by rectangles
of positive area determines
all tests on $[k]$, meaning that each of these tests is constant on each
tile. Suppose
also that, conditional on every tile, the tests off $[k]$ are independent Bernoulli variables
of parameter $z$.  Let $E_k$ be the union of the $k$-tiles contained in $A_k\cap\Omega$, where
$\Omega\subset Q_0$ is measurable.  Then
\begin{equation}
 \sum_{k\in \mathcal L}|a_k|^2|E_k|
 \le \rho_z(a)|\Omega|.
 \label{eq:packing-conclusion}
\end{equation}
If $F$ maximizes \eqref{eq:rho-definition}, equality holds for $\Omega=U_F$.
\end{lemma}

\medskip

The meaning of this lemma is that, instead of taking the supremum over all open sets when estimating the product $\BMO$ norm of the future symbol built from the functions $G_k$, one may restrict attention to the unions
\begin{equation}
 U_F=\bigcup_{\ell\in F}A_\ell,
 \label{eq:UF-explanatory}
\end{equation}
where $F$ runs over all subsets of the leaf set $L$.

\medskip

\begin{proof}
\textbf{Step 1. The fraction retained on a fiber.}
Put
\begin{equation}
 \delta_k=\frac{|E_k|}{z^n}.
 \label{eq:delta-definition}
\end{equation}
Since $|A_k|=z^n$, this is also
\begin{equation}
 \delta_k=\frac{|E_k|}{|A_k|}.
 \label{eq:delta-proportion}
\end{equation}

Thus $0\le\delta_k\le1$. The key point is that the same fraction is
retained on \emph{each} fiber on which $k$ survives. To see this, fix an
outcome vector $\mathbf w$ and its fiber $B_{\mathbf w}$. First suppose some path
outcome fails, so
\begin{equation}
 w_v=0
 \qquad\text{for some }v\in[k].
 \label{eq:path-failure}
\end{equation}
Then $B_{\mathbf w}\cap A_k=\varnothing$, and therefore
\begin{equation}
 |E_k\cap B_{\mathbf w}|=0.
 \label{eq:fiber-zero-case}
\end{equation}

Now suppose every path outcome succeeds, so
\begin{equation}
 w_v=1
 \qquad\text{for every }v\in[k].
 \label{eq:path-success}
\end{equation}
Write $\mathbf w_{\mathrm{off}}=(w_v)_{v\notin[k]}$ and define
\begin{equation}
 \pi_z(\mathbf w_{\mathrm{off}})
 =\prod_{v\notin[k]}z^{w_v}(1-z)^{1-w_v}.
 \label{eq:pi-off}
\end{equation}
If $T$ is a successful $k$-tile, all path outcomes are already equal to $1$ on $T$.
The conditional law of the off-path tests gives
\begin{equation}
 |T\cap B_{\mathbf w}|
 =|T|\,\pi_z(\mathbf w_{\mathrm{off}}).
 \label{eq:tile-fiber-measure}
\end{equation}
Summing \eqref{eq:tile-fiber-measure} over the selected successful tiles gives
\begin{equation}
 |E_k\cap B_{\mathbf w}|
 =|E_k|\,\pi_z(\mathbf w_{\mathrm{off}}).
 \label{eq:Ek-fiber-measure}
\end{equation}
Summing it over all successful $k$-tiles, whose union is $A_k$, gives
\begin{equation}
 |B_{\mathbf w}|
 =|A_k|\,\pi_z(\mathbf w_{\mathrm{off}}).
 \label{eq:full-fiber-measure}
\end{equation}
Dividing \eqref{eq:Ek-fiber-measure} by \eqref{eq:full-fiber-measure}, we obtain
\begin{equation}
 \frac{|E_k\cap B_{\mathbf w}|}{|B_{\mathbf w}|}
 =\frac{|E_k|}{|A_k|}
 =\delta_k.
 \label{eq:fiber-ratio-success}
\end{equation}
Combining the failure and success cases yields
\begin{equation}
 \frac{|E_k\cap B_{\mathbf w}|}{|B_{\mathbf w}|}
 =\delta_k\widetilde m_k(\mathbf w).
 \label{eq:unified-fiber-formula}
\end{equation}

\medskip
\noindent\textbf{Step 2. Turning the fractions into families of leaves.}
Using $|E_k|=z^n\delta_k$, we have
\begin{equation}
 \sum_k|a_k|^2|E_k|
 =z^n\sum_k|a_k|^2\delta_k.
 \label{eq:packing-start}
\end{equation}
For $0<s<1$, put
\begin{equation}
 F_s=\{k\in \mathcal L:\delta_k>s\}.
 \label{eq:Fs-definition}
\end{equation}
For any number $0\le d_0\le1$, the interval of heights $0<s<d_0$ has
length $d_0$. In particular
\begin{equation}
 \delta_k=\int_0^1\one_{\{s<\delta_k\}}\,ds
         =\int_0^1\one_{\{k\in F_s\}}\,ds .
 \label{pack:heights}
\end{equation}
This way of writing a nonnegative quantity as an integral of indicators
of its level sets is called the \emph{layer-cake identity}. Substitute it
into \eqref{eq:packing-start} and interchange the finite sum and the integral.
At each height use \eqref{eq:rho-definition} for $F_s$, with both sides
zero if the family is empty. This gives
\begin{equation}
 \sum_k|a_k|^2|E_k|
 =\int_0^1z^n\sum_{k\in F_s}|a_k|^2\,ds
 \le\rho_z(a)\int_0^1|U_{F_s}|\,ds.
 \label{eq:layer-cake-bound}
\end{equation}

\medskip
\noindent\textbf{Step 3. Bounding the integral of the union areas.}
A fixed fiber $B_{\mathbf w}$ is in $U_{F_s}$ precisely when some surviving leaf
has $\delta_k>s$. The union of the intervals $(0,\delta_k)$ over all
surviving leaves has length equal to their largest $\delta_k$, or zero
if no leaf survives. Therefore
\begin{equation}
 \int_0^1\one_{U_{F_s}}\,ds
 =\max_k\delta_k\widetilde m_k(\mathbf w)
 \qquad\text{on }B_{\mathbf w}.
 \label{eq:layer-cake-fiber}
\end{equation}
Since $E_k\subset\Omega$, formula \eqref{eq:unified-fiber-formula} implies
\begin{equation}
 \frac{|\Omega\cap B_{\mathbf w}|}{|B_{\mathbf w}|}
 \ge\max_k\delta_k\widetilde m_k(\mathbf w).
 \label{eq:Omega-fiber-dominates}
\end{equation}
Multiplying by $|B_{\mathbf w}|$, summing over all fibers, and using
\eqref{eq:layer-cake-fiber}, we obtain
\begin{equation}
 \int_0^1|U_{F_s}|\,ds
 =\sum_{\mathbf w}|B_{\mathbf w}|\max_k\delta_k\widetilde m_k(\mathbf w)
 \le\sum_{\mathbf w}|\Omega\cap B_{\mathbf w}|=|\Omega|.
 \label{eq:union-integral-bound}
\end{equation}
Substituting \eqref{eq:union-integral-bound} into \eqref{eq:layer-cake-bound} proves
\eqref{eq:packing-conclusion}.

\medskip
\noindent\textbf{Step 4. Equality for a maximizing family.}
Suppose $F$ maximizes \eqref{eq:rho-definition} and take $\Omega=U_F$.  For every
$k\in F$, all successful $k$-tiles lie in $A_k\subset U_F$, so
\begin{equation}
 E_k=A_k,
 \qquad
 |E_k|=z^n
 \qquad(k\in F).
 \label{eq:equality-Ek-Ak}
\end{equation}
Hence
\begin{equation}
 \sum_k|a_k|^2|E_k|
 \ge z^n\sum_{k\in F}|a_k|^2
 =\rho_z(a)|U_F|.
 \label{eq:equality-lower}
\end{equation}
Together with the already proved upper bound, this gives equality.
\end{proof}

\section{The product and rectangular BMO norms}
\label{pack:bmo}

Specializing \eqref{intro:product} and \eqref{intro:rect} to the Haar basis,
and using the reductions in Section~\ref{intro:basis}, we have
\begin{equation}
 \|b\|_{\BMO_{\mathrm{prod}}^d}^2
 =\sup_{\substack{\Omega\ \mathrm{open}\\0<|\Omega|<\infty}}
 \frac1{|\Omega|}
 \sum_{R\subset\Omega}|\langle b,h_R\rangle|^2,
 \label{eq:product-BMO-definition}
\end{equation}
\begin{equation}
 \|b\|_{\BMO_{\mathrm{rect}}^d}^2
 =\sup_{Q\text{ dyadic box}}
 \frac1{|Q|}
 \sum_{R\subset Q}|\langle b,h_R\rangle|^2.
 \label{eq:rect-BMO-definition}
\end{equation}
Let
\begin{equation}
 A=\max_{k\in \mathcal L}|a_k|.
 \label{eq:A-max}
\end{equation}

\begin{proposition}[Product and rectangular BMO identities]
\label{prop:BMO-identities}
For the symbols $b_a$ defined in \eqref{eq:ba-definition},
\begin{equation}
 \|b_a\|_{\BMO_{\mathrm{prod}}^d}^2=\rho_p(a),
 \qquad
 \|b_a\|_{\BMO_{\mathrm{rect}}^d}=A.
 \label{eq:BMO-identities}
\end{equation}
For unit weights, the full family $F=\mathcal L$ maximizes $\rho_p(\mathbf1)$ and
\begin{equation}
 |U|=pr_n,
 \qquad
 \rho_p(\mathbf1)=\frac1{r_n}.
 \label{eq:unit-weight-identities}
\end{equation}
\end{proposition}

\begin{proof}
We divide the proof into four steps.

\medskip
\noindent\textbf{Step 1. Coefficient energy from one leaf.}
Recall the coefficient matrix in \eqref{eq:coefficient-matrix} for the
four children of every $I\times J\in\mathcal R_k$. The entries are the
coefficients divided by the square roots of their respective areas.
Every entry has absolute value one.  Therefore, on each active $k$-coefficient tile $T$,
\begin{equation}
 |\langle a_k(G_k+\overline{G_k}),h_T\rangle|^2
 =|a_k|^2|T|.
 \label{eq:single-tile-energy}
\end{equation}
Distinct leaves occupy distinct pairs of Haar depths, so their coefficient supports are
disjoint.  Consequently, for a measurable $\Omega$,
\begin{equation}
 \sum_{R\subset\Omega}|\langle b_a,h_R\rangle|^2
 =\sum_{k\in \mathcal L}|a_k|^2|E_k(\Omega)|.
 \label{eq:energy-Ek-identity}
\end{equation}

\medskip
\noindent\textbf{Step 2. The product identity.}
Section~\ref{pack:independence} proves that the coefficient tilings satisfy the conditional-independence hypotheses
of Lemma~\ref{intro:pack}, with $z=p$. The coefficient tiles are contained
in $Q_0$, so for general $\Omega$ we may apply the lemma to $\Omega\cap Q_0$.
This leaves $E_k(\Omega)$ unchanged and only reduces the area on the right.
Applying the lemma to
\eqref{eq:energy-Ek-identity} gives
\begin{equation}
 \sum_{R\subset\Omega}|\langle b_a,h_R\rangle|^2
 \le\rho_p(a)|\Omega|.
 \label{eq:product-upper}
\end{equation}
Taking the supremum over $\Omega$ yields
\begin{equation}
 \|b_a\|_{\BMO_{\mathrm{prod}}^d}^2
 \le\rho_p(a).
 \label{eq:product-upper-norm}
\end{equation}
If $F$ maximizes the definition of $\rho_p(a)$ and $\Omega=U_F$, the equality part of
Lemma~\ref{intro:pack} gives
\begin{equation}
 \sum_{R\subset U_F}|\langle b_a,h_R\rangle|^2
 =\rho_p(a)|U_F|.
 \label{eq:product-lower-attained}
\end{equation}
Here $U_F$ is a finite union of dyadic rectangles. By the outer
approximation in Section~\ref{intro:basis} we may use it to bound the
open-set supremum from below. Therefore
\begin{equation}
 \|b_a\|_{\BMO_{\mathrm{prod}}^d}^2
 =\rho_p(a).
 \label{eq:product-identity-proved}
\end{equation}

\medskip
\noindent\textbf{Step 3. The rectangular upper bound.}
Fix a dyadic box
\begin{equation}
 Q=I_0\times J_0.
 \label{eq:dyadic-box-Q}
\end{equation}
Every contributing rectangle lies in $Q_0$. If $Q$ misses $Q_0$, its
energy is zero. Otherwise $Q\cap Q_0$ is a dyadic box, since intersecting
two dyadic intervals leaves the smaller one when they meet. Replacing
$Q$ by $Q\cap Q_0$ keeps the numerator and can only decrease the
denominator. We can thus assume $Q\subset Q_0$.

Call a leaf $k$ eligible if its coefficient-tile sidelengths do not exceed the corresponding
sidelengths of $Q$, equivalently if
\begin{equation}
 \ell_x(k)+1\ge \operatorname{depth}(I_0),
 \qquad
 \ell_y(k)+1\ge \operatorname{depth}(J_0).
 \label{eq:eligible-leaf}
\end{equation}
As we move from left to right through the leaves in the H-list, $\ell_x(k)$
increases and $\ell_y(k)$ decreases. Thus the first restriction selects a
final segment of that order and the second selects an initial segment.
The intersection of these two sets is therefore an interval in the leaf order.  If there are at least two, let $k_-$ and $k_+$ be the first and last eligible
leaves, and let $u$ be their last common ancestor.  Put
\begin{equation}
 t=n-\operatorname{lev}(u).
 \label{eq:t-after-u}
\end{equation}
All eligible leaves lie below $u$, so their number is at most
\begin{equation}
 q^t.
 \label{eq:number-eligible}
\end{equation}

Indeed, a whole subtree appears consecutively in the leaf order.
Every leaf between the two extreme leaves belongs to the subtree rooted
at $u$. This subtree has $t$ steps from $u$ to its leaves.

We need the following stronger fact. At every vertex $v$ strictly below
$u$, \emph{one whole comparison word} remains free on $Q$. To check it,
let $i<j$ be the indices in horizontal order of the children of $u$
containing $k_-$ and $k_+$, respectively. Let $h$ be the index of the
child containing $v$.
\begin{itemize}[leftmargin=2em]
 \item If $h>i$, then $v$ comes after $k_-$ in the H-list. Its first
 horizontal comparison digit has index at least $\ell_x(k_-)+2$,
 since the block begins with an unused digit. By eligibility of $k_-$
 the box fixes horizontal digits only through depth at most
 $\ell_x(k_-)+1$. Thus all of $X_v$ is free.
 \item If $h\le i$, then $h<j$. In the V-list the whole subtree of
 child $j$ precedes that of child $h$. Hence $v$ comes after $k_+$
 in that list. Its first vertical comparison digit has index at least
 $\ell_y(k_+)+2$, and $Q$ fixes vertical digits only through depth at
 most $\ell_y(k_+)+1$. Thus all of $Y_v$ is free.
\end{itemize}
On any eligible path these $t$ free words are independent and disjoint
from all the opposite words. Even after fixing the opposite words, the
probability that all $t$ tests pass is $p^t$. Requiring the tests at and
above $u$ can only reduce the fraction of $Q$ that survives. Therefore
\begin{equation}
 |A_k\cap Q|
 \le p^t|Q|
 \qquad(k\text{ eligible}).
 \label{eq:Ak-box-fraction}
\end{equation}
The coefficient tiles from leaf $k$ which lie in $Q$ form a subset of $A_k\cap Q$, so
\begin{equation}
 |E_k(Q)|\le p^t|Q|.
 \label{eq:Ek-box-fraction}
\end{equation}
Using $qp=1$ and \eqref{eq:number-eligible},
\begin{align}
 \sum_{R\subset Q}|\langle b_a,h_R\rangle|^2
 &=\sum_{k\text{ eligible}}|a_k|^2|E_k(Q)|
 \\
 &\le A^2 q^t p^t|Q|
 =A^2|Q|.
 \label{eq:rect-upper-energy}
\end{align}
If at most one leaf is eligible, the same inequality is immediate from $|E_k(Q)|\le|Q|$.
Thus
\begin{equation}
 \|b_a\|_{\BMO_{\mathrm{rect}}^d}
 \le A.
 \label{eq:rect-upper}
\end{equation}

\medskip
\noindent\textbf{Step 4. The rectangular lower bound.}
Choose a leaf $k_*$ with $|a_{k_*}|=A$, and choose any active coefficient tile $T$ of that
leaf.  By \eqref{eq:single-tile-energy},
\begin{equation}
 \frac1{|T|}
 \sum_{R\subset T}|\langle b_a,h_R\rangle|^2
 \ge
 \frac{|\langle b_a,h_T\rangle|^2}{|T|}
 =A^2.
 \label{eq:rect-lower}
\end{equation}
Hence
\begin{equation}
 \|b_a\|_{\BMO_{\mathrm{rect}}^d}
 \ge A.
 \label{eq:rect-lower-norm}
\end{equation}
Together with \eqref{eq:rect-upper}, this proves the rectangular identity.

We prove the remaining statements for unit weights in
Sections~\ref{pack:mass} and~\ref{pack:survival}.
\end{proof}

\section{Why the full family maximizes for unit weights}
\label{pack:mass}

Assume $a_k=1$ for all leaves.  On $U=\{Z>0\}$, distribute one unit of mass equally among the
surviving leaves.  Define
\begin{equation}
 M_k(x,y)
 =
 \begin{cases}
 \dfrac{\one_{A_k}(x,y)}{Z(x,y)},&(x,y)\in U,\\[2mm]
 0,&(x,y)\notin U.
 \end{cases}
 \label{eq:mass-Mk}
\end{equation}
Then
\begin{equation}
 \sum_{k\in \mathcal L}M_k=\one_U.
 \label{eq:mass-sum}
\end{equation}
To see why every leaf has the same expected mass, choose any two leaves.
At the root permute the child subtrees to send the first path's initial
branch onto the second path's initial branch. Within that branch do the
same at the next vertex, continuing until the first leaf is sent to the
second. This relabels vertices while preserving paths, and it preserves
the joint law of the tests because they are independent with the same
parameter. The number of surviving paths is unchanged by the relabeling.
Thus the masses of the two leaves have the same distribution. This
argument uses symmetry of the test outcomes even though the actual
rectangles of different leaves can have different shapes.

Integrating \eqref{eq:mass-sum} and dividing by the number of leaves gives
\begin{equation}
 \int_{Q_0}M_k
 =\frac{|U|}{|\mathcal L|}
 \qquad(k\in \mathcal L).
 \label{eq:mass-symmetry}
\end{equation}
For a subfamily $F\subset\mathcal L$, the total mass it receives vanishes
when none of its leaves survives, and is at most one whenever some leaf
survives. Thus
\begin{equation}
 \sum_{k\in F}M_k
 \le\one_{U_F}.
 \label{eq:subfamily-mass-bound}
\end{equation}
Integrating and using \eqref{eq:mass-symmetry},
\begin{equation}
 |U_F|
 \ge\frac{|F|}{|\mathcal L|}|U|.
 \label{eq:UF-lower}
\end{equation}
For $F\ne\varnothing$, both union measures are positive. Dividing by
their product and rearranging gives
\begin{equation}
 \frac{p^n|F|}{|U_F|}
 \le
 \frac{p^n|\mathcal L|}{|U|}.
 \label{eq:full-family-maximizes}
\end{equation}
Thus $F=\mathcal L$ maximizes $\rho_p(\mathbf1)$.

\section{The survival probabilities \texorpdfstring{$r_j$}{rj}}
\label{pack:survival}

\subsection{Definition and probabilistic meaning}

Let $s_j$ be the probability that a full $q$-ary subtree with $j$ levels has at least one
completely successful root-to-leaf path. Let the multiplicity $Z=\sum_k\one_{A_k}$. At a point of $U=\cup_{k\in \mathcal L}$ $Z$
counts the number of leaves whose paths survive there.  In particular $U=\{Z\ge 1\}$, and  probability of this event is exactly the probability  that a full $q$-ary subtree with $n$ levels has at least one
completely successful root-to-leaf path. On the other hand it is exactly $|U|/|Q_0|=|U|$. The test at the root must first succeed, so it is
convenient to write
\begin{equation}
 s_j=pr_j.
 \label{eq:sj-rj}
\end{equation}
In other words $r_j$ is the conditional probability of survival given
that the root test succeeds. For a one-level tree, survival is exactly
success of the root test.  Hence
\begin{equation}
 s_1=p,
 \qquad
 r_1=1.
 \label{eq:r1}
\end{equation}

For a tree with $j+1$ levels, after the root succeeds, there are $q$ independent child subtrees
with $j$ levels.  Each child subtree survives with probability
\begin{equation}
 s_j=pr_j.
 \label{eq:child-survival}
\end{equation}
The probability that none of the $q$ child subtrees survives is
\begin{equation}
 (1-pr_j)^q.
 \label{eq:no-child-survives}
\end{equation}
Therefore the probability that at least one survives is
\begin{equation}
 1-(1-pr_j)^q.
 \label{eq:at-least-one-child}
\end{equation}
Multiplying by the probability $p$ that the current root test succeeds gives
\begin{equation}
 s_{j+1}
 =p\left[1-(1-pr_j)^q\right].
 \label{eq:sj-recurrence}
\end{equation}
Using $s_{j+1}=pr_{j+1}$, we obtain the recurrence
\begin{equation}
 r_{j+1}
 =1-(1-pr_j)^q.
 \label{eq:rj-recurrence}
\end{equation}
In particular,
\begin{equation}
 r_2=1-(1-p)^q.
 \label{eq:r2}
\end{equation}
After the root succeeds, each of the $q$ children succeeds with probability
$p$. Equation \eqref{eq:r2} gives the probability that at least one succeeds.
For example, when $q=4$ and $n=2$, we have
\begin{equation}
 r_2=1-\left(\frac34\right)^4=\frac{175}{256},\qquad
 |U|=p r_2=\frac{175}{1024}.
 \label{pack:four-survival}
\end{equation}
The four leaves have total area $4p^2=1/4$ when counted with multiplicity.
Their union has the smaller area above. Thus the ratio of the two areas
is $256/175$. This also illustrates why $r_2$ differs from the expected
fraction of successful children, which is just $1/4$.

For the full $n$-level tree,
\begin{equation}
 |U|=s_n=pr_n.
 \label{eq:U-prn}
\end{equation}
Since $|\mathcal L|=q^{n-1}$ and $p=1/q$,
\begin{equation}
 p^n|\mathcal L|
 =p^nq^{n-1}
 =p.
 \label{eq:total-leaf-mass-p}
\end{equation}
Because the full family maximizes for unit weights,
\begin{equation}
 \rho_p(\mathbf1)
 =\frac{p^n|\mathcal L|}{|U|}
 =\frac{p}{pr_n}
 =\frac1{r_n}.
 \label{eq:rho-rn}
\end{equation}

\subsection{First-order asymptotics}

Define
\begin{equation}
 F(x)=1-(1-px)^q.
 \label{eq:F-definition}
\end{equation}
Then $r_{j+1}=F(r_j)$.  Since $qp=1$,
\begin{equation}
 F'(x)=(1-px)^{q-1},
 \label{eq:F-prime}
\end{equation}
\begin{equation}
 -F''(x)=(1-p)(1-px)^{q-2}.
 \label{eq:F-second}
\end{equation}
We want constants independent of $q$, since $q$ grows with $n$.
For $0\le x\le1$, we have
\begin{equation}
 1\ge -F''(x)\ge (1-p)^{q-1}\ge \exp(-1).
 \label{pack:F-uniform}
\end{equation}
For the last inequality, integrate $(1-t)^{-1}$ from zero to $p$ to get
$-\log(1-p)\le p/(1-p)$. Multiplication by $q-1$ gives an upper bound
of one, since $p=1/q$. With $F(0)=0$ and $F'(0)=1$, Taylor's formula
with integral remainder reads
\begin{equation}
 x-F(x)=\int_0^x(x-t)(-F''(t))\,dt .
 \label{pack:F-integral}
\end{equation}
Inserting the two bounds and using $\int_0^x(x-t)\,dt=x^2/2$ gives
\begin{equation}
 c x^2
 \le x-F(x)
 \le Cx^2
 \qquad(0\le x\le1),
 \label{eq:F-quadratic-loss}
\end{equation}
where we may take $c=\exp(-1)/2$ and $C=1/2$.  Applied to $x=r_j$, this yields
\begin{equation}
 c r_j^2
 \le r_j-r_{j+1}
 \le C r_j^2.
 \label{eq:rj-difference-comparison}
\end{equation}
Since $0<r_j\le1$, the upper bound on the loss gives
\begin{equation}
 \tfrac12r_j\le r_j-\tfrac12r_j^2\le r_{j+1}\le r_j .
 \label{pack:adjacent}
\end{equation}
The denominator $r_j r_{j+1}$ is therefore between $r_j^2/2$ and $r_j^2$.
Dividing the loss by this denominator yields
\begin{equation}
 \frac1{r_{j+1}}-\frac1{r_j}
 =\frac{r_j-r_{j+1}}{r_jr_{j+1}}
 \asymp1.
 \label{eq:reciprocal-difference-comparison}
\end{equation}
The difference lies between $c$ and $2C$. Summing these differences
causes all intermediate reciprocals to cancel. Since $1/r_1=1$,
\begin{equation}
 1+c(j-1)\le \frac{1}{r_j}\le 1+2C(j-1).
 \label{pack:reciprocal-range}
\end{equation}
Taking reciprocals gives
\begin{equation}
 r_j\asymp\frac1j.
 \label{eq:rj-asymp-j}
\end{equation}

\subsection{The refined expansion}

To identify the leading constant, differentiate once more,
\begin{equation}
 F'''(x)=(1-p)(1-2p)(1-px)^{q-3}.
 \label{pack:third}
\end{equation}
Since $q\ge4$, its absolute value is at most one throughout $[0,1]$.
Taylor expansion through the quadratic term, with remainder bounded
by $x^3/6$, gives
\begin{equation}
 F(x)
 =x-\frac{1-p}{2}x^2+O(x^3),
 \label{eq:F-Taylor}
\end{equation}
where the implicit constant is absolute.  Consequently,
\begin{equation}
 r_j-r_{j+1}
 =\frac{1-p}{2}r_j^2+O(r_j^3).
 \label{eq:rj-refined-difference}
\end{equation}
By \eqref{pack:adjacent} and \eqref{eq:rj-difference-comparison},
\begin{equation}
 \frac{r_j}{r_{j+1}}=1+\frac{r_j-r_{j+1}}{r_{j+1}}=1+O(r_j).
 \label{pack:next-ratio}
\end{equation}
Dividing \eqref{eq:rj-refined-difference} by $r_j^2$ and multiplying by
\eqref{pack:next-ratio} now gives
\begin{equation}
 \frac1{r_{j+1}}-\frac1{r_j}
 =\frac{1-p}{2}+O(r_j).
 \label{eq:refined-reciprocal-difference}
\end{equation}
Since $r_j\asymp j^{-1}$, the sum of the absolute errors is bounded by
an absolute constant times
$\sum_{j=1}^{n-1}j^{-1}\le 1+\log(n-1)$. Summing the reciprocal
differences from $j=1$ to $n-1$ gives
\begin{equation}
 \frac1{r_n}
 =1+\frac{(1-p)(n-1)}{2}+O(\log n).
 \label{eq:rn-refined}
\end{equation}
We have $(n-1)p\le n/q\le1/n$. Thus the preceding expression is
$n/2+O(\log n)$, and dividing by $n/2$ shows that
\begin{equation}
 \frac1{r_n}\sim\frac{n}{2}\qquad(n\to\infty,\ q\ge n^2).
 \label{eq:rn-main-asymptotic}
\end{equation}
Combining \eqref{eq:rho-rn} and \eqref{eq:rn-main-asymptotic} with the
product identity yields the claimed growth for unit weights,
\begin{equation}
 \|b_n\|_{\BMO_{\mathrm{prod}}^d}^2
 =\frac1{r_n}
 \sim\frac n2.
 \label{eq:BMO-growth}
\end{equation}

\subsection{What does the large ratio count?}

Return to the multiplicity $Z=\sum_k\one_{A_k}$. At a point of $U$ it
counts the number of leaves whose paths survive there. Since $Z$ vanishes
outside $U$, the average of this count on $U$ is
\begin{equation}
 \mathbb E[Z\mid Z>0]
   =\frac{\int_U Z}{|U|}
   =\frac{p}{pr_n}=\frac1{r_n}
   =\|b_n\|_{\BMO_{\mathrm{prod}}^d}^2.
 \label{pack:meaning}
\end{equation}
Each surviving leaf supplies one unit of squared coefficient size per
unit area of its successful tiles. On $U$ we count all those contributions,
even where the tiles overlap. On a single box the eligibility argument
limits the normalized energy to one. This explains the different answers
to the two BMO questions.

The same multiplicity matters for the operator estimate. Averaging a function
on every surviving path could count the same part of its norm many times.
We next see this happen for the input $\one_U$, and then determine which
projection prevents the loss.

\clearpage
\section{The projected embedding}
\label{emb:start}

\subsection{What goes wrong if we simply average?}

Fix a leaf $k$. For a point of $A_k$, let $L_k f$ be the average of $f$ on
the unique rectangle of $\mathcal R_k$ containing that point. We will define
$L_k$ on the whole plane in a moment. Since $m_k=\mathbf 1_{A_k}$, only
the averages on these particular rectangles enter the expression
\begin{equation}
 \sum_{k\in\mathcal L}\|m_k L_k f\|_2^2
 =\sum_{k\in\mathcal L}\sum_{R\in\mathcal R_k}
   |R|\left|\frac{1}{|R|}\int_R f\right|^2.
 \label{emb:raw}
\end{equation}
We would like to bound this sum by a constant times $\|f\|_2^2$, with
the same constant for all trees.

Take $f=\mathbf 1_U$. Every rectangle in $\mathcal R_k$ lies in $A_k$,
and every $A_k$ lies in $U$. Hence the average on every such rectangle
is one. We obtain
\begin{equation}
 m_k L_k\mathbf 1_U=m_k,\qquad
 \sum_{k\in\mathcal L}\|m_k L_k\mathbf 1_U\|_2^2
 =\sum_{k\in\mathcal L}|A_k|=p.
\end{equation}
On the other hand, $\|\mathbf 1_U\|_2^2=|U|=p r_n$. Thus for this one input
the ratio we are trying to control is
\begin{equation}
 \frac{\sum_{k\in\mathcal L}\|m_k L_k\mathbf 1_U\|_2^2}
      {\|\mathbf 1_U\|_2^2}
 =\frac{1}{r_n}\sim\frac n2.
 \label{emb:rawratio}
\end{equation}
This is exactly the overlap that made the product BMO norm large.

The commutator will require the averages of a \emph{projected} input $Pf$.
The projection removes most of each individual strip when the strip
multiplies a function of the preceding digits. Our task is to explain why
this local fact suffices for a uniform estimate of the whole sum.

\subsection{Averages before and after reading a block}

For $j\in\mathbb Z$ let $E_j$ average a function of one variable on all the
dyadic intervals of length $2^{-j}$ on $\mathbb R$. Explicitly,
\begin{equation}
 E_j f(x)=\sum_{I\in\mathcal D_j}\mathbf 1_I(x)
                \frac{1}{|I|}\int_I f(t)\,dt .
 \label{emb:avg}
\end{equation}
This is the orthogonal projection onto functions constant on each such
interval. Indeed, $f-E_j f$ has integral zero on each interval, so it is
orthogonal to every function in that space. In particular,
$\|E_j f\|_2\le\|f\|_2$. We call an operator with this norm inequality a
\emph{contraction}.

For orthogonal projections, $E\le F$ means that every vector in the range
of $E$ belongs to the range of $F$. Equivalently, $EF=FE=E$.
Knowing more digits allows more functions, so
\begin{equation}
 j\le j'\quad\Longrightarrow\quad
 E_j\le E_{j'},\qquad E_j E_{j'}=E_{j'}E_j=E_j .
\end{equation}
The difference $\Delta_j=E_{j+1}-E_j$ selects the information supplied
by the next digit. On each interval of depth $j$ it gives a function
constant on the two halves and of mean zero, hence a multiple of $h_I$.
Consequently
\begin{equation}
 \Delta_j f=\sum_{I\in\mathcal D_j}\langle f,h_I\rangle h_I,
 \qquad E_j f=\sum_{a<j}\Delta_a f .
 \label{emb:haar-levels}
\end{equation}
The second equality is in $L^2(\mathbb R)$ and follows from the Haar basis
expansion. The sibling shift $S$ exchanges Haar functions at the same
depth up to a sign. It therefore commutes with $\Delta_j$ and with $E_j$.

Write $E_j^x$ for averaging in $x$ while keeping $y$ fixed, and $E_j^y$
for averaging in $y$ while keeping $x$ fixed. Averages in different
variables commute by iterated integration. On $Q_0$, for $j\ge 0$, an
average in $x$ fixes the first $j$ binary digits of $x$ and averages over
all remaining $x$-digits.

We use the equality tests \eqref{eq:vertex-test} throughout. Each block
consists of an unused digit followed by the $d$ comparison digits.
With $s_H(v),s_V(v)$ the two positions of $v$, the numbers of digits
preceding the blocks are
\[
 d_x(v)=(d+1)(s_H(v)-1),\qquad d_y(v)=(d+1)(s_V(v)-1).
\]
At a leaf $k$ the depths through the ends of its blocks are
$\ell_x(k)=d_x(k)+d+1$ and $\ell_y(k)=d_y(k)+d+1$.
We average just before a vertex or just after a leaf as follows.
\begin{align}
 D_v^x&=E_{d_x(v)}^x,\qquad D_v^y=E_{d_y(v)}^y,\qquad
 D_v=D_v^xD_v^y, \label{emb:D}\\
 L_k^x&=E_{\ell_x(k)}^x,\qquad L_k^y=E_{\ell_y(k)}^y,\qquad
 L_k=L_k^xL_k^y. \label{emb:L}
\end{align}
\textbf{What is a prefix rectangle?}
A \emph{prefix} consists of the first few digits after the binary
point, with no gaps. For example, the first two digits of
$x=.01101\ldots$ are $01$. Writing $x=.01\ldots$ leaves every
later digit free, so it describes a whole interval.

Each digit tells us which half to take. For $x=.01\ldots$ the $0$
selects the left half $[0,1/2)$, then the $1$ selects the right half
of that interval, $[1/4,1/2)$. For $y=.1\ldots$, the $1$ selects the
upper half $[1/2,1)$. Combining the two pieces of information gives
\[
 \{(x,y)\in Q_0:x=.01\ldots,\ y=.1\ldots\}
 =\underbrace{[1/4,1/2)}_{\text{possible }x}
       \times\underbrace{[1/2,1)}_{\text{possible }y}.
\]
This product is a \emph{prefix rectangle}. The two prefixes may have different lengths.

\textbf{Where do we stop at a vertex?}
Read the first $d_x(v)$ digits of $x$ and the first $d_y(v)$ of $y$,
stopping just \emph{before} the block of $v$ in each list. The resulting
\emph{prefix rectangle at $v$} is an \emph{atom of $D_v$} in $Q_0$.
Its sides have lengths $2^{-d_x(v)}$ and $2^{-d_y(v)}$.
At the root both prefixes are empty, so the rectangle is all of $Q_0$.

\newpage
\textbf{What does $D_vh=h$ mean?}
Two points have the same prefixes at $v$ precisely when they belong to
the same prefix rectangle $Q$. On this rectangle $D_v$ takes the average
\[
 (D_v h)(x,y)=\frac1{|Q|}\int_Q h,\qquad (x,y)\in Q.
\]
Thus for $h$ supported on $Q_0$, the condition $D_vh=h$ means that $h$
has a single value $h_Q$ almost everywhere on each such $Q$. This value
may change from one rectangle to the next. It can depend even on
earlier digits from vertices outside the path to $v$.

\textbf{Return to the first leaf $k_0$.}
For $n=2$, $q=4$, put $k=k_0$. This leaf comes first among the leaves
in the H-list and last in the V-list. Its block has three digits, so
\begin{equation}
 (d_x(k),d_y(k))=(3,12),\qquad
 (\ell_x(k),\ell_y(k))=(6,15).
\end{equation}
Take a point of $R_0$ from \eqref{eq:first-explicit-R0}. The bar separates its prefixes from the block at $k$.
\[
 \begin{array}{c@{\qquad}c|c@{\qquad}c@{\quad}l}
 \text{coordinate}&\text{prefix before }k& \text{unused digit}&\text{comparison word}&\\
 x&010 & 1 & 10 &\ldots\\
 y&010\,000\,000\,000 & 0 & 10 &\ldots
 \end{array}
\]
The two prefixes represent the integers $2$ and $1024$. Hence $D_k$ averages over
\[
 Q=A\times B=
 \left[\frac28,\frac38\right)
 \times\left[\frac{1024}{4096},\frac{1025}{4096}\right).
\]
The prefixes alone leave all six digits to the right of the bar free.
The unused digits $1,0$ select the lower right quarter of $Q$.
The words $10,10$ then select the smaller rectangle $R_0$, on which
$L_k$ averages. The equality test succeeds there. See
Figure~\ref{fig:emb-copies}.

All projections in \eqref{emb:D} and \eqref{emb:L} commute. Since each
ancestor precedes $k$ in both lists, we have
\begin{equation}
 v\in[k]\quad\Longrightarrow\quad
 D_v^x\le L_k^x,\qquad D_v^y\le L_k^y .
\end{equation}

\subsection{The two projections needed for the sibling shift}

\begin{proposition}[Projected embedding for the odd sibling shift]
\label{emb:prop}
Use the blocks of Section~\ref{tree:general}, with $q=2^d\ge n^2$,
$p=1/q$ and $W_v=\one_{\{X_v=Y_v\}}$ on $Q_0$. For the shift $S$
of \eqref{intro:shift}--\eqref{intro:shift-properties}, choose one
of the two projections
\[
 \begin{aligned}
 P^S_{++}&=\tfrac14(\mathrm{Id}-iS_1-iS_2-S_1S_2),\\
 P^S_{--}&=\tfrac14(\mathrm{Id}+iS_1+iS_2-S_1S_2).
 \end{aligned}
\]
Write $P$ for the chosen projection and put $C=\sqrt2$.
For every vertex $v$ and every $h\in L^2(\mathbb R^2)$ supported on
$Q_0$ with $D_vh=h$, we have
\begin{equation}
 \|P(W_v h)\|_2\le Cp\|h\|_2 .
 \label{emb:strip}
\end{equation}
For the whole tree, every $f\in L^2(\mathbb R^2)$ satisfies
\begin{equation}
 \sum_{k\in\mathcal L}\|m_k L_k P f\|_2^2\le K\|f\|_2^2,\qquad
 K=1+\bigl(1+C\sqrt{(n-1)p}\bigr)^2
       +\frac{4(n-1)}{\sqrt q}<8 .
 \label{emb:K}
\end{equation}
\end{proposition}

The word \emph{embedding} refers to the map from one function $f$ to
the family $(m_k L_k P f)_{k\in\mathcal L}$, measured by the sum of the squared
norms of its entries. To see the gain in \eqref{emb:strip}, fix either
comparison word. Exactly one of the $q$ possible words in the other
coordinate matches it. The unused digits are free, so the fraction
passing the test is $p$ on each atom of $D_v$. If $D_v h=h$ and $h$ is supported
on $Q_0$, then
\begin{equation}
 \|W_v h\|_2^2=\int_{Q_0} W_v |h|^2=p\|h\|_2^2.
 \label{emb:unprojected}
\end{equation}
Before applying $P$, the norm is $\sqrt p\,\|h\|_2$. After applying $P$,
the required bound is $Cp\|h\|_2$. We will need the extra factor
$C\sqrt p$ at the last common vertex of two paths.

Why should a projection save a factor of order $1/\sqrt q$?
Once the two unused bits are fixed, the strip consists of $q$
smaller rectangles.
We will see the cancellation by comparing the strip at two successive
resolutions. All the changes after the first comparison disappear in
pairs. Only the average and the first change need to be estimated.

\subsection{The expansion of one dyadic strip}

\textbf{What the two projections do.}
On the pair $(h_{I_-},h_{I_+})$ the rule \eqref{intro:shift} gives
$S h_{I_-}=-h_{I_+}$ and $S h_{I_+}=h_{I_-}$. Thus
\[
 S(h_{I_-}+i\sigma h_{I_+})=i\sigma(h_{I_-}+i\sigma h_{I_+}),
 \qquad
 P^S_\sigma=\tfrac12
 \begin{pmatrix}1&-i\sigma\\ i\sigma&1\end{pmatrix}
 \quad\text{on this pair}.
\]
The matrix projects onto the displayed eigenvector. Every Haar function
belongs to exactly one such pair. By \eqref{intro:shift-properties} and
\eqref{intro:signs}, the four joint orthogonal projections are
\begin{equation}
 P_{\sigma\tau}^S
 =\tfrac14(\mathrm{Id}-i\sigma S_1)(\mathrm{Id}-i\tau S_2),
 \qquad \sigma,\tau\in\{-1,1\}.
 \label{emb:four}
\end{equation}
Since $S$ exchanges siblings at the same depth, \eqref{emb:haar-levels}
shows that all four commute with each of $D_v^x,D_v^y,L_k^x,L_k^y$.
On their ranges the product $S_1S_2$ acts by $(i\sigma)(i\tau)=-\sigma\tau$.

\begin{center}
\small
\renewcommand{\arraystretch}{1.18}
\begin{tabular}{@{}cccc l@{}}
\toprule
Projection & $S_1$ & $S_2$ & $S_1S_2$ & Effect on $F$ with $S_1S_2F=F$\\
\midrule
$P^S_{++}$ & $i$  & $i$  & $-1$ & $P^S_{++}F=0$\\
$P^S_{--}$ & $-i$ & $-i$ & $-1$ & $P^S_{--}F=0$\\
$P^S_{+-}$ & $i$  & $-i$ & $+1$ & may retain a component\\
$P^S_{-+}$ & $-i$ & $i$  & $+1$ & may retain a component\\
\bottomrule
\end{tabular}
\end{center}
Indeed, for either of the first two projections,
\begin{equation}
 P S_1S_2=S_1S_2 P=-P .
 \label{emb:minus}
\end{equation}
If $S_1S_2 F=F$, then $PF=PS_1S_2F=-PF$, so $PF=0$. Our task is
to find the pieces of the strip that are fixed by this double shift.

\textbf{Why will these two projections suffice?}
Recall from \eqref{eq:Gk-definition} that $G_k$ has signs $++$ and
$\overline{G_k}$ has signs $--$. The average $L_k f$ is constant on
each rectangle carrying a tensor $z_I\otimes z_J$, so multiplication by
$L_k f$ preserves those signs. In Step~4 of Lemma~\ref{sib:lemma}
this forces the terms that need the embedding to vanish for mixed
signs. All four signs still enter the commutator norm.

\newpage

\textbf{The strip inside one atom.}
Fix $v$ and an atom $Q=A\times B$ of $D_v$ in $Q_0$. The value of $h$
is a single scalar $h_Q$ throughout $Q$. Read just the two unused
digits. This divides $Q$ into the four rectangles
$I\times J=A_\varepsilon\times B_\delta$, where we write $0$ for the
left or lower child and $1$ for the right or upper child. Each of the
four rectangles carries the same test.

For a word $\omega$, let $I_\omega$ be the descendant of $I$ reached
by following its digits, and use the same convention for $J_\omega$.
The empty word leaves the interval unchanged. The exact set in one
of the four rectangles is
\[
 \{W_v=1\}\cap(I\times J)
   =\mathop{\dot\bigcup}_{\omega\in\{0,1\}^d}
                     I_\omega\times J_\omega .
\]
For instance, the word $01$ selects the right half of the left half
of $I$ and the upper half of the lower half of $J$. Each small rectangle
has area $|I||J|/q^2$. Taking one in every column
and one in every row gives $|I||J|/q$ in total. This is the area
calculation behind \eqref{emb:unprojected}.

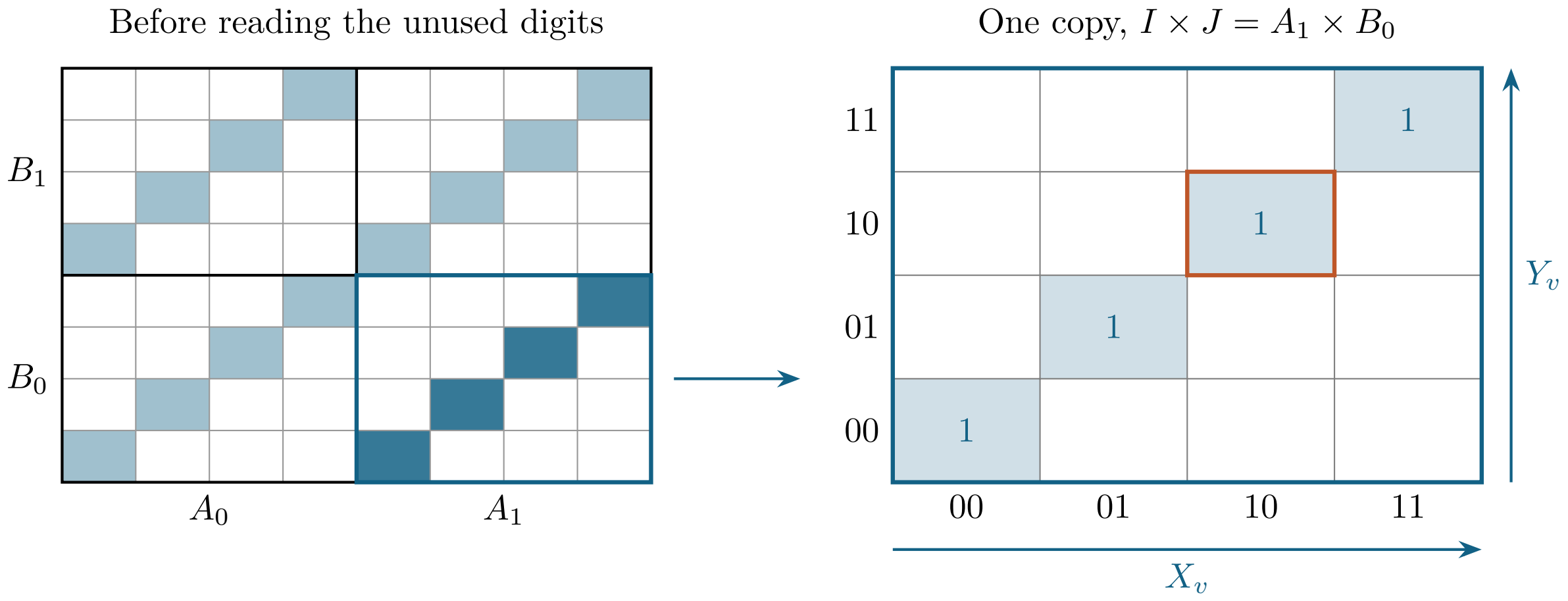
\begin{figure}[htbp]
\centering
\begin{tikzpicture}[font=\small,>=Stealth]
 \begin{scope}[x=.74cm,y=.52cm]
  \node at (4,8.85) {Before reading the unused digits};
  \foreach \a in {0,4}{
    \foreach \b in {0,4}{
      \foreach \s in {0,...,3}{
        \fill[stripblue!40] (\a+\s,\b+\s) rectangle ++(1,1);
      }
    }
  }
  \foreach \s in {0,...,3}{
    \fill[stripblue!85] (4+\s,\s) rectangle ++(1,1);
  }
  \foreach \s in {1,...,7}{\draw[thin,black!40] (\s,0)--(\s,8) (0,\s)--(8,\s);}
  \draw[thick] (0,0) rectangle (8,8) (4,0)--(4,8) (0,4)--(8,4);
  \draw[stripblue,very thick] (4,0) rectangle (8,4);
  \node[below] at (2,0) {$A_0$};
  \node[below] at (6,0) {$A_1$};
  \node[left] at (0,2) {$B_0$};
  \node[left] at (0,6) {$B_1$};
 \end{scope}
 \begin{scope}[shift={(8.35cm,0cm)},x=1.48cm,y=1.04cm]
  \node at (2,4.425) {One copy, $I\times J=A_1\times B_0$};
  \foreach \s/\w in {0/00,1/01,2/10,3/11}{
    \fill[stripblue!20] (\s,\s) rectangle ++(1,1);
    \node[text=stripblue] at (\s+.5,\s+.5) {$1$};
    \node[below] at (\s+.5,0) {$\w$};
    \node[left] at (0,\s+.5) {$\w$};
  }
  \foreach \s in {1,...,3}{\draw[black!50] (\s,0)--(\s,4) (0,\s)--(4,\s);}
  \draw[stripblue,very thick] (0,0) rectangle (4,4);
  \draw[striprust,very thick] (2,2) rectangle (3,3);
  \draw[->,stripblue,thick] (0,-.65)--node[below] {$X_v$} (4,-.65);
  \draw[->,stripblue,thick] (4.2,0)--node[right] {$Y_v$} (4.2,4);
 \end{scope}
 \draw[stripblue,thick,->] (6.15,1.04)--(7.42,1.04);
\end{tikzpicture}
\caption{For $q=4$ the two unused digits give four copies of the same
strip in the prefix rectangle $Q$. In the enlarged lower right copy,
the outlined cell has words $10,10$. It is $R_0$ in the example
of $k_0$. Blank cells have value zero. The axes are rescaled independently.}
\label{fig:emb-copies}
\end{figure}

In Figure~\ref{fig:emb-copies} the words increase to the right and
upwards. Thus equality gives a rising diagonal in each copy. The
\emph{antidiagonal} of \eqref{eq:constant-depth-sum} concerns the
\emph{depths} of different leaves. Reversing the order of the vertices
in the two lists does not reverse the bits within a word. We will see
antidiagonal rectangles in the action of a \emph{single} shift below.

\textbf{Reading one comparison at a time.}
Use the height-one Haar functions of \eqref{intro:haar}. Set
\begin{equation}
 F_\omega=h_{I_\omega}^\infty\otimes h_{J_\omega}^\infty,
 \qquad h_K^\infty=\one_{K_+}-\one_{K_-}.
 \label{emb:checker}
\end{equation}
On the four children of $I_\omega\times J_\omega$ the function
$F_\omega$ is $+1$ where the next two bits match and $-1$ where
they differ. It vanishes elsewhere. We call this pattern a checkerboard.

\textbf{The case $q=4$.} Before any comparison, the chance of
success is $1/4$. After one comparison it is $1/2$ on the matching
halves and zero on the other two halves. After the second comparison
we know the answer. Multiplying all three stages by four gives
\[
 4W_v\one_{I\times J}
    =\one_{I\times J}+F_{\varnothing}+2(F_0+F_1).
\]

The first change records a comparison on all of $I\times J$.
The second change is confined to the two rectangles where the first
comparison succeeded. This distinction is the key to the cancellation.

\newpage
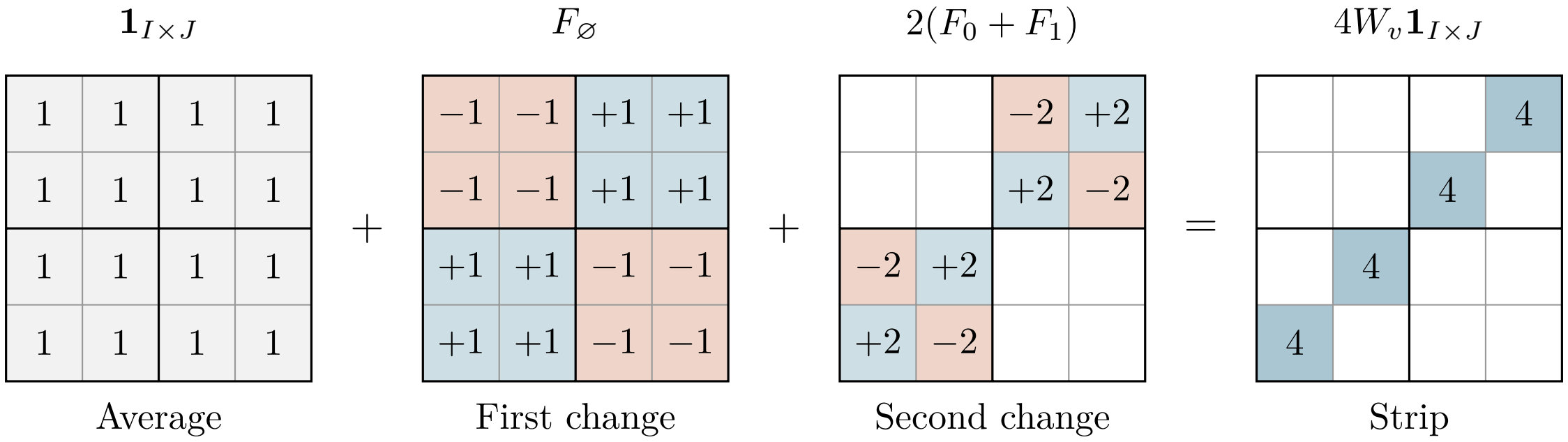
\begin{figure}[htbp]
\centering
\begin{tikzpicture}[x=.724cm,y=.724cm,font=\small]
 \newcommand{\stripcell}[4]{%
   \fill[#3] (#1,#2) rectangle ++(1,1);
   \node at (#1+.5,#2+.5) {$#4$};}
 \newcommand{\stripgrid}{%
   \foreach \s in {1,3}{\draw[thin,black!40] (\s,0)--(\s,4) (0,\s)--(4,\s);}
   \draw[semithick] (0,0) rectangle (4,4) (2,0)--(2,4) (0,2)--(4,2);}
 \begin{scope}
  \foreach \a in {0,...,3}{\foreach \b in {0,...,3}{
    \stripcell{\a}{\b}{black!5}{1}}}
  \stripgrid
  \node at (2,4.66) {$\one_{I\times J}$};
  \node[below] at (2,-.1) {Average};
 \end{scope}
 \node at (4.73,2) {\large $+$};
 \begin{scope}[shift={(5.46,0)}]
  \foreach \a in {0,1}{\foreach \b in {0,1}{
    \stripcell{\a}{\b}{stripblue!21}{+1}
    \stripcell{\a+2}{\b+2}{stripblue!21}{+1}
    \stripcell{\a}{\b+2}{striprust!25}{-1}
    \stripcell{\a+2}{\b}{striprust!25}{-1}}}
  \stripgrid
  \node at (2,4.66) {$F_{\varnothing}$};
  \node[below] at (2,-.1) {First change};
 \end{scope}
 \node at (10.19,2) {\large $+$};
 \begin{scope}[shift={(10.92,0)}]
  \foreach \a in {0,2}{
    \stripcell{\a}{\a}{stripblue!21}{+2}
    \stripcell{\a+1}{\a+1}{stripblue!21}{+2}
    \stripcell{\a+1}{\a}{striprust!25}{-2}
    \stripcell{\a}{\a+1}{striprust!25}{-2}}
  \stripgrid
  \node at (2,4.66) {$2(F_0+F_1)$};
  \node[below] at (2,-.1) {Second change};
 \end{scope}
 \node at (15.65,2) {\large $=$};
 \begin{scope}[shift={(16.38,0)}]
  \foreach \a in {0,...,3}{\stripcell{\a}{\a}{stripblue!36}{4}}
  \stripgrid
  \node at (2,4.66) {$4W_v\one_{I\times J}$};
  \node[below] at (2,-.1) {Strip};
 \end{scope}
\end{tikzpicture}
\caption{Add the entries at the same position in all three panels on
the left. Blank entries are zero. The two smaller checkerboards in the
third panel have equal weights. Their sum disappears under either
equal-sign projection.}
\label{fig:emb-changes}
\end{figure}

Read Figure~\ref{fig:emb-changes} at a fixed position, say column
$01$ and row $00$. The first comparison succeeds and the second fails.
The three entries are $1,1,-2$. In column $01$ and row $01$ both
succeed, giving $1,1,2$. If the first fails, the entries are $1,-1,0$.
Multiplication by $p=1/4$ gives exactly the three answers $0,1,0$.

\textbf{Any number of comparison digits.} On $Q$ let $w_r$ be the
conditional probability of a full match after reading the two unused
digits and $r$ comparison digits in each coordinate. Extend $w_r$ by
zero outside $Q$. A previous mismatch forces $w_r=0$. On a match
there are $d-r$ pairs left. In a fixed copy $I\times J$ we have
\begin{equation}
 w_r\one_{I\times J}=2^{-(d-r)}\sum_{|\omega|=r}
            \one_{I_\omega\times J_\omega}
     =p\,2^r\sum_{|\omega|=r}\one_{I_\omega\times J_\omega}.
\end{equation}
The next comparison doubles the nonzero value on a match and drops it
to zero on a mismatch. The change is therefore
\begin{equation}
 (w_{r+1}-w_r)\one_{I\times J}
 =p\,2^r\sum_{|\omega|=r} F_\omega .
\end{equation}
Starting with $w_0=p\one_Q$ and adding these changes gives
$w_d=W_v\one_Q$. On one copy the expansion is
\begin{equation}
 W_v\one_{I\times J}
 =p\left(\one_{I\times J}
 +\sum_{r=0}^{d-1}2^r\sum_{|\omega|=r} F_\omega\right).
 \label{emb:haar}
\end{equation}

\subsection{Why the first comparison is different}\label{emb:comparison}

Go back to $q=4$. Write the two blocks at $v$ as
\[
 \begin{array}{c|ccc}
    &\text{unused}&\text{first comparison}&\text{second comparison}\\ \hline
 x  &\varepsilon & a_1 & a_2\\
 y  &\delta      & b_1 & b_2
 \end{array}
\]
There are two comparisons, since $4=2^2$. What can disappear under
projection is the \emph{change} in our prediction of a match. On $Q$,
\[
 w_0=\tfrac14,\qquad
 w_1=\tfrac12\one_{\{a_1=b_1\}},\qquad
 w_2=\one_{\{a_1=b_1,\ a_2=b_2\}} .
\]
For $P=P^S_{++}$ or $P^S_{--}$ we will show that
$P(w_2-w_1)=0$ but $P(w_1-w_0)\ne0$. In particular $Pw_2=Pw_1$.
The second comparison still changes the set of surviving points.

\newpage
\textbf{1. Which digit does the shift move?}
Let $A_0,A_1$ denote the two halves of $A$. The unused digit
$\varepsilon=0$ selects $A_0$. On $A_0$ the function $h_{A_0}^\infty$
has value $-1$ when $a_1=0$ and $+1$ when $a_1=1$. The table reads
the four quarters of $A$ from left to right.
\[
 \begin{array}{c|rr|rr}
 (\varepsilon,a_1)&00&01&10&11\\ \hline
 h_{A_0}^\infty                 &-1&+1&0&0\\
 S h_{A_0}^\infty=-h_{A_1}^\infty&0&0&+1&-1
 \end{array}
\]
The Haar function reads $a_1$ inside its supporting interval. The
sibling shift moves that support from $\varepsilon=0$ to $\varepsilon=1$
and contributes a minus sign. In the reverse direction it contributes
a plus sign. For a Haar function reading $a_2$ the same rule applies
one level deeper. Now $a_1$ selects the sibling. The rule in $y$
is identical.
\[
 \begin{array}{lcc}
  & \text{bits locating the two supports}
  &\text{bits giving the Haar values}\\ \hline
  \text{First change} &(\varepsilon,\delta)&(a_1,b_1)\\
  \text{Second change} &(a_1,b_1)&(a_2,b_2)
 \end{array}
\]
In each row the sign from each shift comes from the middle column.

\textbf{2. Which sibling positions actually occur?}
The first change $w_1-w_0$ has size $1/4$ with sign determined by
$a_1=b_1$ or $a_1\ne b_1$. It occurs for \emph{every} choice of
$(\varepsilon,\delta)$. For the second change $w_2-w_1$ we must
already have $a_1=b_1$. On a mismatch $w_1=w_2=0$. On a match the
change has size $1/2$ with sign determined by the second comparison.

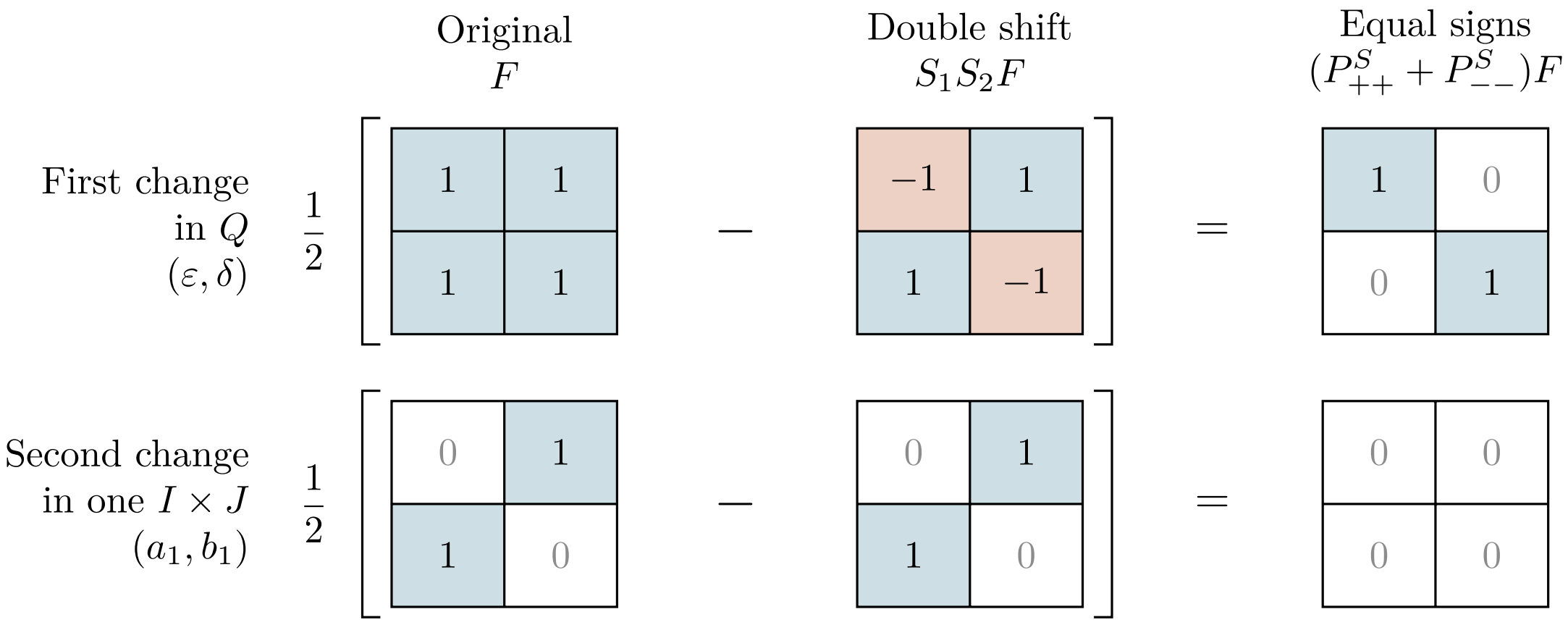
\begin{figure}[!ht]
\centering
\begin{tikzpicture}[x=1.03cm,y=.94cm,font=\small,>=Stealth]
 \newcommand{\bitarray}[4]{%
   \foreach \u/\v/\val in {0/0/#1,1/0/#2,0/1/#3,1/1/#4}{
    \ifnum\val=1\relax
       \fill[stripblue!21] (\u,\v) rectangle ++(1,1);
       \node at (\u+.5,\v+.5) {$1$};
    \else
       \ifnum\val=-1\relax
        \fill[striprust!27] (\u,\v) rectangle ++(1,1);
        \node at (\u+.5,\v+.5) {$-1$};
       \else
        \node[black!45] at (\u+.5,\v+.5) {$0$};
       \fi
    \fi}
   \draw[semithick] (0,0) rectangle (2,2) (0,1)--(2,1) (1,0)--(1,2);}
 \node[align=center] at (1,2.74) {Original\\$F$};
 \node[align=center] at (5.13,2.74) {Double shift\\$S_1S_2 F$};
 \node[align=center] at (9.26,2.74) {Equal signs\\$(P^S_{++}+P^S_{--})F$};
 \foreach \j in {0,-2.65}{
   \begin{scope}[shift={(0,\j)}]
     \node at (-.69,1) {$\dfrac12$};
     \draw[semithick] (-.10,-.10)--(-.26,-.10)--(-.26,2.10)--(-.10,2.10);
     \draw[semithick] (6.23,-.10)--(6.39,-.10)--(6.39,2.10)--(6.23,2.10);
     \node at (3.05,1) {\Large $-$};
     \node at (7.28,1) {\large $=$};
   \end{scope}}
 \node[align=right,anchor=east] at (-1.13,1)
  {First change\\in $Q$\\$(\varepsilon,\delta)$};
 \node[align=right,anchor=east] at (-1.13,-1.65)
  {Second change\\in one $I\times J$\\$(a_1,b_1)$};
 \bitarray{1}{1}{1}{1}
 \begin{scope}[shift={(4.13,0)}]\bitarray{1}{-1}{-1}{1}\end{scope}
 \begin{scope}[shift={(8.26,0)}]\bitarray{0}{1}{1}{0}\end{scope}
 \begin{scope}[shift={(0,-2.65)}]\bitarray{1}{0}{0}{1}\end{scope}
 \begin{scope}[shift={(4.13,-2.65)}]\bitarray{1}{0}{0}{1}\end{scope}
 \begin{scope}[shift={(8.26,-2.65)}]\bitarray{0}{0}{0}{0}\end{scope}
\end{tikzpicture}
\caption{Each entry is the coefficient of a whole checkerboard.
We have factored out $1/4$ in the top row and $1/2$ in the bottom row.
The $x$-bit increases to the right and the $y$-bit upwards.
The bottom left position is $00$, the top right is $11$.}
\label{fig:emb-two-scales}
\end{figure}

Indeed, adding the two formulas in Proposition~\ref{emb:prop} gives
\[
 P^S_{++}+P^S_{--}=\tfrac12(\mathrm{Id}-S_1S_2).
\]
Read the top row at position $10$ (lower right). The original
coefficient is $1$. The double shift brings in the coefficient from
$01$ with a minus sign. The result is $(1-(-1))/2=1$. At $00$ the
result is $(1-1)/2=0$. In the bottom row there is nothing in the
two antidiagonal positions to begin with. Every entry cancels.

\newpage
\textbf{3. How much of the first comparison survives?}
Return to the \emph{whole} prefix rectangle $Q=A\times B$.
For each pair of unused digits put
\[
 H_{\varepsilon\delta}
   =h_{A_\varepsilon}^\infty\otimes h_{B_\delta}^\infty .
\]
On its rectangle the two factors read $a_1$ and $b_1$, so their
product is $+1$ on equality and $-1$ on inequality. In particular
\[
 4(w_1-w_0)=H_{00}+H_{01}+H_{10}+H_{11}.
\]
Both unused digits are free. Here is the effect of the double shift
on all four terms, with the two signs written separately,
\[
\begin{array}{c|c|c}
 \text{input}&\text{signs from }S_1,S_2&\text{output of }S_1S_2\\ \hline
 H_{00}&(-1)(-1)&\phantom{-}H_{11}\\
 H_{11}&(+1)(+1)&\phantom{-}H_{00}\\
 H_{01}&(-1)(+1)&-H_{10}\\
 H_{10}&(+1)(-1)&-H_{01}
\end{array}
\]
The first two rows exchange places with sign $+1$. They disappear
under either $P$ by \eqref{emb:minus}. The last two exchange places
with sign $-1$. This explains the upper row of
Figure~\ref{fig:emb-two-scales} for the \emph{sum} of the projections.

To see that \emph{each} projection retains something, let
$P=P^S_{\sigma\sigma}$, $\sigma=\pm1$. In the $x$ variable,
\[
 P^S_\sigma h_{A_0}^\infty
    =\tfrac12(h_{A_0}^\infty+i\sigma h_{A_1}^\infty),\qquad
 P^S_\sigma h_{A_1}^\infty
    =-i\sigma P^S_\sigma h_{A_0}^\infty .
\]
Apply the same formula in $B$. Starting with $PH_{00}$, changing
one index from $0$ to $1$ multiplies the projection by $-i\sigma$.
Changing both gives $(-i\sigma)^2=-1$. Thus
\[
 \begin{aligned}
 P(H_{00}+H_{11})&=(1-1)PH_{00}=0,\\
 P(H_{01}+H_{10})&=(-i\sigma-i\sigma)PH_{00}=-2i\sigma PH_{00}.
 \end{aligned}
\]
The two antidiagonal terms add with exactly the same phase.
To see their sum explicitly, expand the two one-variable projections,
\[
 PH_{00}
 =\tfrac14\bigl(H_{00}+i\sigma H_{01}
                      +i\sigma H_{10}-H_{11}\bigr).
\]
Multiplying by $-2i\sigma$ gives
\[
 4P(w_1-w_0)=
 \tfrac12\bigl(-i\sigma H_{00}+H_{01}+H_{10}+i\sigma H_{11}\bigr).
\]
At each point of $Q$ exactly one of the four checkerboards is nonzero,
and its absolute value is one. Thus, almost everywhere on $Q$,
\[
 \boxed{\quad |w_1-w_0|=\tfrac14,\qquad
              |P(w_1-w_0)|=\tfrac18 .\quad}
\]
For a single equal-sign projection the first change retains half its
norm and a quarter of its squared norm. Only the antidiagonal
\emph{input} pair contributed, but its projection occupies all four
rectangles.

\newpage
\textbf{4. Why does the entire second change disappear?}
Fix the unused digits $\varepsilon,\delta$ and work in one copy
$I\times J=A_\varepsilon\times B_\delta$. There are four possible
positions determined by $a_1,b_1$. Only two carry the second change.
In the notation of Figure~\ref{fig:emb-changes},
\[
 (w_2-w_1)\one_{I\times J}
 =\tfrac12\bigl(
 \underbrace{h_{I_0}^\infty\otimes h_{J_0}^\infty}_{F_0,\ a_1=b_1=0}
 +
 \underbrace{h_{I_1}^\infty\otimes h_{J_1}^\infty}_{F_1,\ a_1=b_1=1}
 \bigr).
\]
Each Haar factor now reads the \emph{second} comparison bit. The
sibling position is given by the \emph{first} one. Since those
positions agree in both coordinates, we have
\[
 S_1S_2F_0=(-1)(-1)F_1=F_1,\qquad
 S_1S_2F_1=(+1)(+1)F_0=F_0 .
\]
The sum is fixed by $S_1S_2$, so \eqref{emb:minus} gives $P(F_0+F_1)=0$.
Equivalently $PF_1=(-i\sigma)^2PF_0=-PF_0$. There is no antidiagonal
pair left to contribute.

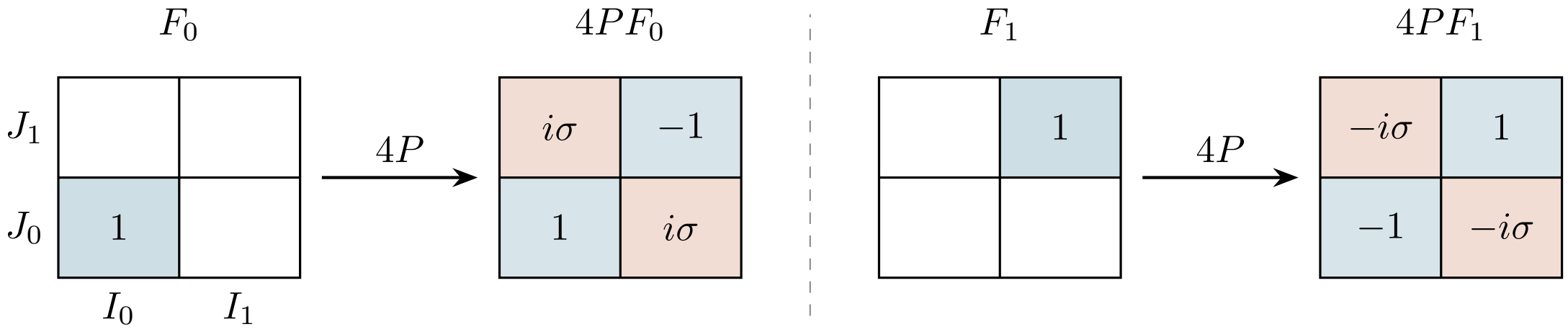
\begin{figure}[htbp]
\centering
\begin{tikzpicture}[x=1.11cm,y=.92cm,font=\small,>=Stealth]
 \newcommand{\siblingframe}{%
   \draw[semithick] (0,0) rectangle (2,2) (0,1)--(2,1) (1,0)--(1,2);}
 \newcommand{\siblinginput}[1]{%
   \fill[stripblue!21] (#1,#1) rectangle ++(1,1);
   \node at (#1+.5,#1+.5) {$1$};
   \siblingframe}
 \newcommand{\siblingoutput}[4]{%
   \fill[stripblue!17] (0,0) rectangle (1,1) (1,1) rectangle (2,2);
   \fill[striprust!20] (0,1) rectangle (1,2) (1,0) rectangle (2,1);
   \siblingframe
   \node at (.5,.5) {$#1$};
   \node at (1.5,.5) {$#2$};
   \node at (.5,1.5) {$#3$};
   \node at (1.5,1.5) {$#4$};}
 \node at (1,2.53) {$F_0$};
 \siblinginput{0}
 \node[left] at (0,.5) {$J_0$};
 \node[left] at (0,1.5) {$J_1$};
 \node[below] at (.5,0) {$I_0$};
 \node[below] at (1.5,0) {$I_1$};
 \draw[thick,->] (2.18,1)--node[above] {$4P$} (3.47,1);
 \begin{scope}[shift={(3.65,0)}]
   \node at (1,2.53) {$4PF_0$};
   \siblingoutput{1}{i\sigma}{i\sigma}{-1}
 \end{scope}
 \draw[black!45,dashed] (6.22,-.38)--(6.22,2.63);
 \begin{scope}[shift={(6.79,0)}]
   \node at (1,2.53) {$F_1$};
   \siblinginput{1}
   \draw[thick,->] (2.18,1)--node[above] {$4P$} (3.47,1);
 \end{scope}
 \begin{scope}[shift={(10.44,0)}]
   \node at (1,2.53) {$4PF_1$};
   \siblingoutput{-1}{-i\sigma}{-i\sigma}{1}
 \end{scope}
\end{tikzpicture}
\caption{Here $P=P^S_{\sigma\sigma}$. Each entry is a \emph{coefficient}
of the checkerboard $h_{I_a}^\infty\otimes h_{J_b}^\infty$ on its
rectangle $I_a\times J_b$. Blank entries are zero. The two output
arrays add to zero in all four positions, including the two
antidiagonal positions created by shifting just one coordinate.}
\label{fig:emb-pair}
\end{figure}

In Figure~\ref{fig:emb-pair}, the diagonal entries come from
$\mathrm{Id}-S_1S_2$. The other two come from $-i\sigma(S_1+S_2)$.
In formulas, if
\[
 T=h_{I_1}^\infty\otimes h_{J_0}^\infty
   +h_{I_0}^\infty\otimes h_{J_1}^\infty
\]
is the sum of the two antidiagonal checkerboards, then
\[
 4PF_0=F_0-F_1+i\sigma T,\qquad
 4PF_1=F_1-F_0-i\sigma T .
\]
This calculation works for $\sigma=1$ and $\sigma=-1$.

We can now sum over the four choices of unused digits. This gives
$P(w_2-w_1)=0$ on the whole plane. Since $w_2=W_v\one_Q$,
\[
 \boxed{\displaystyle
  P(W_v\one_Q)=P w_1
   =\tfrac12 P\bigl(\one_Q\one_{\{a_1=b_1\}}\bigr).}
\]
The factor $1/2$ is essential. After the first match, the probability
of matching the second bits is still only $1/2$.

For instance, the pairs of words $(01,00)$ and $(01,01)$ both give
$w_1=1/2$. Their final values are $0$ and $1$. The corresponding
changes are $-1/2$ and $+1/2$. These are two entries of the
\emph{same} checkerboard $F_0/2$. The cancellation under $P$ pairs
that entire checkerboard with $F_1/2$ in the opposite corner.

\newpage
\textbf{5. What changes when the words are longer?}
For $q=4$ there was only one comparison after the first. In a longer
word, whenever we get to a new comparison, the immediately preceding
comparison must already have succeeded for the prediction to change.
That is the only fact about the preceding bits that the sibling
calculation needs.

\textbf{Repeat the picture at every finer scale.}
Fix $1\le r\le d-1$. Write each matching prefix of length $r$ as
$\nu0$ or $\nu1$, where $|\nu|=r-1$. Inside $I_\nu\times J_\nu$
we have the same two checkerboards as before. The siblings have
equal lengths, so the signs in \eqref{intro:shift} apply unchanged
to the height-one Haar functions. Hence
\begin{equation}
 S_1S_2F_{\nu0}=(-1)(-1)F_{\nu1}=F_{\nu1},
 \qquad
 S_1S_2F_{\nu1}=(+1)(+1)F_{\nu0}=F_{\nu0}.
 \label{emb:pair}
\end{equation}
The two coefficients in \eqref{emb:haar} both equal $p2^r$.
Multiplication by $h$ changes each to the same number $h_Qp2^r$.
Thus
\begin{equation*}
 P\bigl(h(F_{\nu0}+F_{\nu1})\bigr)
   =h_Q P(F_{\nu0}+F_{\nu1})=0.
 \tag{11.20a}
 \label{emb:pair-cancellation}
\end{equation*}
Here $h$ is constant on the support of the entire pair, so we can
take the scalar $h_Q$ outside $P$. We never need to commute $P$ with
multiplication by $h$. This pairing exhausts every level $r\ge1$.

\textbf{A formula for the first comparison alone.}
Let $a_1,b_1$ be the first digits of the two comparison words at
$v$, and let $B_v$ denote the function on $Q_0$ equal to $+1$ if
$a_1=b_1$ and $-1$ otherwise, extended by zero off $Q_0$.
For every $q=2^d$ the conditional probability after one match is
$2^{-(d-1)}=2p$. Hence, on every prefix rectangle,
\[
 w_1=2p\,\one_Q\one_{\{a_1=b_1\}}
     =p\,\one_Q(1+B_v).
\]
Multiplication by $h_Q$ and summation over the prefix rectangles give
\[
 \boxed{\displaystyle
 P(W_v h)=2p\,P\bigl(h\one_{\{a_1=b_1\}}\bigr)
         =p\,P(h+hB_v).}
\]
The identity is exact for either equal-sign projection. All remaining
digits have been accounted for by the factor $2p$. For $q=4$ this
is the factor $1/2$ found in Step~4.

\textbf{The norm estimate.}
On each copy $I\times J$ we have $B_v=h_I^\infty\otimes h_J^\infty$.
The four children have the same area, with two positive and two
negative signs. In particular $|B_v|=1$ there and
$\int_{I\times J}B_v=0$. Since $h$ is constant on each such copy,
\begin{equation}
 \|h B_v\|_2=\|h\|_2,\qquad
 \langle h,h B_v\rangle=0 .
 \label{emb:orthogonal}
\end{equation}
By the boxed identity, contraction and \eqref{emb:orthogonal},
\begin{equation}
 \|P(W_v h)\|_2^2
 =p^2\|P(h+h B_v)\|_2^2
 \le p^2\bigl(\|h\|_2^2+\|h B_v\|_2^2\bigr)
 =2p^2\|h\|_2^2 .
 \label{emb:local}
\end{equation}
This proves \eqref{emb:strip} for both projections.

\newpage
\textbf{How much energy disappeared?}
In one copy $I\times J$, the $r$th change in \eqref{emb:haar}
has height $p2^r$ in absolute value on $2^r$ rectangles, each of
area $4^{-r}|I||J|$. Its squared norm is $p^2 2^r|I||J|$.
Different changes have different Haar depths. Summing over copies
with the weights $|h_Q|^2$ gives the following accounting, in units
of $p^2\|h\|_2^2$ for $h\ne0$,
\[
 \underbrace{1}_{\text{average}}
 +\underbrace{1}_{\text{first change}}
 +\underbrace{\sum_{r=1}^{d-1}2^r}_{\text{annihilated in pairs}}
 = 2+(q-2)=q .
\]
This recovers \eqref{emb:unprojected} because $qp^2=p$. At most two
of these $q$ units remain. Thus the squared norm drops by a factor
of at least $q/2$, and the norm by a factor of at least $\sqrt{q/2}$.

\medskip
\textbf{An exact check for every $q$.}
The first change on a prefix rectangle $Q$ is always $p\one_Q B_v$.
Its four checkerboards are the same ones we projected when $q=4$.
Only the scalar $p$ has changed. The calculation in Step~3 gives
\[
 P(\one_Q B_v)
  =\tfrac12(-i\sigma H_{00}+H_{01}+H_{10}+i\sigma H_{11}),
 \qquad |P(\one_Q B_v)|=\tfrac12\one_Q .
\]
Because these projected functions stay in their respective rectangles
$Q$ and $h$ has a single value $h_Q$ on each of them, we get
\[
 \|P(hB_v)\|_2^2
 =\sum_Q |h_Q|^2\|P(\one_Q B_v)\|_2^2
 =\tfrac14\sum_Q|h_Q|^2|Q|=\tfrac14\|h\|_2^2 .
\]

Why are $Ph$ and $P(hB_v)$ orthogonal even though $Ph$ may extend
beyond $Q_0$? Since $P$ commutes with $D_v$, the function $Ph$ lies in
the range of $D_v$. Each Haar tensor of $hB_v$ has depths
$(d_x(v)+1,d_y(v)+1)$, which $P$ preserves. Thus $D_vP(hB_v)=0$.
For each equal-sign projection, Pythagoras now gives
\[
 \boxed{\displaystyle
 \|P(W_vh)\|_2^2
   =p^2\left(\|Ph\|_2^2+\tfrac14\|h\|_2^2\right)
   \le \tfrac54 p^2\|h\|_2^2 .}
\]

For example, take $h=\one_Q$. In one variable conjugation interchanges
the two projections of a real indicator, so each gets half its squared
norm. Tensoring gives $\|P\one_Q\|_2^2=|Q|/4$. Each equal-sign
projection of $W_v\one_Q$ therefore has squared norm $p^2|Q|/2$.
The two mixed-sign projections split the remaining energy equally
by conjugation. The table gives each squared norm divided by $|Q|$.
The last row corresponds to Figure~\ref{fig:emb-copies}.
\begin{center}
\renewcommand{\arraystretch}{1.2}
\begin{tabular}{@{}lccccc@{}}
\toprule
 & $P^S_{++}$ & $P^S_{--}$ & $P^S_{+-}$ & $P^S_{-+}$ & Total\\
\midrule
$p=1/q$ & $p^2/2$ & $p^2/2$ & $(p-p^2)/2$ & $(p-p^2)/2$ & $p$\\
$q=4$ & $1/32$ & $1/32$ & $3/32$ & $3/32$ & $1/4$\\
\bottomrule
\end{tabular}
\end{center}
Each equal-sign projection retains a fraction $1/(2q)$ of the strip
energy in this example. Each mixed-sign projection retains a fraction
$(1-1/q)/2$. For the whole-tree bound we keep $C=\sqrt2$
from \eqref{emb:local}, which already suffices for
Proposition~\ref{sib:prop}.

\newpage

\textbf{What exactly does the unused digit do?}

The equality test skips the first digit in each coordinate.
The shift uses it to locate a sibling at the first comparison.
For example, in the rectangle $R_0$ of Section~\ref{tree:start} the
blocks at $k_0$ are
\[
 \begin{array}{c|ccc}
 &\text{unused}&\text{first bit}&\text{second bit}\\ \hline
 x&1&1&0\\
 y&0&1&0
 \end{array}
\]
The first checkerboard in this copy is $H_{10}$. Its partner is
$H_{01}$, and the exchange contributes $(+1)(-1)=-1$.
At the next step the positions are $11$, so the checkerboard is
$F_1$ inside this copy. Its partner is $F_0$, and the exchange
contributes $(+1)(+1)=+1$. The digits $0,0$ in the last column tell
us the \emph{value} of the last checkerboard at our point. Its sibling
position was already determined by the preceding column.

\subsection{Why we pass to the adjoint}

Consider the linear map $\mathcal T f=(m_k L_k P f)_{k\in\mathcal L}$. In its
target space the inner product is the sum of the inner products of the
entries. Each of $P,L_k$ and multiplication by the real function $m_k$
is self-adjoint. Moving the three operators across the inner product in
reverse order gives
\begin{equation}
 \sum_{k\in\mathcal L}\langle m_k L_k P f,h_k\rangle
 =\left\langle f,\sum_{k\in\mathcal L}P L_k(m_k h_k)\right\rangle .
\end{equation}
The sum on the right is the adjoint $\mathcal T^*(h_k)_{k\in\mathcal L}$.
The norms of a map and its adjoint agree because either norm is the
supremum of the absolute value of this pairing over unit inputs on both
sides.

We may replace $h_k$ by $m_k h_k$. Doing so leaves the adjoint unchanged
since $m_k^2=m_k$, and can only decrease $\sum_k\|h_k\|_2^2$. We can
therefore start with arbitrary functions $h_k$ supported on $A_k$. Put
\begin{equation}
 F_k=P L_k h_k,\qquad g_k=\|h_k\|_2 .
\end{equation}
It suffices to prove
\begin{equation}
 \left\|\sum_{k\in\mathcal L} F_k\right\|_2^2\le K\sum_{k\in\mathcal L}g_k^2 .
 \label{emb:adj}
\end{equation}
The benefit is that we now know exactly where each $h_k$ is supported.
Its values there can depend on every digit, including digits after $k$.

\subsection{Estimates along one surviving path}

Write $\operatorname{lev}(u)$ for the level of $u$, counting the root as
level one. If $u$ is a proper ancestor of $k$, let $v$ be the next vertex
after $u$ on $[k]$, and put
\begin{equation}
 t=n-\operatorname{lev}(u),\qquad
 m_{<u}=\mathbf 1_{Q_0}\prod_{w\text{ a strict ancestor of }u}W_w .
\end{equation}
There are $t$ tests from $v$ through $k$, counting both endpoints
once. If $v=k$, there is just one such test. If $u$ is the root, the
empty product gives $m_{<u}=\mathbf 1_{Q_0}$.

\begin{lemma}[Averages of a function supported on a surviving path]
\label{emb:path}
For each $k$ there are nonnegative numbers $e_{ku}$, one for each
proper ancestor $u$ of $k$, such that
\begin{align}
 \|D_v^x h_k\|_2,\ \|D_v^y h_k\|_2
 &\le p^{t/2}g_k, \label{emb:one}\\
 \sum_{u\in[k]\setminus\{k\}} e_{ku}^2
 &\le g_k^2, \label{emb:budget}\\
 \|P D_v h_k\|_2
 &\le p^{t/2}\bigl(e_{ku}+C\sqrt p\,g_k\bigr).
 \label{emb:both}
\end{align}
\end{lemma}

\begin{proof}
\emph{Step 1. Average in just one coordinate.}
Fix $y$ and an $x$-prefix ending immediately before the block at $v$.
All the $y$-blocks are fixed. The $t$ future $x$-blocks on this path
are disjoint and free. For each one the fraction of passing values is
$p$ because exactly one of the $q$ words matches the fixed $y$-word.
Earlier tests may
already have failed. In any case $D_v^x m_k\le p^t$.

Use $h_k=m_k h_k$ and apply Cauchy--Schwarz on the interval of averaging,
with measure divided by its length. Since $m_k^2=m_k$, this gives
\begin{equation}
 |D_v^x h_k|^2
 =|D_v^x(m_k h_k)|^2
 \le (D_v^x m_k)D_v^x(|h_k|^2)
 \le p^t D_v^x(|h_k|^2).
\end{equation}
Integrating over the plane preserves the integral of the average.
Taking square roots gives the first bound in \eqref{emb:one}. Fixing
$x$ and averaging the free $y$-blocks gives the other bound. Applying a
second averaging operator can only decrease the norm. In particular,
for \emph{every} $b$ supported on $A_k$ we have
\begin{equation}
 \|D_v b\|_2\le p^{t/2}\|b\|_2 .
 \label{emb:any}
\end{equation}

\emph{Step 2. Average only over points where the path survives.}
For $w\in[k]$ define
\begin{equation}
 H_w=
 \begin{cases}
 (D_w h_k)/(D_w m_k),&D_w m_k>0,\\
 0,&D_w m_k=0 .
 \end{cases}
\end{equation}
The dependence on our fixed leaf $k$ is understood. On an atom $Q$ of
$D_w$ meeting $A_k$ in positive measure, this ratio is
\begin{equation}
 \frac{|Q|^{-1}\int_Q h_k}{|Q|^{-1}|Q\cap A_k|}
 =\frac{1}{|Q\cap A_k|}\int_{Q\cap A_k}h_k .
\end{equation}
Thus $D_w h_k$ uses the whole area of $Q$ in the denominator, whereas
$H_w$ uses only the area of its surviving portion. We extend this latter
average constantly to all of $Q$.

On $A_k$ the function $H_w$ is the orthogonal projection of $h_k$ onto
functions constant on the pieces $Q\cap A_k$. Indeed the integral of
$h_k-H_w$ on each piece is zero. This is the conditional expectation
for the measure restricted to $A_k$. As $w$ advances along $[k]$, both
prefixes grow and the partitions refine. For successive vertices $u,v$,
the difference $H_v-H_u$ has integral zero on every earlier piece
$Q\cap A_k$ of $D_u$. It is therefore orthogonal on $A_k$ to $H_u$
and to all preceding differences.

List the path as $w_1,\ldots,w_n=k$. Define
\begin{equation}
 e_{ku}=\|\mathbf 1_{A_k}(H_v-H_u)\|_2 .
\end{equation}
By the Pythagorean identity applied on $A_k$ to the telescoping sum
for $H_{w_n}$, we have
\begin{equation}
 \|\mathbf 1_{A_k} H_{w_1}\|_2^2
 +\sum_{a=1}^{n-1} e_{k w_a}^2
 =\|\mathbf 1_{A_k} H_{w_n}\|_2^2
 \le \|h_k\|_2^2 .
\end{equation}
This proves \eqref{emb:budget}. The last inequality uses the contraction
property of the final conditional expectation, so it remains valid if
$h_k$ varies within the pieces of the final partition.

\emph{Step 3. Isolate the test at $u$.}
At the prefixes before $v$ the test $W_u$ has already been read. Each of
the $t$ remaining tests uses fresh blocks in both coordinates. At the
prefixes before $u$ we still have to read $W_u$ as well. It follows that
\begin{equation}
 D_v m_k=p^t m_{<u} W_u,\qquad D_u m_k=p^{t+1}m_{<u}.
 \label{emb:fractions}
\end{equation}
The identity $D_v h_k=(D_v m_k)H_v$ holds even on atoms with no
survivors, where both sides are zero. Add and subtract $H_u$ in $H_v$.
Since both $H_v$ and $H_u$ are constant on each atom of $D_v$, we obtain
\begin{align}
 D_v h_k
 &=(D_v m_k)(H_v-H_u)+(D_v m_k)H_u\\
 &=D_v\bigl(m_k(H_v-H_u)\bigr)+p^t W_u m_{<u}H_u .
 \label{emb:split-path}
\end{align}
Apply $P$ to the first term. The function inside $D_v$ is supported on
$A_k$ and has norm $e_{ku}$. By \eqref{emb:any},
\begin{equation}
 \|P D_v\bigl(m_k(H_v-H_u)\bigr)\|_2\le p^{t/2}e_{ku}.
\end{equation}

For the second term, $m_{<u}H_u$ depends only on the prefixes before $u$.
We can therefore use \eqref{emb:strip} at $u$. To estimate the size of
this prefix function, use $m_{<u}^2=m_{<u}$ and \eqref{emb:fractions}.
Since $|H_u|^2$ is constant on each atom of $D_u$, we have
\begin{equation}
 p^{t+1}\|m_{<u}H_u\|_2^2
 =\int_{\mathbb R^2}(D_u m_k)|H_u|^2
 =\int_{A_k}|H_u|^2
 \le g_k^2 .
\end{equation}
It follows that
\begin{equation}
 p^t\|P(W_u m_{<u}H_u)\|_2
 \le p^t Cp\,p^{-(t+1)/2}g_k
 =p^{t/2}C\sqrt p\,g_k .
\end{equation}
Adding the two bounds in \eqref{emb:split-path} proves \eqref{emb:both}.
\end{proof}

\textbf{Where the factor $\sqrt p$ is saved.}
Write $h=m_{<u}H_u$ for this one calculation. On the atom before $u$
the value of $h$ is fixed, while the test $W_u$ has yet to be read.
Compare the estimates for the second term of \eqref{emb:split-path},
using $\|h\|_2\le p^{-(t+1)/2}g_k$ in both lines,
\[
 \begin{aligned}
 \text{By \eqref{emb:unprojected} alone}\qquad
 p^t\|W_u h\|_2
    &=p^t\sqrt p\,\|h\|_2
       \le p^{t/2}g_k,\\
 \text{By \eqref{emb:strip}}\qquad
 p^t\|P(W_u h)\|_2
    &\le p^t Cp\,\|h\|_2
       \le p^{t/2}C\sqrt p\,g_k .
 \end{aligned}
\]
The first term of \eqref{emb:split-path} involves $H_v-H_u$,
which may already depend on the comparison at $u$. There we used
orthogonality on $A_k$ instead. This is why we separated the
two terms before using the strip estimate.

As a check, take $h_k=m_k$. On $A_k$ all the restricted averages $H_w$
then equal one. Every $e_{ku}$ vanishes. At the same time,
$g_k=p^{n/2}$, so the two-coordinate bound reduces to
\begin{equation}
 \|P D_v m_k\|_2
 =p^t\|P(W_u m_{<u})\|_2
 \le Cp^{t+1}p^{(\operatorname{lev}(u)-1)/2}
 =C p^{(n+t+1)/2}.
\end{equation}
Here $\|m_{<u}\|_2^2=p^{\operatorname{lev}(u)-1}$ counts the tests
strictly before $u$. This example shows the gain supplied by the
single-strip estimate alone.

For general $h_k$, the two terms in \eqref{emb:both} will be summed in different ways.
The total of the squared differences $e_{ku}^2$ along a path is at most
$g_k^2$. The other term contains $g_k$ once for each proper ancestor,
but its square includes the small factor $p$.

\subsection{Grouping pairs by their last common vertex}

We now prove the global estimate \eqref{emb:K}. Write $k<l$ when $k$ comes
before $l$ in the H-list. Since $P$ and $L_k$ are contractions, expansion
of the square in \eqref{emb:adj} gives
\begin{equation}
 \left\|\sum_k F_k\right\|_2^2
 =\sum_k\|F_k\|_2^2+2\operatorname{Re}\sum_{k<l}\langle F_k,F_l\rangle
 \le\sum_k g_k^2+2\sum_{k<l}|\langle F_k,F_l\rangle|.
 \label{emb:expand}
\end{equation}
For a pair $k<l$, let $u=k\wedge l$ be its last common vertex. We first
sum over pairs with $u$ fixed. Write $k\succ u$ if $k$ is a leaf
strictly below $u$. Label the $q$ child subtrees of $u$ by
$1,\ldots,q$ in H-list order, and write $k\in i$ if $k$ lies in the
subtree of child $i$, including child $i$ itself when it is a leaf.
Thus $k\in i$ refines $k\succ u$: every leaf strictly below $u$
lies in exactly one child subtree, and
\[
 \{k:k\succ u\}=\mathop{\dot\bigcup}_{i=1}^q\{k:k\in i\}.
\]
For child $i$ abbreviate the projections before its blocks by
$D_i^x,D_i^y,D_i=D_i^xD_i^y$.

Set
\begin{equation}
 t=n-\operatorname{lev}(u),\qquad
 E_u=\sum_{k\succ u}g_k^2 .
\end{equation}
Here $E_u$ denotes a number attached to the vertex $u$, distinct from
the averaging operator $E_j$ indexed by a depth. There are $q^t$ leaves
below $u$ and $q^{t-1}$ in each child subtree. We will repeatedly use
\begin{equation}
 q^t p^t=1,\qquad
 \sum_{u\text{ nonterminal}} E_u=(n-1)\sum_{k\in\mathcal L}g_k^2 .
 \label{emb:counts}
\end{equation}
The first equality follows from $qp=1$. For the second, each fixed leaf
contributes its $g_k^2$ once at each of its $n-1$ proper ancestors.

\subsection{The common range of the two cutoffs}

Suppose $k\in i$, $l\in j$ and $i<j$. In the H-list the entire subtree of
$i$ is completed before child $i+1$ begins. In the V-list the subtree
of $j$ is completed before child $j-1$ begins. Since later depths give
larger projection ranges, the two chains of inclusions are
\begin{align}
 D_i^x&\le L_k^x\le D_{i+1}^x\le D_j^x\le L_l^x,
 \label{emb:xorder}\\
 D_j^y&\le L_l^y\le D_{j-1}^y\le D_i^y\le L_k^y.
 \label{emb:yorder}
\end{align}
A cutoff is the depth up to which an average retains information.
The sibling shift $S$ exchanges Haar functions only with siblings at the
same depth. It therefore commutes with every one-variable dyadic cutoff
$E_a$. Since $P$ is a polynomial in the two coordinate shifts $S_1,S_2$,
it commutes with $L_k^x,L_k^y$, and hence with $L_k=L_k^xL_k^y$.
Consequently
\[
 L_kF_k=L_kPL_kh_k=PL_k^2h_k=F_k,
 \qquad L_lF_l=F_l.
\]
Now use the two chains of nested projections in two separate steps.
First,
\begin{equation*}
 L_kL_l
 =L_k^xL_k^yL_l^xL_l^y
 =L_k^xL_l^y .
\end{equation*}
Second, because $L_kF_k=F_k$, $L_lF_l=F_l$, and the projections are
self-adjoint,
\begin{equation}
 \langle F_k,F_l\rangle
 =\langle F_k,L_kL_lF_l\rangle
 =\langle L_kL_lF_k,L_kL_lF_l\rangle
 =\langle L_k^xL_l^yF_k,L_k^xL_l^yF_l\rangle .
 \label{emb:common-inner-product}
\end{equation}
Thus $k$ supplies the smaller cutoff in $x$ and $l$ supplies it in $y$.
The identities above are used immediately below: they restrict the inner
product to the common range $L_k^xL_l^y$, on which the three projections
$R_0,R_x,R_y$ give the orthogonal decomposition
\eqref{emb:three}.

\begin{figure}[htbp]
\centering
\begin{tikzpicture}[x=1cm,y=1cm,font=\small]
 \fill[blue!7] (0,0) rectangle (3.6,1.35);
 \fill[blue!17] (0,1.35) rectangle (3.6,2.7);
 \fill[blue!28] (3.6,0) rectangle (6.7,2.7);
 \draw[gray,dashed] (0,2.7) -- (0,3.75) -- (6.7,3.75) -- (6.7,2.7);
 \draw[gray,dashed] (6.7,2.7) -- (9.1,2.7) -- (9.1,0) -- (6.7,0);
 \draw[thick] (0,0) rectangle (6.7,2.7);
 \draw (0,1.35) -- (3.6,1.35) (3.6,0) -- (3.6,2.7);
 \node at (1.8,.675) {$R_0$};
 \node at (1.8,2.025) {$R_y$};
 \node at (5.15,1.35) {$R_x$};
 \node at (3.35,3.22) {$F_k$ only};
 \node at (7.9,1.35) {$F_l$ only};
 \node[left] at (0,1.35) {$D_j^y$};
 \node[left] at (0,2.7) {$L_l^y$};
 \node[left] at (0,3.75) {$L_k^y$};
 \node[below] at (3.6,0) {$D_i^x$};
 \node[below] at (6.7,0) {$L_k^x$};
 \node[below] at (9.1,0) {$L_l^x$};
\end{tikzpicture}
\caption{Haar depths increase to the right in $x$ and upwards in $y$.
The shaded rectangle is the common range $L_k^xL_l^y$. The dashed parts
belong to just one cutoff. Each point represents a pair of Haar depths.}
\label{emb:fig}
\end{figure}
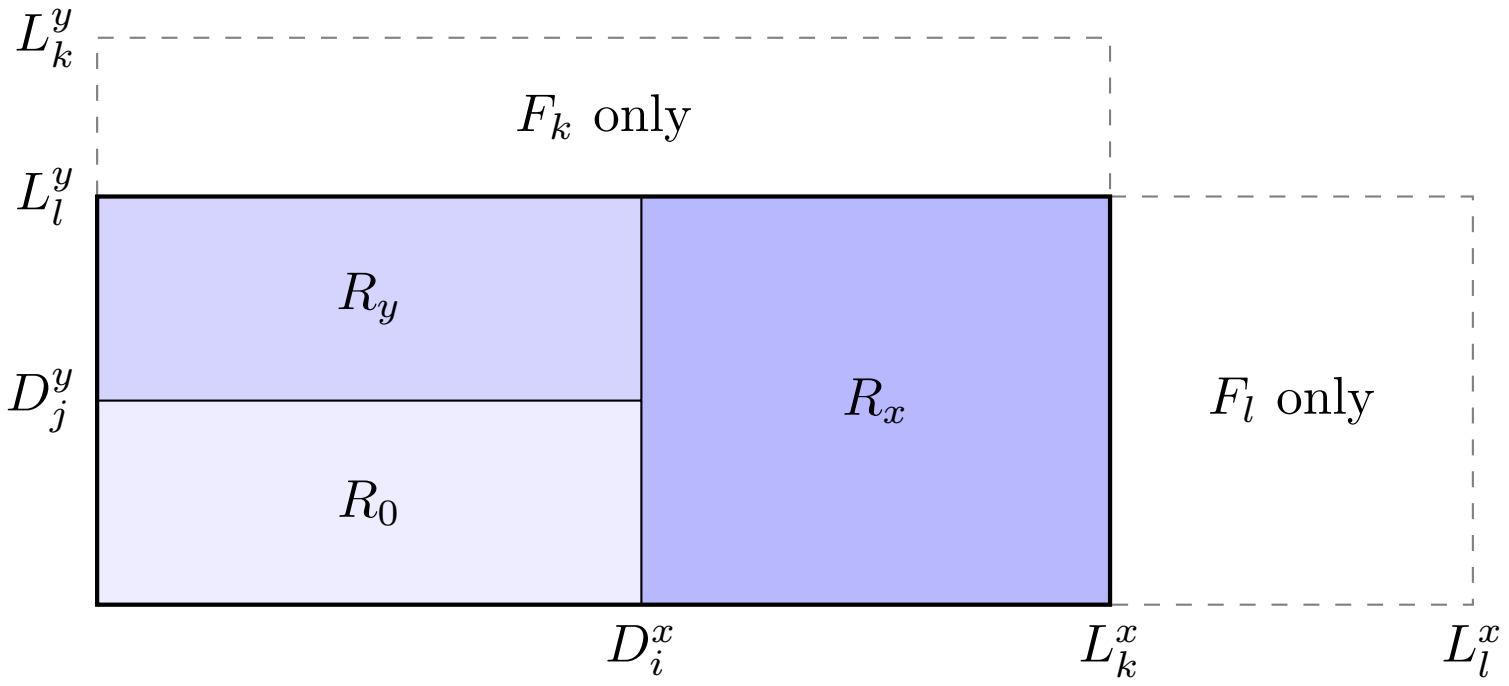

Split the identity into three projections, depending on the pair $i,j$,
by setting
\begin{equation}
 R_0=D_i^x D_j^y,\qquad
 R_x=\mathrm{Id}-D_i^x,\qquad
 R_y=D_i^x(\mathrm{Id}-D_j^y).
 \label{emb:regions}
\end{equation}
Their sum is $\mathrm{Id}$. The product of any two is zero since one
of the factors is a projection times its complement. They commute with
the common cutoff. Figure~\ref{emb:fig} shows their restrictions to the
common range.

Expanding both factors with \eqref{emb:regions}, orthogonality removes
every term with two different projections. Hence
\begin{equation}
 \langle F_k,F_l\rangle
 =\langle R_0 F_k,R_0 F_l\rangle
 +\langle R_x F_k,R_x F_l\rangle
 +\langle R_y F_k,R_y F_l\rangle .
 \label{emb:three}
\end{equation}

\subsection{Reading the diagram for two concrete leaves}

Return to $n=2$ and $q=4$. Take $k$ to be the first leaf in the H-list
and $l$ to be the third. Their last common vertex is the root. Under
our temporary numbering $i=1$ and $j=3$. The $x$-blocks start after
$3$ and $9$ digits, respectively. The $y$-blocks occur in reverse order,
so they start after $12$ and $6$ digits. Each block uses three digits.
Therefore
\begin{align}
 L_k&=E_6^x E_{15}^y,\qquad &L_l&=E_{12}^x E_9^y,\\
 D_i&=E_3^x E_{12}^y, &D_j&=E_9^x E_6^y .
\end{align}
A tensor Haar function with depth pair $(a,b)$ belongs to the range of
$E_c^x E_d^y$ precisely when $a<c$ and $b<d$, by
\eqref{emb:haar-levels}. Hence the common range consists of the levels
$a<6$, $b<9$. Within that range, the three regions in the figure are
\begin{align}
 R_0&:\quad a<3,\quad b<6,\\
 R_x&:\quad 3\le a<6,\quad b<9,\\
 R_y&:\quad a<3,\quad 6\le b<9.
\end{align}
For example, a Haar function of depths $(4,7)$ lies in $R_x$. Although
its second depth also exceeds the cutoff $6$, the definition of $R_y$
requires $a<3$. This is how \eqref{emb:regions} avoids counting the
upper right corner of the common range twice.

\subsection{The part below both child cutoffs}

By \eqref{emb:xorder} and \eqref{emb:yorder}, $R_0\le D_i$ and
$R_0\le D_j$. In particular $R_0D_i=R_0$. Moreover $D_i$, $L_k$, and
$P$ commute: the dyadic cutoffs commute with one another, and the
preceding paragraph explained why they commute with $P$. Hence the
insertion of $D_i$ on the $k$ side is the chain
\begin{equation}
 \begin{aligned}
 R_0F_k
 &=R_0PL_kh_k
  =R_0D_iPL_kh_k
  =R_0L_kPD_ih_k,\\
 \|R_0F_k\|_2
 &\le \|PD_ih_k\|_2
 \le p^{t/2}(e_{ku}+C\sqrt p\,g_k).
 \end{aligned}
\end{equation}
where we used \eqref{emb:both} with the child $i$ as $v$. The analogous
bound for $l$ has $e_{lu}$ and $g_l$. For this fixed $u$, abbreviate
$e_{ku}+C\sqrt p\,g_k$ by $a_{ku}'$. All these numbers are nonnegative.
After including the factor two in \eqref{emb:expand}, we obtain
\begin{align}
 2\sum_{\substack{k<l\\k\wedge l=u}}
     |\langle R_0 F_k,R_0 F_l\rangle|
 &\le 2p^t\sum_{\substack{k<l\\k\wedge l=u}}a_{ku}'a_{lu}'\\
 &\le p^t\left(\sum_{k\succ u}a_{ku}'\right)^2
 \le p^t q^t\sum_{k\succ u}(a_{ku}')^2
 =\sum_{k\succ u}(a_{ku}')^2 .
\end{align}
Sum this estimate over all nonterminal vertices $u$. We get
\begin{align}
 \left(\sum_u\sum_{k\succ u}(a_{ku}')^2\right)^{1/2}
 &\le\left(\sum_k\sum_{u\in[k]\setminus\{k\}}e_{ku}^2\right)^{1/2}
     + C\sqrt p\left(\sum_u E_u\right)^{1/2}\\
 &\le\bigl(1+C\sqrt{p(n-1)}\bigr)
       \left(\sum_k g_k^2\right)^{1/2},
\end{align}
by \eqref{emb:budget} and \eqref{emb:counts}. Squaring shows that the
entire $R_0$ contribution is bounded by
\begin{equation}
 \bigl(1+C\sqrt{p(n-1)}\bigr)^2\sum_k g_k^2.
 \label{emb:low}
\end{equation}

Here is the effect of the strip cancellation on the whole tree.
The $q^t$ leaves below $u$ have already canceled the factor $p^t$.
For a fixed leaf $k$, the term involving $g_k$ recurs at each of
its $n-1$ proper ancestors. By \eqref{emb:unprojected} alone we would
pay $(n-1)g_k^2$ for those terms. With \eqref{emb:strip} their cost is
\[
 \sum_{u\in[k]\setminus\{k\}}(C\sqrt p\,g_k)^2
       =\frac{2(n-1)}q\,g_k^2 .
\]
The differences $e_{ku}$ cost at most $g_k^2$ in total by
\eqref{emb:budget}. The triangle inequality above combines the two
estimates before squaring.

\subsection{The horizontal bands}

For the two remaining parts in \eqref{emb:three}, namely the $R_x$- and
$R_y$-terms, we use the sizes of the child subtrees. Keep $u$ fixed and,
with the notation introduced before \eqref{emb:counts}, write
$b_i'=\sum_{k\in i}g_k$. By
Cauchy--Schwarz within a subtree and then by summation,
\begin{equation}
 (b_i')^2\le q^{t-1}\sum_{k\in i}g_k^2,\qquad
 \sum_{i=1}^q(b_i')^2\le q^{t-1}E_u .
 \label{emb:child}
\end{equation}
Applied to all the leaves below $u$, the same inequality gives
\begin{equation}
 \sum_{k\succ u}g_k\le\sqrt{q^t E_u}.
 \label{emb:all}
\end{equation}

Define the band of $x$-levels between consecutive child cutoffs by
\begin{equation}
 X_i=D_{i+1}^x-D_i^x,\qquad 1\le i<q .
\end{equation}
Here $X_i$ denotes a projection onto Haar levels, distinct from the
earlier binary word $X_v(x)$. Each $X_i$ is a projection since the
cutoffs are nested. Their ranges are mutually orthogonal since they
select disjoint sets of levels.

Take $k\in i$, $l\in j$, $i<j$. We already know
$L_k^xF_k=F_k$. Since \eqref{emb:xorder} gives
$L_k^x\le D_{i+1}^x$, nested projections satisfy
$D_{i+1}^xL_k^x=L_k^x$, and therefore
\[
 D_{i+1}^xF_k=D_{i+1}^xL_k^xF_k=L_k^xF_k=F_k.
\]
Consequently
$R_xF_k=(\mathrm{Id}-D_i^x)F_k=(D_{i+1}^x-D_i^x)F_k=X_iF_k$.
Similarly $L_l^yF_l=F_l$ and \eqref{emb:yorder} gives
$L_l^y\le D_i^y$, so
$D_i^yF_l=D_i^yL_l^yF_l=L_l^yF_l=F_l$.
It is the \emph{second} function $F_l$ which is fixed by $D_i^y$.
This allows us to insert $D_i^y$ on the first function by
self-adjointness. In detail,
\begin{align}
 \langle R_x F_k,R_x F_l\rangle
 &=\langle X_i F_k,F_l\rangle
 =\langle X_i F_k,D_i^y F_l\rangle\\
 &=\langle X_i D_i^y F_k,F_l\rangle
 =\langle X_i D_i^y F_k,X_i F_l\rangle .
 \label{emb:xpair}
\end{align}
The last equality uses $X_i^2=X_i$. Now \eqref{emb:one} gives
\begin{equation}
 \|X_i D_i^y F_k\|_2=\|X_i P L_k D_i^y h_k\|_2
 \le\|D_i^y h_k\|_2\le p^{t/2}g_k .
\end{equation}
For the other factor keep $l\in j$ fixed. The bands with $i<j$ sum
to $D_j^x-D_1^x$, so orthogonality and \eqref{emb:one} give
\begin{equation}
 \sum_{i<j}\|X_i F_l\|_2^2
 =\|(D_j^x-D_1^x)F_l\|_2^2
 \le\|D_j^x F_l\|_2^2
 \le\|D_j^x h_l\|_2^2\le p^t g_l^2 .
 \label{emb:xsquare}
\end{equation}

Let $j(l)$ be the child whose subtree contains $l$. In
\eqref{emb:xpair}, sum first over $k\in i$ to obtain $b_i'$.
Apply Cauchy--Schwarz in $i$ before summing over $l$. This gives
\begin{align}
 \sum_{\substack{k<l\\k\wedge l=u}}
 |\langle R_x F_k,R_x F_l\rangle|
 &\le p^{t/2}\sum_{l\succ u}\sum_{i<j(l)} b_i'\|X_i F_l\|_2\\
 &\le p^{t/2}\sum_{l\succ u}
 \left(\sum_i(b_i')^2\right)^{1/2}
 \left(\sum_{i<j(l)}\|X_i F_l\|_2^2\right)^{1/2}\\
 &\le p^t\sqrt{q^{t-1}E_u}\sum_{l\succ u}g_l\\
 &\le p^t\sqrt{q^{t-1}E_u}\sqrt{q^t E_u}
 =\frac{E_u}{\sqrt q}.
 \label{emb:xbound}
\end{align}
Here we used \eqref{emb:child}, \eqref{emb:xsquare} and
\eqref{emb:all}, in that order. The factor $1/\sqrt q$ comes from
using $q^{t-1}$ leaves in one Cauchy--Schwarz estimate and $q^t$ in the
other.

\subsection{The vertical bands}

The V-list runs through the children in reverse order. The appropriate
successive differences are now
\begin{equation}
 Y_j=D_{j-1}^y-D_j^y,\qquad 1<j\le q .
\end{equation}
Again these are mutually orthogonal projections. This time
$D_{j-1}^y F_l=F_l$, so $R_y F_l=D_i^x Y_j F_l$. Unlike $R_x$,
the projection $R_y$ has an additional low cutoff $D_i^x$. We keep
this factor in the calculation. Using $R_y^2=R_y$ and $Y_j^2=Y_j$ gives
\begin{equation}
 \langle R_y F_k,R_y F_l\rangle
 =\langle F_k,D_i^x Y_j F_l\rangle
 =\langle Y_j F_k,D_i^x Y_j F_l\rangle .
\end{equation}
Since $D_i^x\le D_j^x$, we can bound the second factor by
\begin{equation}
 \|D_i^x Y_j F_l\|_2
 \le\|D_j^x F_l\|_2\le\|D_j^x h_l\|_2\le p^{t/2}g_l.
\end{equation}
For fixed $k\in i$ the bands with $j>i$ telescope to $D_i^y-D_q^y$.
Consequently
\begin{equation}
 \sum_{j>i}\|Y_j F_k\|_2^2
 =\|(D_i^y-D_q^y)F_k\|_2^2
 \le\|D_i^y F_k\|_2^2
 \le\|D_i^y h_k\|_2^2\le p^t g_k^2 .
\end{equation}
Write $i(k)$ for the child containing $k$. Sum first over $l\in j$,
then apply Cauchy--Schwarz in $j$. We obtain
\begin{align}
 \sum_{\substack{k<l\\k\wedge l=u}}
 |\langle R_y F_k,R_y F_l\rangle|
 &\le p^{t/2}\sum_{k\succ u}\sum_{j>i(k)}\|Y_j F_k\|_2 b_j'\\
 &\le p^{t/2}\sum_{k\succ u}
   \left(\sum_{j>i(k)}\|Y_j F_k\|_2^2\right)^{1/2}
   \left(\sum_j(b_j')^2\right)^{1/2}\\
 &\le p^t\sum_{k\succ u}g_k\sqrt{q^{t-1}E_u}\\
 &\le p^t\sqrt{q^t E_u}\sqrt{q^{t-1}E_u}
 =\frac{E_u}{\sqrt q}.
 \label{emb:ybound}
\end{align}

\subsection{Adding the three contributions}

Each of \eqref{emb:xbound} and \eqref{emb:ybound} counts only the order
$k<l$. Including the factor two from \eqref{emb:expand} and summing
over $u$, the two bands together cost at most
\begin{equation}
 2\sum_u\left(\frac{E_u}{\sqrt q}+\frac{E_u}{\sqrt q}\right)
 =\frac{4(n-1)}{\sqrt q}\sum_k g_k^2 .
\end{equation}
The $R_0$ estimate \eqref{emb:low} already counts both orders. Adding
it and the diagonal term $\sum_k g_k^2$ proves \eqref{emb:adj} with the
constant $K$ in \eqref{emb:K}.

Finally $q\ge n^2$ and $(n-2)^2\ge0$ imply
\begin{equation}
 (n-1)p\le\frac{n-1}{n^2}\le\frac14,\qquad
 \frac{n-1}{\sqrt q}\le\frac{n-1}{n}<1 .
\end{equation}
Since $C=\sqrt2$, we conclude that
\begin{equation}
 K<1+\left(1+\frac{1}{\sqrt2}\right)^2+4
 =\frac{13}{2}+\sqrt2<8 .
\end{equation}
This completes the proof of Proposition~\ref{emb:prop}. Compare
\eqref{emb:rawratio} with \eqref{emb:K}. The unprojected sum divided
by the squared input norm grows like $n/2$ already on $\one_U$.
For either $P^S_{++}$ or $P^S_{--}$ the projected ratio is less than
eight for \emph{every} nonzero input. Only the part below both child
cutoffs required the cancellation of the diagonal pairs.

\begin{remark*}
\textit{Mixed signs.}
Write $\mathcal A f=(m_kL_kf)_k$ with the norm of \eqref{emb:raw}.
Conjugation interchanges the two mixed-sign spaces and commutes with
$\mathcal A$, so $M=\|\mathcal A P^S_{+-}\|=\|\mathcal A P^S_{-+}\|$.
Decomposing $f$ into its four orthogonal sign components and applying
Cauchy--Schwarz gives $\|\mathcal A f\|^2\le(2K+2M^2)\|f\|_2^2$.
Taking $f=\one_U$ in \eqref{emb:rawratio} yields
$M^2\ge 1/(2r_n)-K\to\infty$.  Thus neither mixed-sign projection
admits a uniform bound.  This explains the sign selection in
Lemma~\ref{sib:lemma}.
\end{remark*}

\section{The operator norm of the sibling commutator}
\label{sib:section}

We now estimate the commutator for the real symbol $b_a$ of
\eqref{eq:ba-definition}. The upper bound uses Proposition~\ref{emb:prop}
for exactly two of the four pairs of signs.

\subsection{How the two commutators select a pair of signs}

Take $T$ to be the sibling shift $S$ or the Hilbert transform $H$ on the
line. In the latter case the Fourier multiplier is $-i\operatorname{sgn}\xi$.
We use the complex inner product linear in its first variable,
\begin{equation}
 \langle f,h\rangle=\int_{\mathbb R^2} f\,\overline h.
 \label{sib:inner}
\end{equation}
Both operators commute with complex conjugation. For $S$ this follows
from its action on the real Haar basis. For $H$ it follows since the
multiplier at $-\xi$ is the conjugate of the multiplier at $\xi$.

Recall that $T^*=-T$ and $T^2=-\mathrm{Id}$. For a sign $\sigma\in\{-1,1\}$,
the one-variable operator $(\mathrm{Id}-i\sigma T)/2$ is self-adjoint, its
square equals itself, and applying $T$ to its output multiplies the output
by $i\sigma$. The two such projections sum to the identity. Applying this in
each variable gives the four joint projections
\begin{equation}
 P^T_{\sigma\tau}
 =\tfrac14(\mathrm{Id}-i\sigma T_1)(\mathrm{Id}-i\tau T_2),
 \qquad \sigma,\tau\in\{-1,1\}.
 \label{sib:joint}
\end{equation}
We use the following terminology:
\begin{equation*}
 f\text{ has signs }(\sigma,\tau)
 \quad\Longleftrightarrow\quad
 T_1f=i\sigma f,\qquad T_2f=i\tau f.
 \tag{12.2a}
 \label{sib:signs}
\end{equation*}
The two formulations that will be used below are equivalent:
\begin{equation*}
 f=P^T_{\alpha\beta}f
 \quad\Longleftrightarrow\quad
 f\text{ has signs }(\alpha,\beta).
 \tag{12.2b}
 \label{sib:range-signs}
\end{equation*}
Indeed, if $f$ has signs $(\alpha,\beta)$, then each factor in
\eqref{sib:joint} fixes $f$, so $P^T_{\alpha\beta}f=f$. Conversely, if
$f=P^T_{\alpha\beta}f$, then
\[
 T_1f=T_1P^T_{\alpha\beta}f=i\alpha P^T_{\alpha\beta}f=i\alpha f,
 \qquad
 T_2f=i\beta f.
\]
Thus saying that $f$ has signs $(\alpha,\beta)$ means that $f$ belongs to
the range of $P^T_{\alpha\beta}$. For an arbitrary $f$, the projected
function $P^T_{\alpha\beta}f$ has these signs, but it need not equal $f$.
The four projections give the orthogonal decomposition
\[
 f=\sum_{\alpha,\beta\in\{-1,1\}}P^T_{\alpha\beta}f.
\]
For example, $++$ means that both eigenvalues are $i$. For $H$ this
corresponds to two \emph{negative} frequencies.

For a bounded symbol $b$, the block from $(\alpha,\beta)$ to
$(\sigma,\tau)$ means that we first replace the input $f$ by its component
$P^T_{\alpha\beta}f$, which has signs $(\alpha,\beta)$, and then project
the output onto signs $(\sigma,\tau)$. Expand the commutators, using
$[A,B]=AB-BA$,
\begin{equation}
 C_b^T=M_bT_1T_2-T_1M_bT_2-T_2M_bT_1+T_2T_1M_b .
 \label{sib:expanded}
\end{equation}
Here is the calculation of the block. Fix $\alpha,\beta$ and put
$g=P^T_{\alpha\beta}f$. Then
\[
 T_1g=i\alpha g,\qquad T_2g=i\beta g,
 \qquad T_1T_2g=-\alpha\beta g.
\]
Since the joint projections are polynomials in the commuting operators
$T_1,T_2$, they commute with both operators, and hence
\[
 P^T_{\sigma\tau}T_1=i\sigma P^T_{\sigma\tau},
 \qquad
 P^T_{\sigma\tau}T_2=i\tau P^T_{\sigma\tau}.
\]
Applying these input and output eigenvalue relations term by term in
\eqref{sib:expanded}, we obtain
\begin{align}
 P^T_{\sigma\tau}C_b^Tg
 &= -\alpha\beta P^T_{\sigma\tau}M_bg
    +\sigma\beta P^T_{\sigma\tau}M_bg
    +\tau\alpha P^T_{\sigma\tau}M_bg
    -\sigma\tau P^T_{\sigma\tau}M_bg \notag\\
 &=\bigl(-\alpha\beta+\sigma\beta+\tau\alpha-\sigma\tau\bigr)
      P^T_{\sigma\tau}M_bg \notag\\
 &=-(\alpha-\sigma)(\beta-\tau)
      P^T_{\sigma\tau}M_bg.
 \label{sib:block-calculation}
\end{align}
Because all four signs are in $\{-1,1\}$, the coefficient in
\eqref{sib:block-calculation} vanishes unless
$\alpha=-\sigma$ and $\beta=-\tau$. In that remaining case it is
$-4\sigma\tau$. Summing over the orthogonal decomposition of the input
therefore gives the operator identity
\begin{equation}
 P^T_{\sigma\tau}C_b^T=-4\sigma\tau
 P^T_{\sigma\tau}M_bP^T_{-\sigma,-\tau}.
 \label{sib:block}
\end{equation}

The four input spaces are orthogonal, and their four images lie in
different orthogonal output spaces. If $B$ is the largest norm of the
four multiplication blocks on the right, then
\begin{equation}
 \|C_b^T f\|_2^2
 \le 16B^2\sum_{\sigma,\tau}\|P^T_{-\sigma,-\tau}f\|_2^2
 =16B^2\|f\|_2^2.
 \label{sib:orthobound}
\end{equation}
Conversely, restricting to any one input space gives four times that
block's norm. Taking the largest proves
\begin{equation}
 \|C_b^T\|
 =4\max_{\sigma,\tau}\|P^T_{\sigma\tau}M_bP^T_{-\sigma,-\tau}\|.
 \label{sib:blocknorm}
\end{equation}

For that block take unit vectors $f$ in the input space and $h$ in the
output space. Put $g=\overline h$. Conjugation reverses the two signs of
$h$, so $f$ and $g$ now have the same signs. We have
\begin{equation}
 \langle P^T_{\sigma\tau}M_bP^T_{-\sigma,-\tau}f,h\rangle
 =\int_{\mathbb R^2} b f\,\overline h
 =\int_{\mathbb R^2} b f g .
 \label{sib:bilin}
\end{equation}
Every such pair $f,g$ arises this way. If the block applied to $f$ gives a
nonzero vector $v$, then $h=v/\|v\|_2$ belongs to the required output space
and realizes $|\langle v,h\rangle|=\|v\|_2$. Conversely, every unit $h$
gives $|\langle v,h\rangle|\le\|v\|_2$. Taking the two suprema in turn,
we have proved the exact formula
\begin{equation}
 \|C_b^T\|
 =4\max_{\alpha,\beta}
 \sup_{\substack{\|f\|_2=\|g\|_2=1\\
             P^T_{\alpha\beta} f=f,\ P^T_{\alpha\beta}g=g}}
 \left|\int bfg\right|.
 \label{sib:bilin-norm}
\end{equation}

\medskip

Formula \eqref{sib:bilin-norm} is very strong. In fact, test functions are not obliged to have a 
definite pair of signs, but this formula shows that for checking the norm of $C_b^T$ we need only pairs of functions with definite pairs of signs.
We will use it later sorting out how to estimate terms of \eqref{sib:three}, see the table below \eqref{sib:three},
This rule will allow to have a  definite projections $P$ in front of $f$, which will bring us to {\it projected embedding} that gives huge cancellation.

\medskip

We will also use the related rule that
$\int F G=\langle F,\overline G\rangle$ vanishes for two joint
eigenfunctions of $T_1$ and $T_2$ unless their signs are opposite in
\emph{both} coordinates. Indeed, if even one sign agrees for $F$ and
$G$, then $F$ and $\overline G$ belong to orthogonal eigenspaces in that
coordinate.

\subsection{Which Haar levels can enter the integral?}

We work with $T=S$. We first isolate the properties of a leaf function
that we need for the bound. We will apply the result with $U_k=G_k$.

For $s=x,y$, recall that $L_k^s=E^s_{\ell_s(k)}$ averages at the end
of the leaf block. Write $L_k=L_k^xL_k^y$. Suppose that in coordinate
$s$ the function $U_k$ is constant on each dyadic interval of depth
$b_s(k)>\ell_s(k)$ with the other coordinate fixed. Define the
projections
\begin{align}
 V_k^s&=E^s_{b_s(k)+1}-L_k^s
       =\sum_{j=\ell_s(k)}^{b_s(k)}\Delta_j^s,
       \qquad N_k=V_k^xV_k^y, \label{sib:bands}\\
 J_k&=(L_k^x+V_k^x)(L_k^y+V_k^y)-L_k
     =V_k^xL_k^y+L_k^xV_k^y+N_k. \label{sib:J}
\end{align}
A band is a consecutive group of Haar levels. Here $V_k^s$ selects a band
and $L_k^s$ selects all levels below it. The three summands in
\eqref{sib:J} are mutually orthogonal because in at least one coordinate
they select disjoint sets of levels.

\begin{lemma}[A bound using the projected embedding]
\label{sib:lemma}
Let $a_k$ be real, $A=\max_k |a_k|$, and put
\begin{equation}
 u_k=U_k+\overline{U_k},\qquad b=\sum_{k\in\mathcal L}a_ku_k.
 \label{sib:general}
\end{equation}
In addition to the constancy just described, assume that
\begin{equation}
 |U_k|\le c m_k,\qquad |u_k|\le 1,\qquad L_k^x U_k=L_k^y U_k=0 .
 \label{sib:hyp}
\end{equation}
For each $k$, suppose that $U_k L_k f$ has a fixed pair of equal
signs, either $++$ or $--$, for all $f$. Assume that for each
coordinate $s$ the projections $V_k^s$ have pairwise orthogonal
ranges as $k$ varies. Then, with $K$ from Proposition~\ref{emb:prop},
\begin{equation}
 \|C_b^S\|\le 4(2+2c\sqrt K)A .
 \label{sib:lemma-conclusion}
\end{equation}
\end{lemma}

\begin{proof}
Fix unit vectors $f,g$ with the same signs $(\sigma,\tau)$. We will
estimate $\int bfg$ using \eqref{sib:bilin}. Until we sum in $k$, fix
one leaf.

\medskip
\noindent\textbf{Step 1. Removing the finer levels.}
In the $x$ variable set
\begin{equation}
 E=E^x_{b_x(k)+1},\qquad f_{\le}=Ef,\qquad
 f_>=(\mathrm{Id}-E)f
 \label{sib:cut}
\end{equation}
and define $g_{\le},g_>$ in the same way. The functions $u_k f_{\le}$
and $u_k g_{\le}$ are still constant on intervals of depth $b_x(k)+1$.
The functions $f_>,g_>$ have mean zero on every such interval. Integration
first in $x$ therefore gives
\begin{equation}
 \int u_k f_{\le}g_>=\int u_k f_>g_{\le}=0 .
 \label{sib:one-high}
\end{equation}

To treat the term with two finer factors, take a Haar interval $I$ of
depth $j\ge b_x(k)+1$. Its parent has depth $j-1\ge b_x(k)$, so $I$
and its sibling are both inside a single interval on which $u_k$ is
constant in $x$. If this value is $c(y)$, the two expressions
$S_1(u_k h_I)$ and $u_k S_1 h_I$ on that slice both equal $c(y) S h_I$.
This is the reason for including the extra level in \eqref{sib:bands}.
At $j=b_x(k)$ the two siblings could have different values of $u_k$.
By linearity and $L^2$ continuity we conclude that
\begin{equation}
 S_1(u_k f_>)=u_k S_1 f_>=i\sigma u_k f_>.
 \label{sib:upper-shift}
\end{equation}
Here the last equality uses the commutation of the cutoff with $S_1$.
The same cutoff gives $S_1g_>=i\sigma g_>$. The skew-adjointness
identity discussed above gives $\int (S_1 F)G=-\int F(S_1 G)$.
Consequently
\begin{equation}
 i\sigma\int u_k f_>g_>
 =\int S_1(u_k f_>)g_>
 =-\int u_k f_>S_1g_>
 =-i\sigma\int u_k f_>g_>.
 \label{sib:high-high}
\end{equation}
Since $\sigma\ne 0$, this integral also vanishes.

We have kept only $Ef$ and $Eg$. Both still have the original $y$ sign,
since the $x$ cutoff commutes with $S_2$. Applying the same argument in
$y$ removes all Haar levels $j\ge b_y(k)+1$ there. The product of the two
remaining cutoff projections is $L_k+J_k$, so
\begin{equation}
 \int u_kfg=\int u_k\big((L_k+J_k)f\big)\big((L_k+J_k)g\big).
 \label{sib:retained}
\end{equation}

\medskip
\noindent\textbf{Step 2. Two factors selected by $J_k$.}
By the orthogonality in \eqref{sib:J}, for any $h$,
\begin{align}
 \|J_k h\|_2^2
 &=\|V_k^xL_k^y h\|_2^2+\|L_k^xV_k^y h\|_2^2+\|V_k^xV_k^y h\|_2^2
 \label{sib:J-orth}\\
 &\le \|V_k^x h\|_2^2+\|V_k^y h\|_2^2. \label{sib:J-cost}
\end{align}
Indeed the first and third terms together use disjoint $y$ levels of
$V_k^x h$, and the middle term is bounded by the full energy of $V_k^y h$.
For each coordinate the bands are disjoint across leaves. Summing gives
\begin{equation}
 \sum_k\|J_k h\|_2^2\le 2\|h\|_2^2,\qquad
 \sum_k\|N_k h\|_2^2\le\sum_k\|V_k^x h\|_2^2\le\|h\|_2^2.
 \label{sib:band-sums}
\end{equation}
Now use $|u_k|\le 1$ and apply Cauchy--Schwarz first in space and then
over the leaves,
\begin{equation}
 \left|\sum_k a_k\int u_k(J_k f)(J_k g)\right|
 \le A\sum_k\|J_k f\|_2\|J_k g\|_2
 \le 2A.
 \label{sib:JJ}
\end{equation}

\medskip
\noindent\textbf{Step 3. A factor selected by $L_k$.}
A function in the range of $L_k^x=E^x_{\ell_x(k)}$ is constant on each
dyadic $x$-interval of depth $\ell_x(k)$, with $y$ fixed; we shall call
such a factor \emph{$x$-low}. Define \emph{$y$-low} analogously. The
ranges of $L_k^s$ and $V_k^s$ are indeed orthogonal because they contain
disjoint Haar levels, but the vanishing used here is more specific:
$L_k^sU_k=L_k^s\overline{U_k}=0$, hence $L_k^s u_k=0$. Therefore, whenever
both factors multiplying $u_k$ are $s$-low, their product is constant on
each atom of $L_k^s$, and integration of $u_k$ over that atom gives zero.

Now name all the terms. The factor $L_kf=L_k^xL_k^yf$ is both $x$-low
and $y$-low, so the $L_kf\,L_kg$ term disappears. In
\[
 J_kg=V_k^xL_k^yg+L_k^xV_k^yg+N_kg,
 \qquad N_k=V_k^xV_k^y,
\]
the first summand is $y$-low and the second is $x$-low. Paired with
$L_kf$, respectively, those two integrals vanish by the preceding
cancellation. The third summand $N_kg$ is selected by $V_k^x$ and
$V_k^y$, so there is no coordinate in which both factors are below the
leaf cutoff; this is why only $N_kg$ remains. Interchanging $f$ and $g$
gives the analogous conclusion for $J_kf\,L_kg$. This explains both the
disappearance of the $\int u_k(L_kf)\,(L_kg)$ term and the two mixed $L_k$--$J_k$
terms that do not contain $N_k$. We have proved
\begin{equation}
 \int u_kfg=\int u_k(J_k f)(J_k g)
      +\int u_k(L_k f)(N_k g)+\int u_k(N_k f)(L_k g).
 \label{sib:three}
\end{equation}

\medskip
\noindent\textbf{Step 4. Which of the two projections is needed?}
Suppose first that $U_k L_k f$ has signs $++$ for every $f$, as will
be the case for $G_k$. Apply this assertion to $\overline f$ and then
conjugate. Since $L_k$ is real, $\overline{U_k} L_k f$ has signs $--$.
The function $N_k g$ has the signs of $g$, since each of its Haar
cutoffs commutes with both shifts.

In the second integral of \eqref{sib:three}, expand
$u_k L_k f=U_k L_k f+\overline{U_k}L_k f$. By the rule after
\eqref{sib:bilin-norm}, a summand can contribute only if its signs
are opposite to those of $N_k g$ in both coordinates. The last column
of the table records the projection imposed on the original input $f$
by formula \eqref{sib:bilin-norm}; it does \emph{not} record the signs
of the product in the middle column. This gives the following
possibilities.
\begin{center}
\small
\renewcommand{\arraystretch}{1.18}
\begin{tabular}{@{}ccc@{}}
\toprule
Signs of $f,g$ & Possible term in $u_kL_k f$ & Projection used on $f$\\
\midrule
$++$ & $\overline{U_k}L_k f$ & $P^S_{++}$\\
$--$ & $U_kL_k f$ & $P^S_{--}$\\
$+-$ & none & none\\
$-+$ & none & none\\
\bottomrule
\end{tabular}
\end{center}
For example, in the first row $N_kg$ has signs $++$, so the
opposite-sign rule selects $\overline{U_k}L_kf$, which has signs $--$;
formula \eqref{sib:bilin-norm}, however, has placed the input $f$ in
the $++$ space (we use here  \eqref{sib:bilin-norm} and that $(\alpha, \beta)$-functions are exactly those in the range of 
$P^S_{\alpha, \beta}$, see (12.2b)), hence the projection in the last column is $P^S_{++}$. 
In the second row the input $f$ has signs $--$, while the selected
product $U_kL_kf$ still has the fixed signs $++$ assumed above; this is
why the projection is $P^S_{--}$ without changing the signs of
$U_kL_kf$.

If $U_k L_k f$ has signs $--$, the two entries in the middle column
exchange places. Either way, only one copy of the bound $c m_k$ is
needed. For mixed signs both terms with an $L_k$ factor vanish.
The term with two $J_k$ factors was already bounded for all four
sign pairs in \eqref{sib:JJ}.

For equal signs let $P$ be the projection in the last column. By the
constraint $P^S_{\alpha\beta}f=f$ in formula
\eqref{sib:bilin-norm}, we have $f=Pf$; also $\|f\|_2=1$.
Proposition~\ref{emb:prop} therefore gives
\begin{equation}
 \sum_k\|m_k L_k f\|_2^2=\sum_k\|m_k L_k P f\|_2^2\le K .
 \label{sib:use-embedding}
\end{equation}
Using also \eqref{sib:band-sums}, we obtain
\begin{align}
 \left|\sum_k a_k\int u_k(L_k f)(N_k g)\right|
 &\le c A\sum_k \|m_kL_k f\|_2\|N_k g\|_2 \label{sib:LN}\\
 &\le c A\left(\sum_k\|m_kL_k f\|_2^2\right)^{1/2}
        \left(\sum_k\|N_k g\|_2^2\right)^{1/2}
 \le c A\sqrt K . \label{sib:LN-cs}
\end{align}
Interchanging $f$ and $g$ estimates the last term of \eqref{sib:three}.
Together with \eqref{sib:JJ} this bounds $|\int bfg|$ by
$(2+2c\sqrt K)A$. The factor four in \eqref{sib:blocknorm} proves the lemma.
\end{proof}

\subsection{Applying the estimate to the original leaf functions}\label{sib:application}

\begin{proposition}[The norm for arbitrary real weights]
\label{sib:prop}
For the symbol $b_a$ in \eqref{eq:ba-definition} with real weights,
let $A=\max_k|a_k|$ and take $K$ from Proposition~\ref{emb:prop}. Then
\begin{equation}
 4A\le\|C_{b_a}^S\|\le 4(2+\sqrt{2K})A\le 24A .
 \label{sib:bounds}
\end{equation}
The last inequality is strict when $A>0$.
\end{proposition}

\begin{proof}
\textbf{The upper bound.}
Take $U_k=G_k$. Recall the disjoint rectangles $I\times J$ of
$\mathcal R_k$. On one such rectangle we have
\begin{equation}
 G_k(x,y)=c_I z_I(x)z_J(y),\qquad
 |c_I|=1/\sqrt2,\qquad |z_I(x)|=|z_J(y)|=1 .
 \label{sib:G-local}
\end{equation}
Each $z_I$ takes values in $\{1,-1,i,-i\}$ on its interval. Multiplying
$c_I=(1+i\sigma_I)/2$ by one of these four values leaves the absolute
value of its real part equal to $1/2$. Therefore
\begin{equation}
 |G_k|=m_k/\sqrt2,\qquad |G_k+\overline{G_k}|=m_k\le 1 .
 \label{sib:G-size}
\end{equation}
Both $z_I$ and $z_J$ have integral zero on their intervals. This proves
$L_k^x G_k=L_k^y G_k=0$. On $I\times J$, multiplication by $L_k f$
just multiplies $c_I$ by the average of $f$ on this rectangle. In symbols,
\begin{equation}
 G_k L_k f=\sum_{I\times J\in\mathcal R_k}
 c_I\left(\frac{1}{|I||J|}\int_{I\times J}f\right) z_I\otimes z_J .
 \label{sib:G-averages}
\end{equation}
The complete pair of siblings defining each $z_I$ or $z_J$ stays together,
so every term of $G_k L_k f$ still has signs $++$. In particular this
holds even when $f$ has mixed signs. It is the multiplication by a
function constant on each of these rectangles that preserves the two
signs of $G_k$.

The function $z_I$ is constant on the grandchildren of $I$. We can thus
take $b_s(k)=\ell_s(k)+2$. The band $V_k^s$ consists of the three levels
\begin{equation}
 \ell_s(k),\qquad \ell_s(k)+1,\qquad \ell_s(k)+2.
 \label{sib:three-levels}
\end{equation}
For distinct leaves the starting depths differ by at least $d+1\ge 3$
in each list. For example, in the four-leaf tree the first two $x$ bands
use levels $6,7,8$ and $9,10,11$. The bands are therefore disjoint in
each variable. Thus $G_k$ satisfies all the hypotheses of
Lemma~\ref{sib:lemma} with $c=1/\sqrt2$. The ``two terms with a low
factor'' are exactly
$\int u_k(L_kf)(N_kg)$ and $\int u_k(N_kf)(L_kg)$ in
\eqref{sib:three}: in the first one $L_kf$ belongs to the range of the
leaf cutoff $L_k$, and in the second one $L_kg$ does. Step~4 assigns to
these two terms precisely the two equal-sign projections from
Proposition~\ref{emb:prop}. Substituting gives
\[
 \|C_{b_a}^S\|\le 4\bigl(2+2\cdot\tfrac1{\sqrt2}\sqrt K\bigr)A
                 =4(2+\sqrt{2K})A .
\]
Since $K<8$, we have $\sqrt{2K}<4$.

\medskip
\noindent\textbf{The lower bound.}
Choose a leaf $k$ with $|a_k|=A$ and an active coefficient tile
$T=I\times J$ of that leaf.  In \eqref{sib:bilin-norm} take
\[
 f=g=|T|^{-1/2}\,z_I\otimes z_J .
\]
By \eqref{eq:zI-properties} these are unit vectors with signs $++$.
Since $z_I^2=-\sqrt{|I|}\,h_I$ by \eqref{eq:zI-cI}, the two minus
signs cancel and $fg=h_T/\sqrt{|T|}$.  The coefficient at $T$ comes
only from $k$, so \eqref{eq:single-tile-energy} gives
\[
 \|C_{b_a}^S\|\ge 4\left|\int b_a f g\right|
   =4\,\frac{|\langle b_a,h_T\rangle|}{\sqrt{|T|}}=4A .
\]
\end{proof}

\end{document}